\documentclass[11pt,a4paper,reqno]{amsart}
\usepackage[margin=27mm]{geometry}
\usepackage[T1]{fontenc}
\usepackage{lmodern,amsmath,amssymb,amsthm,mathtools}
\usepackage{tikz,float}
\newfloat{scheme}{p}{los}
\floatname{scheme}{Scheme}
\restylefloat*{scheme}
\usepackage[expansion=false]{microtype}
\usepackage[hidelinks,bookmarksnumbered=true]{hyperref}
\hypersetup{pdftitle={Mixing estimates beyond Bressan's conjecture},pdfauthor={Giacomo Maria Leccese},pdfsubject={Lower bounds for the cost of mixing by incompressible BV fields}}
\numberwithin{equation}{section}
\newtheorem{theorem}{Theorem}[section]
\newtheorem{proposition}[theorem]{Proposition}
\newtheorem{lemma}[theorem]{Lemma}
\theoremstyle{remark}
\newtheorem{remark}[theorem]{Remark}
\newcommand{\T}{\mathbb T}
\newcommand{\R}{\mathbb R}
\newcommand{\D}{\mathcal D}
\DeclareMathOperator{\sgn}{sgn}
\newcommand{\A}{\mathcal A}
\newcommand{\dd}{\,\mathrm d}
\newcommand{\dist}{\operatorname{dist}}
\newcommand{\diver}{\operatorname{div}}
\newcommand{\ind}{\mathbf 1}
\newcommand{\supp}{\operatorname{supp}}

\title[Mixing estimates beyond Bressan's conjecture]{Mixing estimates beyond Bressan's conjecture}
\author{Giacomo Maria Leccese}
\date{December 7, 2026}
\begin{document}
\raggedbottom
\begin{abstract}
Let $u$ be a time-dependent, divergence-free $BV$ velocity field on
the unit torus $\T^d$, $d\ge2$. Suppose its flow transports the stripe
$A_0=(0,1/2)\times\T^{d-1}$ to a set occupying between fixed fractions
$\kappa_1$ and $\kappa_2$ of every ball of radius $\varepsilon$, where
$0<\kappa_1\le1/2\le\kappa_2<1$. Write $N=\log(1/\varepsilon)$ and
$\kappa_*=\max\{\kappa_1,1-\kappa_2\}$. For sufficiently large $N$ we prove
\[
 \int_0^T |D_x u(t,\cdot)|_F(\T^d)\dd t
 \ge c_d\kappa_*
 \begin{cases}
 \displaystyle\frac{\sqrt N}{[\log\log N]^{1/4}}, & d=2,\\[6pt]
 \displaystyle\sqrt{\frac{N}{\log N}}, & d\ge3 .
 \end{cases}
\]
Here $|D_xu|_F$ is the total variation of the spatial derivative with
the Frobenius norm. The proof follows the central sub-stripe of width $1/4$ and uses a weighted minimum at each dyadic radius to measure proximity to the opposite phase.
In the plane, incompressibility lets nearby directions use the same level
curves of one velocity component. A disk average at the smallest averaging
width controls the error in the initial average uniformly in the direction.
For $\kappa_1<1/2<\kappa_2$, the planar construction of Bou-Rabee and
Cooperman \cite{BRC} gives an upper bound of order $N/\log N$ in every dimension
by extension in the remaining coordinates.
\end{abstract}

\maketitle

\section{Introduction and main result}

We study how the minimum cost of mixing a stripe depends on the prescribed
mixing scale.
Let $d\ge2$, set $\T^d:=\R^d/\mathbb Z^d$, and let
$u\in L^1((0,T),BV(\T^d,\R^d))$ be
divergence-free in the sense of distributions. Write $\ind_E$ for the
characteristic function of $E$. We consider the bounded solution of
\begin{equation}\label{transport}
 \partial_t\rho+\diver(u\rho)=0,
 \qquad \rho(0,\cdot)=\ind_{A_0},
 \qquad A_0=(0,1/2)\times\T^{d-1}.
\end{equation}
Ambrosio's renormalization theorem \cite[Theorem~3.5, p.~241]{Ambrosio}
gives uniqueness and $\rho(t,\cdot)=\ind_{A_t}$ for a measurable set
$A_t$, up to null sets. For smooth $u$, $A_t=X_t(A_0)$, where
$\partial_t X_t=u(t,X_t)$ and $X_0$ is the identity.
The cost of the transport is
\begin{equation}\label{action}
 \A=\A(u):=\int_0^T |D_xu(t,\cdot)|_F(\T^d)\dd t,
\end{equation}
where $|D_xu(t,\cdot)|_F$ is the total variation of the
matrix-valued distributional derivative, with the Frobenius norm.
Let $B_r(x)$ denote the open ball for the flat torus distance $\dist$,
and let $|B_r|$ denote its normalized Lebesgue measure.
Fix $0<\kappa_1\le1/2\le\kappa_2<1$ and $0<\varepsilon<1/4$.
We say that $A_T$ is mixed at scale $\varepsilon$ if
\begin{equation}\label{mixing}
 \kappa_1\le p_\varepsilon(z):=
 \frac{|A_T\cap B_\varepsilon(z)|}{|B_\varepsilon|}
 \le\kappa_2 \qquad\text{for every }z\in\T^d .
\end{equation}
We use natural logarithms and set
\begin{equation}\label{notation}
 N=\log(1/\varepsilon).
\end{equation}

Bressan conjectured a cost of at least $cN$ for nearly incompressible
flows mixing a half-torus stripe \cite[Conjecture~1, pp.~100--101]{Bressan}.
For each $M\ge1$, Bou-Rabee and Cooperman construct a smooth
divergence-free flow on $\T^2$ of cost at most $CM$.
At radius $\varepsilon=\exp(-M\log M)$ every ball has phase fraction
in $[1/2-\varepsilon,1/2+\varepsilon]$ \cite[Theorem~1.2, p.~1]{BRC}.
Since $N=M\log M$, the construction disproves the conjecture under
its original every-ball condition.
We obtain the following estimates for \eqref{action}.

\begin{theorem}[Mixing the half-torus stripe]\label{main}
Let $u$ transport the stripe $A_0=(0,1/2)\times\T^{d-1}$ as in
\eqref{transport}. Suppose that $A_T$ occupies between fractions
$\kappa_1$ and $\kappa_2$ of every $\varepsilon$-ball, as in \eqref{mixing}.
Set $\kappa_*=\max\{\kappa_1,1-\kappa_2\}$. There are dimensional
constants $c_d>0$ and $N_d$ such that, for $N\ge N_d$,
\begin{align}
 \A &\ge c_2\kappa_*\,\frac{\sqrt N}{[\log\log N]^{1/4}},
                 && d=2,\label{planar-result}\\[3pt]
 \A &\ge c_d\kappa_*\,\sqrt{\frac{N}{\log N}},
                 && d\ge3.\label{higher-result}
\end{align}
\end{theorem}
In particular, for fixed $\kappa_1,\kappa_2$ we have
$\A/N^\alpha\to\infty$ as $N\to\infty$
for every $\alpha<1/2$.

\begin{remark}[The upper bound in every dimension]\label{rem:upper}
The construction of Bou-Rabee and Cooperman mixes $A_0$ at cost
$O(N/\log N)$ in every dimension $d\ge2$ for fixed $\kappa_1<1/2<\kappa_2$.
After interchanging the planar coordinates, their smooth divergence-free
velocity $v$ transports $(0,1/2)\times\T$ to a set $E$ with
$\eta:=|E\triangle S_h|\le\varepsilon^4$, where $S_h$ consists of
stripes perpendicular to $e_1$ of width $h/2$ and period $h\le\varepsilon^2$.
The action satisfies $\A(v)\le CM$ with $M\log M=N$
\cite[Theorem~1.2 and Appendix~A]{BRC}.

For $d>2$, write $x=(x',x'')\in\T^2\times\T^{d-2}$ and set
$u(t,x',x'')=(v(t,x'),0)$. Its flow is $(X_t^v(x'),x'')$, so
$A_T=E\times\T^{d-2}$. The only nonzero block of $D_xu$ is $D_{x'}v$,
and hence $\A(u)=\A(v)$. For every $d$-ball $B$ of radius $\varepsilon$,
\begin{equation}\label{eq:product-ball}
 \left|\frac{|A_T\cap B|}{|B|}-\frac12\right|
 \le \frac{\omega_{d-1}}{4\omega_d}\frac{h}{\varepsilon}
     +\frac{\omega_{d-2}}{\omega_d}\frac{\eta}{\varepsilon^2},
\end{equation}
where $\omega_j$ is the volume of the Euclidean unit $j$-ball.
Indeed, along each chord normal to the stripes, the integral of
$\ind_{S_h}-1/2$ has absolute value at most $h/4$, the oscillation of
its periodic primitive. The projection of $B$ onto the hyperplane
perpendicular to these chords has volume $\omega_{d-1}\varepsilon^{d-1}$.
For the error on $E\triangle S_h$, the section of $B$ over each planar
point has volume at most $\omega_{d-2}\varepsilon^{d-2}$. Dividing the
two contributions by $|B|$ gives \eqref{eq:product-ball}. Its right
side is $O_d(\varepsilon)$, so \eqref{mixing} holds for large $N$.

The rate $N/\log N$ is sharp for planar compositions of square quarter
turns, rectangle half turns and horizontal or vertical shears
\cite[\S1.2]{BRC}. For general divergence-free $BV$ velocities, the
gap between \eqref{planar-result}--\eqref{higher-result} and this upper
bound remains open.
\end{remark}

The comparison proved here balances two contributions. The parameter
$\Lambda$ bounds the concentration of the second marginal, while the
normal segments contribute $N/\sqrt\Lambda$ per unit action.
In dimensions $d\ge3$ the estimates for the initial averages and the oblique segments give
$\sqrt\Lambda\log N$ (Section~\ref{sec:higher-completion}). In the
plane the bound for the initial averages is $\Lambda p\log\log N$ at
$p\simeq\sqrt\Lambda/N$ (Section~\ref{sec:planar-completion}).
Balancing the respective coefficients gives the rates in the theorem.
Whether a sharper estimate of the signed variation of the same entropy can improve these rates is open.

For a nearly incompressible planar flow, Crippa and De Lellis prove
the linear lower bound in $N$ for $\int_0^T\|Du(t)\|_{L^q}\dd t$,
$q>1$ \cite[Theorem~6.2]{CrippaDeLellis}.
Seis used a logarithmic Kantorovich--Rubinstein transport distance to derive
exponential lower bounds on mixing rates under $L^q$ gradient bounds, $q>1$
\cite{Seis}. In the scale-integrated
oscillation approach of Bianchini \cite[(16)--(17), p.~15]{BianchiniMixing},
Had\v zi\'c, Seeger, Smart and Street control the change of a seminorm
of $\ind_{A_t}$ by $\int_0^T\|Du(t)\|_{h^1}\dd t$, where $h^1$ is the
local Hardy space. This gives a linear bound for that cost
\cite[Theorem~1.1 and Corollary~1.2]{HSSS}.
Cooperman proves a linear $L^1$ bound for his planar geometric mixing
scale when the $W^{1,1}$ velocity is a shear at each time. The direction
may vary in time \cite[Definition~1, Theorem~1 and \S2]{Cooperman}.
Yao and Zlato\v s established quantitative geometric mixing and
un-mixing constructions under $W^{1,q}$ constraints, with exponential
mixing for a range of exponents $q>1$ \cite{YaoZlatos}.
Alberti, Crippa and Mazzucato constructed exponential self-similar
mixers and compared geometric and negative-Sobolev mixing scales
\cite{ACM}.
For time-periodic divergence-free $W^{1,q}$ velocities, $q>1$, Bru\'e,
Colombo and Johansson bound the asymptotic geometric mixing rate for
two-valued mean-free $BV$ data in terms of the $L^1$ gradient cost per
period. The starting time depends on the flow and the datum
\cite[Theorem~1.5, Remark~1.6 and (6.3)]{BCJ}.

Functional estimates test the centered scalar $\vartheta_t=\rho_t-1/2$
in a negative norm. Huysmans and Rimah Said give a lower bound in
$W^{-1,1}$ for divergence-free $BV$ velocity fields
\cite[Corollary~B, p.~2]{HSBV}
(see \cite[Theorem~2.22, p.~74]{HuysmansThesis}
for the time-dependent setting).
With $c=\|\vartheta_0\|_{W^{-1,1}}>0$ and
$R=\|\vartheta_0\|_\infty/c$, it reads
\begin{equation*}\tag{HS}\label{eq:hs-mixing}
 \|\vartheta_T\|_{W^{-1,1}}
 \ge c\bigl[
 \exp^{\circ\lceil A_d\exp(B_d R\A)\rceil}(R)
 \bigr]^{-1}.
\end{equation*}
Here $A_d,B_d$ are dimensional and $\exp^{\circ n}$ denotes $n$ iterations.
For the heat-flow commutator on $\R^d$ with $Du\in L^q$, $q>1$,
see \cite[Theorem~1.1, (1.3)]{BCDPJ}.

\smallskip
\noindent\textbf{Proof outline.}
We seek an entropy that vanishes for the initial stripe and is at least
$c\kappa_* N$ for the mixed terminal set. We then bound its increase by
the action times a factor depending on the number of radii.

\emph{The endpoint gain.}
We follow the central sub-stripe $R_0=(1/8,3/8)\times\T^{d-1}$ of $A_0$.
Initially it is at distance $1/8$ from $A_0^c$. After interchanging
the phases by a half-period translation if necessary, $A_T^c$ occupies
at least a fraction $\kappa_*$ of every terminal ball. Thus each point
of $R_T=X_T(R_0)$ can be paired with the opposite phase within distance
$\varepsilon$. The measure of such pairs in Section~\ref{sec:main-proof}
has mass at least $\kappa_*/4$.

Section~\ref{sec:weights} uses weighted minima to test proximity to the opposite phase from points of $R_t$ at the dyadic radii $4\varepsilon\le r_i\le r_0$.
For a terminal pair $(x,y)$, a small weight $b_i(y)$ makes the cutoff
term at $x$ equal one. A larger weight contributes through the penalty
at $y$. Figure~\ref{fig:entropy-construction} shows how the same point
$y$ enters the tests at several radii. Each terminal pair contributes at every radius. Initially, weights equal to four near $R_0$ and zero on
$A_0^c$ make the entropy vanish.
Sections~\ref{sec:common}, \ref{sec:higher} and~\ref{sec:planar} bound
the resulting entropy increase from above in Proposition~\ref{prop:comparison}.

\emph{Growth along the flow.}
Section~\ref{sec:differentiation} transports optimal weights with
the flow. Their penalty stays constant.
For a point $x$ and its minimizing point $y=Y_i(x)$, differentiating
the cutoff term gives the signed difference
$\nu\cdot[u(t,y)-u(t,x)]/r_i$ in \eqref{eq:cutoff-derivative},
where $\nu=(x-y)/r_i$.
Section~\ref{sec:heat} uses one heat average $u_{\mathfrak b}$ on each block of
$O(\log N)$ consecutive radii. The spatial integral of a matrix norm of the smoothed gradient is nonincreasing in heat time. Bounded overlap of
the heat-time intervals controls the sum of these differences over blocks
(Figure~\ref{fig:heat-blocks}), giving $C_d\A\log N$ after counting
the radii in each block.

Section~\ref{sec:local-comparisons} replaces $u$ by $u_{\mathfrak b}$ at both
endpoints. The comparison starts with an average near $y$ and proceeds
along an oblique segment followed by a normal segment.

Monotonicity of $Y_i$ (Section~\ref{sec:minimizing-maps}) controls the density obtained by averaging over these oblique segments in Section~\ref{sec:slants}. Figure~\ref{fig:slant-occupation}
shows the portion of a segment inside a test region and its tangential projection.
For the normal segments, Section~\ref{sec:nearest} fixes the integration point $w$ in the heat-kernel convolution and chooses a nearest point $y_*$ in the closed support of the
unsaturated part of $g_t$. Figure~\ref{fig:common-nearest} shows how
$y_*$ competes with the minimizers at different radii. Its penalties
satisfy the single bound $\sum_i\phi(b_i(y_*))\le M$.

The estimate for the initial average near $y$ depends on the local mass of minimizing
points. Section~\ref{sec:assembly} bounds this mass and states the
signed comparison \eqref{eq:signed-block-comparison}.
Section~\ref{sec:moving-center} uses the mass bound when translating a
scalar average inside the ball drawn in Figure~\ref{fig:scalar-centers}.
For pairs whose transverse size \eqref{eq:transverse-size} is bounded
below, Section~\ref{sec:finite-directions} uses finitely many scalar
directions in every dimension.

\emph{Dimensions $d\ge3$.}
For the remaining pairs, Section~\ref{sec:higher-parameters} uses the
zero trace of the reference matrix $H$ to choose an orthonormal basis in which $H$ has zero diagonal,
with at least $d-1$ vectors $e_i$ satisfying $|H^Te_i|\ge b_*$.
For these rows, the normal derivative absorbs the tangential error along
the oblique segment (Section~\ref{sec:strong}). When one row requires a separate estimate, the argument depends on the component of $\nu$ perpendicular to the
leading right singular direction. When this component is small,
Section~\ref{sec:weak-small} uses the singular values to estimate the
scalar components associated with the remaining row separately.
Figure~\ref{fig:weak-component-geometry} shows the independent tangential increment and
the set of points $x$ that can reach the last segment.
When the perpendicular component is larger, Section~\ref{sec:higher-grouped}
combines the remaining row with one of the $d-1$ selected rows to
supply the normal derivative. Section~\ref{sec:higher-completion}
sums the paths. With $\Lambda=N/\log N$ the two leading bounds per unit action are $\sqrt\Lambda\log N=N/\sqrt\Lambda=\sqrt{N\log N}$.

\emph{The plane.}
Section~\ref{sec:plane-frame} writes $u_{\mathfrak b}=(q,v)$ in orthonormal
coordinates in which the reference matrix is off-diagonal. Section~\ref{sec:outer-main}
treats short pairs by a ball average and transverse pairs by finite
directions. The outer angular classes contribute $O(p^{-1}\A)$ by Appendix~\ref{app:outer},
where $p r_i$ is the tangential averaging width. At inner angles,
Section~\ref{sec:scalar} chooses consecutive values $\gamma_-,\gamma_+$
satisfying $\gamma_-\le\nu_1/\nu_2\le\gamma_+$ and expresses
$\nu\cdot u_{\mathfrak b}$ in terms of $v+\gamma_- q$ and $v+\gamma_+ q$.
Since $\partial_2v=-\partial_1q$, the leading term in each normal derivative
is a projection of the rotated gradient $\nabla^\perp q$. Both integrals
therefore count signed crossings of the same level curves of $q$.

Section~\ref{sec:arcs} approximates the level arcs by chords.
Figure~\ref{fig:contour-refinement} shows how the common edges of the
oriented triangles cancel under refinement. Section~\ref{sec:fat}
chooses the averaging width for each of the two coefficients
(Figure~\ref{fig:width-decision}). The width decreases while a level arc
of $q$ or of its smoothed average joins the end faces of the prescribed rectangular strip.
If the crossing condition holds at every larger trial width, the first
average is over a disk. Figure~\ref{fig:floor-sampling} shows how intersecting
a disk and a rectangle bounds the density at a fixed point $z$.
Fix the preceding trial width and let $\lambda$ be the direction selected there.
For each minimizing point $y$, a translate $y+E_\lambda$ of the same rectangle
contains all the corresponding auxiliary points. This gives the joint density bound in Lemma~\ref{lem:floor-parent}.

Section~\ref{sec:planar-angular} estimates the signed crossings and the
triangles between successive chords, whose contributions are summed in
Appendix~\ref{app:angular}. Lemma~\ref{sec:crossing-use} uses a spanning level arc to give a lower bound on the deviation of other level curves from a transverse direction (Figure~\ref{fig:spanning-level}).
Lemma~\ref{lem:tile-charge} localizes this estimate to occupied tiles.
The ordering of the level arcs bounds the overlap of their enlargements
(Figure~\ref{fig:occupied-tiles}).
It remains to estimate $B_*$. Fix a point $x$, a column and
a generation. Count an enclosing interval once if any of its associated
chords or triangles intersects the original column. In
Section~\ref{sec:stop-parent}, this intersection restricts the orthogonal
projection of $x$ onto the line containing the interval's chord
(Figure~\ref{fig:parent-contact}). The chord errors and the common nearest
point yield the weighted estimate for the root intervals in
Lemma~\ref{lem:root-footprints}, hence $B_*\lesssim p^{-1}\A$.
Section~\ref{sec:planar-completion} balances the crossing bound $p^{-1}$
with $\Lambda p\log\log N$ for the starting averages, giving
$\sqrt N[\log\log N]^{1/4}$ per unit action.

The two summations in Sections~\ref{sec:higher-completion} and
\ref{sec:planar-completion} apply in either time direction and give the
comparison stated in Section~\ref{sec:comparison-statement}.
Section~\ref{sec:main-proof} divides the endpoint increase by the
corresponding bound per unit action to obtain \eqref{planar-result} and
\eqref{higher-result}. The mollification argument at the start of
Section~\ref{sec:weighted} passes the smooth bounds to $BV$ velocities.
Scheme~\ref{sch:proof-main} (page~\pageref{page:proof-map}) summarizes
the argument and identifies the subsection used at each step.

\begin{scheme}[p]
\centering
\caption{Proof of Theorem~\ref{main}}\label{sch:proof-main}\label{page:proof-map}
\smallskip
\begingroup
\newcommand{\mapsub}[1]{\textbf{\S\ref{#1}}}
\newcommand{\placebelow}[4]{%
  \pgfextracty{\dimen0}{\pgfpointanchor{#2}{south}}%
  \pgfextracty{\dimen2}{\pgfpointanchor{#3}{south}}%
  \ifdim\dimen2<\dimen0 \dimen0=\dimen2 \fi
  \advance\dimen0 by -#4\relax
  \edef\tempcoord{\noexpand\coordinate (#1) at (0,\the\dimen0);}\tempcoord
}
\begin{tikzpicture}[x=1cm,y=1cm,
 font={\footnotesize\linespread{0.94}\selectfont},
 every node/.style={align=center},
 box/.style={draw=black!60,line width=.45pt,rounded corners=1.2pt,
             fill=white,inner xsep=3pt,inner ysep=2.8pt},
 key/.style={box,fill=black!6,draw=black!75},
 edge/.style={->,>=latex,black!85,line width=.62pt,shorten >=0.8pt},
 wire/.style={black!75,line width=.56pt}]

 \coordinate (xOutL)  at (0.05,0);  
 \coordinate (xInL)   at (0.65,0);  
 \coordinate (xOutR)  at (15.55,0); 
 \coordinate (x1L)    at (3.60,0);  
 \coordinate (x1R)    at (11.05,0); 
 \coordinate (x2L)    at (2.90,0);  
 \coordinate (x2M)    at (7.80,0);  
 \coordinate (x2R)    at (12.70,0); 
 \coordinate (xFull)  at (7.80,0);  
 \coordinate (xColL)  at (4.40,0);  
 \coordinate (xColR)  at (11.50,0); 
 \coordinate (xSubLL) at (2.80,0);  
 \coordinate (xSubLR) at (6.00,0);  
 \coordinate (xSubRL) at (9.75,0);  
 \coordinate (xSubRR) at (13.25,0); 
 \coordinate (xTerm)  at (4.10,0);  

 \node[key,text width=5.47cm,minimum height=0.92cm,anchor=north] (weight) at (x1L)
   {\mapsub{sec:weights} The entropy $\mathcal E$\\
    Dyadic cutoff terms and penalty \eqref{eq:weighted-functional}.};
 \node[key,text width=7.37cm,minimum height=0.92cm,anchor=north] (diff) at (x1R)
   {\mapsub{sec:differentiation} Active pairs $(x,Y_i(x))$\\
    Differentiation gives the signed velocity sum \eqref{eq:cutoff-derivative}.};
 \draw[edge] (weight.east)--(diff.west);

 \placebelow{bar1}{weight}{diff}{0.30cm}
 \placebelow{row2}{bar1}{bar1}{0.58cm}
 \node[box,text width=4.07cm,minimum height=1.72cm,anchor=north] (paths) at (x2L |- row2)
   {\mapsub{sec:minimizing-maps} Monotone minimizers\\
    Slice density $\le s^{-(d-1)}$\\ $\downarrow$\\
    \mapsub{sec:slants} Oblique segments and \eqref{eq:strong-cone}.};
 \node[box,text width=4.07cm,minimum height=1.72cm,anchor=north] (heat) at (x2M |- row2)
   {\mapsub{sec:heat} Block heat averages\\
    $\int_*\mathcal D_{\Phi,\mathfrak b}\lesssim\A\log N$\\ $\downarrow$\\
    \mapsub{sec:local-comparisons} Replace $u$ by $u_{\mathfrak b}$ at endpoints.};
 \node[box,text width=4.07cm,minimum height=1.72cm,anchor=north] (mass) at (x2R |- row2)
   {\mapsub{sec:nearest} Common nearest point\\
    Penalty bound on final segments.\\[2pt]
    \mapsub{sec:assembly} Local mass of $\mu_i$: \eqref{eq:local-marginal}.};
 \draw[wire] (diff.south)--(diff.south |- bar1);
 \draw[wire] (paths.north |- bar1)--(mass.north |- bar1);
 \fill[black!80] (diff.south |- bar1) circle[radius=1pt];
 \foreach \n in {paths,heat,mass}
   \draw[edge] (\n.north |- bar1)--(\n.north);
 \draw[edge] ([yshift=-0.42cm]heat.west)--([yshift=-0.42cm]paths.east);

 \placebelow{tmp23}{paths}{heat}{0cm}
 \placebelow{row3}{tmp23}{mass}{0.58cm}
 \node[key,text width=13.87cm,minimum height=0.92cm,anchor=north] (target) at (xFull |- row3)
   {\mapsub{sec:assembly} Signed comparison \eqref{eq:signed-block-comparison}\\
    Bound the integral of $(x-y)\cdot[u_{\mathfrak b}(t,y)-u_{\mathfrak b}(t,x)]/r_i^2$ over active pairs, radii and $t\in[0,T]$.};
 \foreach \n in {paths,heat,mass}
   \draw[edge] (\n.south)--(\n.south |- target.north);

 \placebelow{row4}{target}{target}{0.58cm}
 \node[box,text width=5.87cm,minimum height=0.92cm,anchor=north] (average) at (xColL |- row4)
   {\mapsub{sec:moving-center} Move center of a scalar average.\\
    Initial error uses the local mass \eqref{eq:local-marginal}.};
 \node[box,text width=6.47cm,minimum height=0.92cm,anchor=north] (finite) at (xColR |- row4)
   {\mapsub{sec:finite-directions} Finite directions for $a_\perp\ge\delta$\\
    Estimate \eqref{eq:finite-direction-cost} applies for every $d\ge2$.};
 \draw[edge] (average.north |- target.south)--(average.north);
 \draw[edge] (average.east)--(finite.west);

 \placebelow{bar2}{average}{finite}{0.30cm}
 \placebelow{row5}{bar2}{bar2}{0.58cm}
 \node[key,text width=5.87cm,minimum height=1.30cm,anchor=north] (frame) at (xColL |- row5)
   {\textbf{Higher dimensions}\quad \mapsub{sec:higher-parameters}\\
    For small $a_\perp$, a zero-diagonal orthonormal\\
    basis has $d-1$ rows of norm at least $b_*$.};
 \node[key,text width=6.47cm,minimum height=1.30cm,anchor=north] (plane) at (xColR |- row5)
   {\textbf{The plane}\quad \mapsub{sec:plane-frame}\\
    Off-diagonal orthonormal basis gives the\\
    row estimate for $q$ and fixes $\Lambda,p,\beta$.};
 \draw[wire] (finite.south)--(finite.south |- bar2)--(frame.north |- bar2);
 \fill[black!80] (finite.south |- bar2) circle[radius=1pt];
 \draw[edge] (frame.north |- bar2)--(frame.north);
 \draw[edge] (plane.north |- bar2)--(plane.north);

 \placebelow{rowR1}{plane}{plane}{0.56cm}
 \node[box,text width=6.47cm,minimum height=0.92cm,anchor=north] (angles) at (xColR |- rowR1)
   {\mapsub{sec:outer-main} Short/transverse pairs use \S\ref{sec:moving-center}--\S\ref{sec:finite-directions}.\\
    Outer angles give $O(p^{-1}\A)$ (Appendix~\ref{app:outer}).};
 \draw[edge] (plane.south)--(angles.north);

 \placebelow{rowR2}{angles}{angles}{0.56cm}
 \node[box,text width=6.47cm,minimum height=0.92cm,anchor=north] (current) at (xColR |- rowR2)
   {\mapsub{sec:scalar} At inner angles both functions $w_\gamma$\\
    use the same level curves of $q$ by \eqref{eq:current}.};
 \draw[edge] (angles.south)--(current.north);

 \placebelow{barR3}{current}{current}{0.32cm}
 \placebelow{rowR3}{barR3}{barR3}{0.60cm}
 \node[box,text width=2.97cm,minimum height=1.30cm,anchor=north] (arcs) at (xSubRL |- rowR3)
   {\mapsub{sec:arcs} Arc chords\\
    Tangent changes\\
    and chord errors.};
 \node[box,text width=2.97cm,minimum height=1.30cm,anchor=north] (sampling) at (xSubRR |- rowR3)
   {\mapsub{sec:fat} Trial widths\\
    At minimum width\\
    use a disk (\S\ref{sec:moving-center}).};
 \draw[wire] (current.south)--(current.south |- barR3);
 \draw[wire] (arcs.north |- barR3)--(sampling.north |- barR3);
 \fill[black!80] (current.south |- barR3) circle[radius=1pt];
 \draw[edge] (arcs.north |- barR3)--(arcs.north);
 \draw[edge] (sampling.north |- barR3)--(sampling.north);

 \placebelow{collect6}{arcs}{sampling}{0.28cm}
 \placebelow{split6}{collect6}{collect6}{0.28cm}
 \placebelow{rowR4}{split6}{split6}{0.58cm}
 \node[box,text width=2.97cm,minimum height=1.30cm,anchor=north] (angular) at (xSubRL |- rowR4)
   {\mapsub{sec:planar-angular} Crossings and\\
    triangles give\\
    $\le CB_*+O(p^{-1}\A)$.};
 \node[box,text width=2.97cm,minimum height=1.30cm,anchor=north] (parent) at (xSubRR |- rowR4)
   {\mapsub{sec:stop-parent} Column hit\\
    and nearest point\\
    give $B_*\lesssim p^{-1}\A$.};
 \draw[wire] (arcs.south)--(arcs.south |- collect6)--(sampling.south |- collect6)--(sampling.south);
 \fill[black!80] (xColR |- collect6) circle[radius=1pt];
 \draw[wire] (xColR |- collect6)--(xColR |- split6);
 \fill[black!80] (xColR |- split6) circle[radius=1pt];
 \draw[wire] (angular.north |- split6)--(parent.north |- split6);
 \draw[edge] (angular.north |- split6)--(angular.north);
 \draw[edge] (parent.north |- split6)--(parent.north);

 \placebelow{barL1}{frame}{frame}{0.36cm}
 \placebelow{rowL1}{barL1}{barL1}{0.62cm}
 \node[box,text width=2.67cm,minimum height=1.30cm,anchor=north] (strong) at (xSubLL |- rowL1)
   {\mapsub{sec:strong} Rows $\ge b_*$\\
    Cone bound gives\\
    $aE_a\lesssim D_F$.};
 \node[box,text width=2.67cm,minimum height=1.30cm,anchor=north] (weakrow) at (xSubLR |- rowL1)
   {When $h_2<t_0$,\\
    split remaining\\
    row by $|P_{b^\perp}\nu|$.};
 \draw[wire] (frame.south)--(frame.south |- barL1);
 \draw[wire] (strong.north |- barL1)--(weakrow.north |- barL1);
 \fill[black!80] (frame.south |- barL1) circle[radius=1pt];
 \draw[edge] (strong.north |- barL1)--(strong.north);
 \draw[edge] (weakrow.north |- barL1)--(weakrow.north);

 \placebelow{barL2}{strong}{weakrow}{0.40cm}
 \placebelow{rowL2}{barL2}{barL2}{0.62cm}
 \node[box,text width=2.67cm,minimum height=1.30cm,anchor=north] (weak) at (xSubLL |- rowL2)
   {\mapsub{sec:weak-small} $\le a_{\rm ref}$\\
    Spectral bound\\
    for each $f_j$.};
 \node[box,text width=2.67cm,minimum height=1.30cm,anchor=north] (group) at (xSubLR |- rowL2)
   {\mapsub{sec:higher-grouped} $> a_{\rm ref}$\\
    Pair with one row;\\
    use \S\ref{sec:strong} on rest.};
 \draw[wire] (weakrow.south)--(weakrow.south |- barL2)--(weak.north |- barL2);
 \fill[black!80] (weakrow.south |- barL2) circle[radius=1pt];
 \draw[edge] (weak.north |- barL2)--(weak.north);
 \draw[edge] (group.north |- barL2)--(group.north);

 \placebelow{tmpL}{weak}{group}{0cm}
 \placebelow{tmpR}{angular}{parent}{0cm}
 \placebelow{row9}{tmpL}{tmpR}{0.58cm}
 \node[key,text width=5.87cm,minimum height=0.98cm,anchor=north] (hsum) at (xColL |- row9)
   {\mapsub{sec:higher-completion} Sum paths and normal segments\\
    $\sqrt\Lambda\log N=N/\sqrt\Lambda=\sqrt{N\log N}$.};
 \node[key,text width=6.47cm,minimum height=0.98cm,anchor=north] (psum) at (xColR |- row9)
   {\mapsub{sec:planar-completion} Sum angles, averages, crossings\\
    $p^{-1}\simeq\Lambda p\log\log N\simeq\sqrt N[\log\log N]^{1/4}$.};
 \draw[edge] (strong.west)--(xInL |- strong.west)--(xInL |- hsum.west)--(hsum.west);
 \draw[edge] (weak.south)--(weak.south |- hsum.north);
 \draw[edge] (group.south)--(group.south |- hsum.north);
 \draw[edge] (angular.south)--(angular.south |- psum.north);
 \draw[edge] (parent.south)--(parent.south |- psum.north);
 \draw[edge] (angles.east)--(xOutR |- angles.east)--(xOutR |- psum.east)--(psum.east);

 \placebelow{bar9}{hsum}{psum}{0.32cm}
 \placebelow{row10}{bar9}{bar9}{0.58cm}
 \node[box,text width=6.47cm,minimum height=1.30cm,anchor=north] (terminal) at (xTerm |- row10)
   {\mapsub{sec:main-proof} Endpoint tests for the entropy\\
    Initial distance $1/8$; at time $T$ each\\
    $\varepsilon$-pair gives $\ge1$ at every radius.};
 \node[box,text width=6.47cm,minimum height=1.30cm,anchor=north] (prop) at (xColR |- row10)
   {\mapsub{sec:comparison-statement} Proposition~\ref{prop:comparison}\\
    Apply \eqref{eq:signed-block-comparison} in both time\\
    directions to obtain \eqref{eq:evolution-bound}.};
 \draw[edge] (weight.west)--(xOutL |- weight.west)--(xOutL |- terminal.west)--(terminal.west);
 \draw[edge] (hsum.south)--(hsum.south |- bar9)--(xSubRL |- bar9)--(xSubRL |- prop.north);
 \draw[edge] (psum.south -| xSubRR)--(prop.north -| xSubRR);

 \placebelow{row11}{terminal}{prop}{0.60cm}
 \node[key,text width=13.87cm,anchor=north] (end) at (xFull |- row11)
   {\textbf{Theorem~\ref{main}}\quad Terminal pairs have mass $\ge\kappa_*/4$, giving $\mathcal E(f_T,g_T)-\mathcal E(f_0,g_0)\ge\tfrac14\kappa_*|\mathcal J|$.\\[3pt]
    $\displaystyle\A(u)\ge\frac{c\kappa_* N}{\text{growth bound per unit action}}
      \quad\Longrightarrow\quad\eqref{planar-result},\ \eqref{higher-result}.$};
 \draw[edge] (terminal.south)--(terminal.south |- end.north);
 \draw[edge] (prop.south)--(prop.south |- end.north);
\end{tikzpicture}
\endgroup
\end{scheme}

\textbf{Use of AI.} ChatGPT (OpenAI) was used extensively for mathematical
exploration, the development of the arguments, manuscript
revision, and the generation of figures. The author takes
responsibility for the mathematical content and the final manuscript.

\clearpage
\section{Notation and conventions}\label{sec:notation}

Sections~\ref{sec:weighted}--\ref{sec:higher} use $i$ to index dyadic
radii. In the planar comparison (Section~\ref{sec:planar}) we fix the
radius $r=r_\ell$, write $\mu=\mu_\ell$ and use $i$ for angular classes.
There $g(z,w)=g_\ell(z,w)$ denotes the nearest-point quantity in
\eqref{eq:nearest-g}. The time-indexed $g_t$ denotes a transported density.

\begingroup
\small
\newcommand{\symbolgroup}[1]{\par\addvspace{.55\baselineskip}%
  \noindent\textbf{#1}\par\nobreak\smallskip\nobreak}
\newcommand{\symbolentry}[2]{\noindent
  \begin{tabular}[t]{@{}p{.245\linewidth}@{\hspace{.025\linewidth}}p{.73\linewidth}@{}}
  \raggedright\( #1 \) & \raggedright #2\tabularnewline
  \end{tabular}\par\vspace{.3pt}}

\symbolgroup{Transport and mixing}
\symbolentry{\T^d,\ \dist,\ B_r(x)}{The unit flat torus, its distance, and the open ball of radius $r$ about $x$. Lebesgue measure is normalized by $|\T^d|=1$. The symbol $|B_r|$ denotes the volume of any such ball.}
\symbolentry{u,\ X_t,\ x_0,\ y_0}{Velocity, flow map, and initial points. For a smooth flow, $x=X_t(x_0)$ and $y=X_t(y_0)$. When $\dist(x,y)<1/2$, $x-y$ is the unique minimal displacement.}
\symbolentry{A_0,\ A_t,\ \rho}{The initial stripe $A_0=(0,1/2)\times\T^{d-1}$, the transported set, and its indicator $\rho(t,\cdot)=\ind_{A_t}$.}
\symbolentry{T,\ \varepsilon,\ N}{Terminal time, terminal mixing scale, and $N=\log(1/\varepsilon)$. All logarithms are natural.}
\symbolentry{p_\varepsilon,\ \kappa_1,\ \kappa_2,\ \kappa_*}{Fraction of $B_\varepsilon(z)$ occupied by $A_T$, its lower and upper bounds in \eqref{mixing}, and $\kappa_*=\max\{\kappa_1,1-\kappa_2\}$.}
\symbolentry{|D_xu|_F,\ D(t),\ \A(u)}{The spatial variation measure uses the Frobenius norm. For smooth $u$, $D(t)=\int_{\T^d}|Du(t,x)|_F\dd x$. The total cost $\A(u)$ integrates the spatial variation over $[0,T]$, as in \eqref{action}.}

\symbolgroup{Norms, measures and inequalities}
\symbolentry{F:G,\ |F|_F}{The Frobenius product $\operatorname{tr}(F^TG)$ and its norm $|F|_F=(F:F)^{1/2}$.}
\symbolentry{\sigma_j(F),\ \|F\|_{\rm op},\ \|F\|_*}{Singular values in decreasing order, operator norm $\sigma_1(F)$, and nuclear norm $\sum_j\sigma_j(F)$.}
\symbolentry{[a]_+,\ \sgn a}{Positive part $\max\{a,0\}$ and sign, with $\sgn 0=1$.}
\symbolentry{\ind_E,\ \supp\mu,\ (\mathrm{pr}_2)_\#\pi}{Indicator of $E$, closed support of a measure $\mu$, and the second marginal of a measure $\pi$ on pairs. Its mass on $E$ is $\pi(\T^d\times E)$.}
\symbolentry{c_d,\ C_d,\ \lesssim,\ \simeq}{Constants indexed by $d$ depend only on the dimension. For nonnegative quantities, $f\lesssim g$ means $f\le Cg$, and $f\simeq g$ means both $f\lesssim g$ and $g\lesssim f$.}

\symbolgroup{The weighted minimum and its minimizers (Sections~\ref{sec:weighted}--\ref{sec:common})}
\symbolentry{r_0,\ r_i,\ r_{\min},\ \mathcal J}{Largest dyadic radius, dyadic radius $r_i=r_0 2^{-i}$, smallest dyadic radius, and index set $\mathcal J=\{i\ge0:r_i\ge4\varepsilon\}$.}
\symbolentry{R_0,\ R_t,\ f_t,\ g_t}{The central sub-stripe $R_0=(1/8,3/8)\times\T^{d-1}$ of $A_0$, its image $R_t=X_t(R_0)$, and the indicators $f_t=\ind_{R_t}$ and $g_t=\ind_{A_t^c}$.}
\symbolentry{C_i,\ b_i,\ v_i,\ \psi}{At radius $r_i$, $C_i$ is the squared distance divided by $r_i^2$ and $b_i$ is a nonnegative weight. The minimum of $C_i(x,y)+b_i(y)$ over $y$, truncated at four, is $v_i(x)$. The cutoff $\psi$ tests this value.}
\symbolentry{\theta,\ \Lambda,\ h_0,\ \phi,\ U}{The multiplier $\Lambda$ fixes the threshold $h_0=1/\Lambda$. The penalty $\phi(s)$ equals $s$ up to $h_0$ and $h_0^{1-\theta}s^\theta$ above it, as in \eqref{eq:weight-penalty}. The quantity $U=N/\Lambda^\theta$ enters the estimates for $g_i$.}
\symbolentry{W,\ M,\ \mathcal E(f,g)}{The total weight penalty is $W=\sum_i\phi(b_i)$, with truncation threshold $M=|\mathcal J|/\Lambda$ from \eqref{eq:weight-penalty}. The entropy $\mathcal E$ in \eqref{eq:weighted-functional} uses $\min\{W,M\}$ in its penalty integral.}
\symbolentry{Y_i(x),\ \nu}{An active minimizing point at $x$, and the normalized difference $\nu=(x-Y_i(x))/r_i$. The factor $-\psi'(v_i(x))$ selects the pairs used in the derivative.}
\symbolentry{\pi_i,\ \mu_i,\ P}{The measure on active pairs $(x,Y_i(x))$, its second marginal $\mu_i$, and the common closed set $P=\supp(\ind_{\{W<M\}}g\dd y)$ carrying all the $\mu_i$. See \eqref{eq:active-plan}.}
\symbolentry{y_*(w),\ d_P(w),\ g_i(z,w)}{A nearest point of $P$ to $w$, chosen for all radii, its distance $d_P(w)=\dist(w,P)$, and the truncated quantity in \eqref{eq:nearest-g} that measures the cost of using this point as a competitor.}

\symbolgroup{Heat smoothing and matrix estimates (Section~\ref{sec:heat})}
\symbolentry{\mathfrak b,\ K,\ r_{\mathfrak b}^-,\ R_{\mathfrak b}}{A block of at most $K=\lceil\log N\rceil$ consecutive dyadic radii, with smallest radius $r_{\mathfrak b}^-$ and largest radius $R_{\mathfrak b}$.}
\symbolentry{\eta,\ \tau_{\mathfrak b},\ S_\tau,\ h_\tau}{Relative smoothing length $\eta=N^{-2}$, block heat time $\tau_{\mathfrak b}=(\eta r_{\mathfrak b}^-)^2$, heat semigroup $S_\tau=e^{\tau\Delta}$, and its periodic kernel $h_\tau$.}
\symbolentry{x_c,\ p_{\mathfrak b},\ k_{\mathfrak b},\ \int_*}{For each point $x$, the center $x_c$ is averaged with probability density $p_{\mathfrak b}(x-x_c)$. The larger kernel $k_{\mathfrak b}$ localizes the estimates. The integral $\int_*$ includes this kernel, integration in space and time, and a sum over radii (Lemma~\ref{lem:heat-budget}).}
\symbolentry{u_{\mathfrak b},\ F_{\mathfrak b},\ m_{\mathfrak b}}{Smoothed velocity $S_{\tau_{\mathfrak b}}u$, its gradient $F_{\mathfrak b}=Du_{\mathfrak b}$, and smoothed gradient magnitude $m_{\mathfrak b}=S_{\tau_{\mathfrak b}}|Du|_F$. In particular $m=|F_{\mathfrak b}|_F\le m_{\mathfrak b}$.}
\symbolentry{Q_{\mathfrak b},\ H_{\mathfrak b},\ D_F,\ R}{$Q_{\mathfrak b}$ is the coarser heat average of $Du$ at $x_c$. Its unit direction $H_{\mathfrak b}$ is fixed to $e_1\otimes e_2$ at zero. With $F=F_{\mathfrak b}$, the linearization error $D_F=m-H_{\mathfrak b}:F$ controls the remainder $R=F-mH_{\mathfrak b}$ through $|R|_F^2=2mD_F$. The common convolution and absorption formulas are \eqref{eq:common-jensen} and \eqref{eq:common-absorption}.}
\symbolentry{\Phi,\ Z_{\mathfrak b},\ \D_{\Phi,\mathfrak b}}{A matrix norm, a subgradient $Z_{\mathfrak b}\in\partial\Phi(Q_{\mathfrak b})$, and the linearization error $\Phi(F_{\mathfrak b})-Z_{\mathfrak b}:F_{\mathfrak b}$ in \eqref{eq:calibrated-defect}.}

\symbolgroup{Paths and scalar comparisons (Sections~\ref{sec:slants} and~\ref{sec:higher})}
\symbolentry{e,\ z_n,\ z_\top,\ P_{e^\perp}}{A unit normal, the scalar normal coordinate $z_n=z\cdot e$, the tangent vector $z_\top=z-z_ne$, and orthogonal projection onto $e^\perp$.}
\symbolentry{\sigma,\ z_\sigma,\ w_\sigma}{For a sign $\sigma\in\{-1,1\}$, $z_\sigma$ is the oblique segment and $w_\sigma$ the normal segment in \eqref{eq:slant}.}
\symbolentry{\Omega,\ p_x(z_0),\ L(x,z_0)}{In \eqref{eq:slant-occupation}, $\Omega$ is the set of points $x$. For fixed $x$, $p_x$ is the joint density of the tangential and normal coordinates of $z_0$ near $Y_i(x)$. The oblique segment has tangential length $L(x,z_0)$.}
\symbolentry{K_s,\ f_s,\ U_s}{Convolving the averaging kernels at widths $s/2,s/4,\ldots$ gives $K_s$. We write $f_s(z)=\int_{B_s} f(z+v)K_s(v)\dd v$ and $U_s=\nabla f_s$.}
\symbolentry{c_i(y),\ E_i(y)}{Translated center and accumulated error of the scalar average at width $s=\lambda r_i$ in Lemma~\ref{lem:scalar-moving-center}. Since $\dist(c_i(y),y)\le3s$, the translated kernel is supported in $B_{4s}(y)$ (Figure~\ref{fig:scalar-centers}).}
\symbolentry{a_\perp(H,\nu),\ h_2}{The transverse size $|\nu|\,\|P_{\nu^\perp}H^T\|_{\rm op}$ (zero at $\nu=0$), and the second singular value $h_2=\sigma_2(H)$ of $H=H_{\mathfrak b}$.}
\symbolentry{k,\ h_*,\ a,\ \rho(a)}{Here $k=d-1$ is the dimension of $e^\perp$ and $h_*=\Lambda^{-1/2}$ the smallest aperture used in \eqref{eq:width}. A class of aperture $a$ uses an averaging box of tangential width $\rho(a)r$.}
\symbolentry{U_1,\ V_1,\ \widehat F}{For a singular value decomposition $H=U\operatorname{diag}(h_1,\ldots,h_d)V^T$, $U_1,V_1$ are leading left and right singular vectors. The notation $b=V_1$ and $\widehat F=U^TFV$ is used in the higher-dimensional coordinates.}
\symbolentry{e_0,\ b_*,\ \Lambda_d}{Choose $d-1$ basis vectors $e_i$ with $|H^Te_i|\ge b_*$ and denote the remaining basis vector by $e_0$. The dimensional factor $\Lambda_d$ sets the range \eqref{eq:higher-Lambda-choice} for combining two components.}

\symbolgroup{Planar directions and level curves (Section~\ref{sec:planar})}
\symbolentry{q,\ v,\ f,\ A_1,\ A_{21}}{In the planar orthonormal coordinates $(q,v)=u_{\mathfrak b}$. The first row of $Du_{\mathfrak b}$ is $(f,A_1)$ and the second is $(A_{21},-f)$. Here $f$ denotes a matrix entry.}
\symbolentry{D_{\rm heat},\ D_0,\ s_H}{In the fixed planar orthonormal coordinates, $D_{\rm heat}(G)=|G|_F-H_{\mathfrak b}:G$. The linearization error $D_0$ also includes a nuclear-norm term, with $s_H=1$ for $H_{21}\ge0$ and $s_H=-1$ otherwise, as in \eqref{eq:polar}. The higher-dimensional $D_0$ is defined in \eqref{eq:higher-spectral}.}
\symbolentry{p,\ \beta,\ a_i,\ e_i}{At radius $r$, $pr$ is the tangential averaging scale and $\beta$ the aspect ratio of the final directional average. Their sizes are given in \eqref{eq:plane-parameters}. In the inner angular range, $a_i$ is an endpoint of the interval for $|\nu_1|$ and $e_i$ bounds the spacing between consecutive coefficients.}
\symbolentry{a_H,\ e_*,\ \gamma_*,\ \lambda_\gamma}{$a_H=a_J$ is the largest inner aperture and $e_*=e_0$ the smallest spacing bound. Choose consecutive values $\gamma_-\le\gamma_*=\nu_1/\nu_2\le\gamma_+$ and denote their interpolation weights by $\lambda_\gamma$.}
\symbolentry{w_\gamma,\ t_\gamma,\ n_\gamma}{The linear combination $w_\gamma=v+\gamma q$ and the unit vectors in the directions $(1,-\gamma)$ and $(\gamma,1)$. They give the tangential and normal axes of its comparison column in \eqref{eq:tilts}.}
\symbolentry{Y,\ h_i,\ S_{r,\gamma}}{The auxiliary point $Y$ lies within $Cpr$ tangentially and $h_i r$ normally of the minimizing point. $S_{r,\gamma}$ bounds the error in replacing the signed scalar at that point by its average at $Y$.}
\symbolentry{T,\ P_c,\ U_I,\ t_I}{On a regular level component of $q$, $T=(\partial_2q,-\partial_1q)/|\nabla q|$ is the oriented unit tangent and $P_c$ the component length. On an arclength interval $I$, $U_I$ is the mean tangent and $t_I=U_I/|U_I|$ on good arcs.}
\symbolentry{\Gamma_I,\ E_I,\ E_I^*}{The chord parametrized affinely on $I$. Its pointwise error is $e_I(s)=|z(s)-\Gamma_I(s)|$. The suprema on $I$ and on its fixed extension $I^*$ are $E_I$ and $E_I^*$, respectively.}
\symbolentry{\mathcal G(\ell,h r),\ \mathcal S_h}{The dyadic intervals chosen at length $h r$ on the level $q=\ell$, and the sum over them with coarea and localization. Equations \eqref{eq:rung} and \eqref{eq:sag} bound the change of mean tangent and the extended chord error.}

\symbolgroup{Planar averaging widths (Sections~\ref{sec:fat}--\ref{sec:stop-parent})}
\symbolentry{M_{\rm slab},\ K_{\rm tile}}{The rectangle for the crossing condition at width $b$ has half-length $M_{\rm slab}Spr$ and half-height $DM_{\rm slab}bpr$. Each tile uses the fixed subdivision $K_{\rm tile}$ of these lengths.}
\symbolentry{S,\ b,\ b_{\rm f},\ H_r}{Reduce the trial width $b$ by the dyadic factor $S$, stopping at the first width where the crossing condition fails or at the minimum width $b_{\rm f}$. If there is a preceding trial width, write it as $b_{\rm prev}$. At $b_{\rm f}$ the initial disk has radius scale $H_r=b_{\rm f}pr\simeq h_0r$.}
\symbolentry{\tau,\ \lambda,\ Y_0}{In the width selection, $\tau$ is the coefficient specifying the axes of an averaging ellipse and $\lambda$ the direction tested for a crossing. At the smallest width, $Y_0$ is integrated over a disk near the original minimizing point before the directional steps.}
\symbolentry{h,\ J_*,\ P_h,\ B,\ q'}{The dyadic steps have width $h=2^{-j}pr$, with $J_*$ the last coarser-step index. At width $s_{\rm fine}$ the common kernel $P_{s_{\rm fine}}$ gives the averages $B$ of $Du_{\mathfrak b}$ and $q'$ of $q$.}
\symbolentry{w_{\rm ref},\ Q_0,\ w_\perp,\ w'}{The reference point $w_{\rm ref}$ is chosen uniformly in $\mathcal Q(y)$ before the stopping decision, and $Q_0$ is its coarse matrix average. For fixed $x$ and $I$, $w_\perp=\Gamma_I(s')$ is the orthogonal projection of $x$ onto the line containing the chord. At the same parameter, $w'=z(s')$ lies on the curve (Figure~\ref{fig:parent-contact}).}
\symbolentry{J}{Rotation through $\pi/2$ in the signed planar matrix comparison; see Section~\ref{sec:fat} and Appendix~\ref{app:translations}.}
\symbolentry{p_{\rm out},\ k_i,\ S_i}{The outer angular classes share the width $p_{\rm out}r$, with $k_i=a_i/p_{\rm out}$. For a fixed point $x$ and column, the integrated count $S_i$ includes each interval with $(U_I)_1>1/2$ once if its arc, a finer chord or a refinement triangle meets the original column at an admissible abscissa. See \eqref{eq:sqrt-outer-footprint}.}
\symbolentry{\mathcal M_b,\ k_*,\ \Pi}{The directions satisfying the crossing condition at width $b$, the first stopping index, and the measure in Section~\ref{sec:fat} restricted to $\{b_{\rm stop}=b\}$. At averaging step $j$ the width is $h=2^{-j}pr$.}
\symbolentry{H_K,\ \chi_{I,j}}{$H_K$ is the finite measure on starting heights used in both the polygonal and triangle estimates. The indicator $\chi_{I,j}$ records intersection with the original column for the enclosing interval $I$. The index $j=-1$ designates the polygonal chords, and $j\ge0$ the successive triangle generations.}
\symbolentry{d_{b,j},\ B_{i,j},\ B_*}{The factor $d_{b,j}$ in \eqref{eq:width-fraction} is summed over trial widths. In angular class $i$ and generation $j$, $B_{i,j}$ integrates the intersection indicators against $H_K$ and the other variables. For fixed point $x$ and column, each interval contributes once if an associated chord or triangle intersects the original column. Lemma~\ref{lem:angular} uses $B_*=\sup_{j\ge-1}\sum_i e_iB_{i,j}$.}
\endgroup

\section{The entropy and the proof of the main theorem}\label{sec:weighted}

Extend $u$ by zero in time and mollify in space and time to obtain smooth
divergence-free $u_n\to u$ in $L^1$ with $\A(u_n)\le\A(u)$. For the transported
indicators $\rho_n$ with the common initial datum, every weak-$*$ limit solves
\eqref{transport} and equals $\rho$ by renormalization \cite[Theorem~3.5]{Ambrosio}.
Testing up to $T$ gives weak $L^2$ convergence there, hence strong convergence
by equality of the norms.
Each terminal ball fraction changes by at most
$\eta_n=\|\rho_n(T)-\rho(T)\|_1/|B_\varepsilon|\to0$, so the smooth estimate with bounds
$\kappa_1-\eta_n,\kappa_2+\eta_n$ passes to the limit.

From now on $u$ is smooth. Write $D(t)=\int_{\T^d}|D_xu(t,x)|_F\dd x$.
We may assume $\kappa_*=1-\kappa_2$. Indeed $A_0^c+e_1/2=A_0$ up
to null sets, and $A_t^c+e_1/2$ is transported by $u(t,x-e_1/2)$.
This translation preserves the action and the phase exchange replaces
$(\kappa_1,\kappa_2)$ by $(1-\kappa_2,1-\kappa_1)$.
Define
\[
 R_0=(1/8,3/8)\times\T^{d-1},\qquad R_t=X_t(R_0),\qquad
 f_t=\ind_{R_t},\qquad g_t=\ind_{A_t^c}.
\]
The two indicators are transported by $u$. We use the weighted minima below to test proximity between the two sets.

\subsection{Dyadic radii, weights and the entropy}\label{sec:weights}

\begin{figure}[!htb]
\centering
\begin{tikzpicture}[x=1cm,y=1cm,font=\footnotesize,line join=round,
 ring/.style={draw=black!58,line width=.46pt},phase/.style={fill=teal!18,draw=teal!65!black,line width=.68pt}]
 \foreach \shift/\kind in {0/0,7.05/1}{
  \begin{scope}[xshift=\shift cm]
   \ifnum\kind=0
    \node[anchor=west] at (0,4.87) {\textbf{(a)}\quad Opposite phase outside $B_{2r}(x)$};
   \else
    \node[anchor=west] at (0,4.87) {\textbf{(b)}\quad Opposite phase enters $B_{r/2}(x)$};
   \fi
   \begin{scope}
    \clip (0,0) rectangle (6.45,4.55);
    \ifnum\kind=0
     \path[phase] (4.72,-.2) .. controls (5.80,1.10) and (4.54,1.85) .. (4.60,2.64)
       .. controls (4.66,3.54) and (5.70,3.91) .. (5.42,4.78) -- (6.8,4.78)--(6.8,-.2)--cycle;
    \else
     \path[phase] (4.72,-.2) .. controls (5.66,1.01) and (5.15,1.67) .. (4.07,1.53)
       .. controls (3.44,1.55) and (2.58,1.82) .. (2.58,2.12)
       .. controls (2.58,2.52) and (3.04,3.04) .. (3.91,3.04)
       .. controls (5.24,2.85) and (5.65,3.76) .. (5.42,4.78) -- (6.8,4.78)--(6.8,-.2)--cycle;
    \fi
    \foreach \R in {.5,1,2}{\draw[ring] (2.4,2.25) circle (\R);}
   \end{scope}
   \draw[black!50,thin] (0,0) rectangle (6.45,4.55);
   \fill (2.4,2.25) circle (1.55pt) node[below left,inner sep=2pt] {$x$};
   \foreach \R/\label in {.5/{r/2},1/r,2/{2r}}{
    \path (2.4,2.25) ++(139:\R) node[fill=white,inner sep=.65pt] {$\label$};
   }
   \ifnum\kind=0
    \fill (5.05,2.57) circle (1.6pt) node[above right,inner sep=2pt] {$y$};
   \else
    \draw[black!80,thin] (2.73,2.11)--(2.83,1.45)--(3.12,1.29);
    \node[anchor=west,inner sep=1pt,fill=white] at (3.12,1.29) {$y$};
    \fill (2.73,2.11) circle (1.7pt);
   \fi
   \node at (5.70,1.08) {$g=1$};
   \node at (.68,.51) {$f=1$};
   \ifnum\kind=0
     \node at (3.225,-.36) {$r_i\le r:\quad C_i(x,y)>4$};
   \else
     \node at (3.225,-.36) {$r_i\ge r/2,\ b_i(y)=0:\quad \psi(v_i(x))=1$};
   \fi
  \end{scope}
 }
\end{tikzpicture}
\caption{For $x\in R_t$, the same competitor $y\in A_t^c$ is tested at
three dyadic radii. The shaded set is $A_t^c=\{g_t=1\}$. In (a) the
entire shaded set lies outside $B_{2r}(x)$,
so none of its points lowers the truncated minimum below four at $r_i=r/2$ or $r$.
Weights equal to four near $x$ (within $2r$) then give $v_i(x)=4$
at both radii. In (b), $\dist(x,y)<r/2$. For $r_i=r/2,r,2r$ the point $y$
alone forces the first term's test to equal one if $b_i(y)=0$.
Suppressing that test requires
$b_i(y)>1-\dist(x,y)^2/r_i^2$ at this point and the corresponding
inequality at every competing point. Weights on the shaded set enter
the second integral of \eqref{eq:weighted-functional}.}
\label{fig:entropy-construction}
\end{figure}
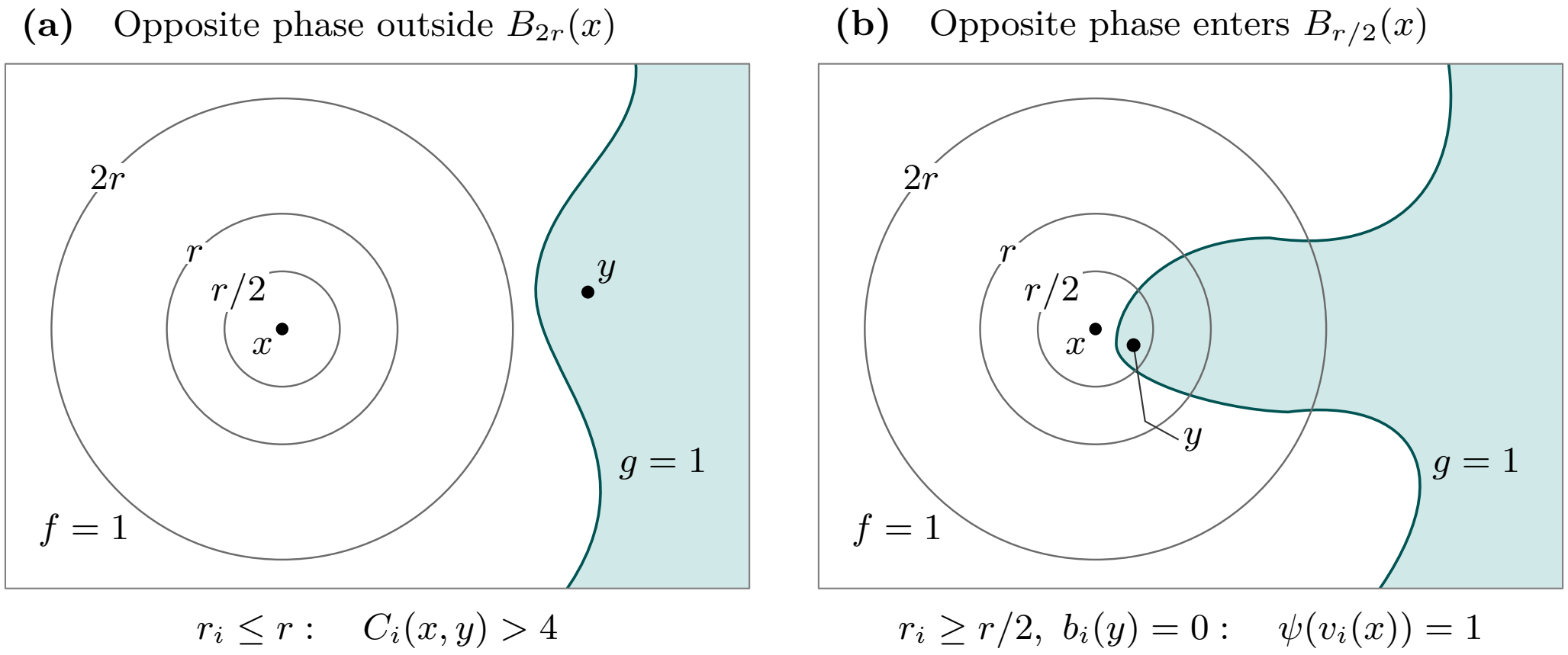

Fix the dimensional upper radius $r_0\le 2^{-12}$ chosen in
Section~\ref{sec:heat}. For $4\varepsilon\le r_0$, take
\begin{equation}\label{eq:scale-parameters}
 r_i=r_0\,2^{-i},\qquad
 \mathcal J=\{i\in\mathbb Z_{\ge0}: r_i\ge4\varepsilon\}.
\end{equation}
The smallest radius satisfies $4\varepsilon\le r_{\min}<8\varepsilon$.
Since the radii halve at each step, $|\mathcal J|=N/\log 2+O_{r_0}(1)$
and $|\mathcal J|\le2N$ for large $N$.
At radius $r_i$ the cost is $C_i(x,y)=\dist(x,y)^2/r_i^2$.
Choose $\psi\in C^\infty([0,\infty),[0,1])$
nonincreasing, one on $[0,1]$ and zero on $[4,\infty)$.
For $1/2\le\theta<1$ and $\Lambda\ge1$ put
\begin{equation}\label{eq:weight-penalty}
 h_0=\Lambda^{-1},\qquad M=|\mathcal J|/\Lambda,\qquad
 \phi(s)=\min\{s,h_0^{\,1-\theta}s^\theta\}\quad(s\ge0).
\end{equation}
For continuous nonnegative weights $b_i$ on the torus define
\begin{equation}\label{eq:weighted-distance}
 v_i(x)=\min\{4,\min_y(C_i(x,y)+b_i(y))\},\qquad
 W(y)=\sum_{i\in\mathcal J}\phi(b_i(y)).
\end{equation}
At each time write $f=f_t$ and $g=g_t$. Define their entropy by
\begin{equation}\label{eq:weighted-functional}
 \mathcal E(f,g)=\inf_{(b_i)}
 \left\{\int_{\T^d}\sum_{i\in\mathcal J}\psi(v_i(x)) f(x)\dd x+
 \Lambda\int_{\T^d}\min\{W(y),M\}g(y)\dd y\right\}.
\end{equation}
Here \emph{entropy} denotes a multiscale weighted-distance functional.
The usual density entropy $\int_{\T^d}\rho\log\rho\dd x$ vanishes for an indicator.
The first term tests whether $x$ can reach a point with small weight
at radius $r_i$. A farther point can minimize the cost if its weight
is sufficiently small. Passing from $r_i$ to $r_{i+1}=r_i/2$ quadruples
the distance term and replaces $b_i$ by $b_{i+1}$, so the minimizing
point may change. For each fixed $y$, the test equals one whenever
$C_i(x,y)+b_i(y)\le1$. The penalty integrates the weights on the
$g$-phase and truncates their total penalty at $M$. Figure~\ref{fig:entropy-construction}
compares the cutoff terms when the opposite phase lies outside the
dyadic balls and when it enters the smallest ball.

Normalize the weights by their $c$-transform
\cite[\S1.2]{Santambrogio}. Put $\widetilde b_i(y)=\max_x[v_i(x)-C_i(x,y)]_+$.
Then $\widetilde b_i\le b_i$, while
$C_i(x,y)+\widetilde b_i(y)\ge v_i(x)$ for every $x,y$.
Thus the replacement preserves $v_i$ and can only reduce the penalty.
Since $0\le v_i\le4$ and $t\mapsto[a-t^2]_+$ is $4$-Lipschitz
for $0\le a\le4$ and $t\ge0$, these weights take values in $[0,4]$
and have Lipschitz constant $4/r_i$. This class is compact in the
uniform norm by Arzel\`a--Ascoli.

\smallskip\noindent\emph{Measurable choices.}
We use the Arsenin--Kunugui theorem for Borel graphs with compact sections
in a Polish space. Their projections are Borel and they have Borel selectors
on those projections \cite[Theorem~18.18, p.~127]{Kechris}.
The objective in \eqref{eq:weighted-functional} is Borel in $t$ and continuous on
the compact class of weights. Its minimum is the infimum on a countable dense
subset, so the minimizing weights have a Borel graph and admit a Borel choice.
The same criterion gives the pointwise minimizers, nearest points, norm
subgradients and orthonormal bases used below.

\subsection{The comparison proposition}\label{sec:comparison-statement}

Take $\theta=1/2$ and $\Lambda=N/\log N$ if $d\ge3$.
In the plane take $\theta=3/4$ and
$\Lambda=c_\Lambda N/[\log\log N]^{1/2}$ with a fixed small
absolute constant $c_\Lambda>0$. The normal-angle estimate
\eqref{eq:normal-angle} involves $\sqrt{g_i}$, so $\theta=1/2$
matches the power needed in \eqref{eq:linear-reserve}. In the plane,
root intervals with $i\ge1$ and small vertical chord component
$|(t_I)_2|<c a_i$ contribute a term $U a_H^{2(1-\theta)}$ in
Section~\ref{sec:stop-parent}, with
$U=N/\Lambda^\theta$ and $a_H\simeq (\sqrt\Lambda/N)\log N$.
At the displayed $\Lambda$ its order is
$(\log N)^{2(1-\theta)}(\log\log N)^{(2\theta-1)/2}$,
which is $o(\log N)$ for each fixed $1/2<\theta<1$.
The upper restriction also makes the width sum in \eqref{eq:width-count}
geometric. We use $3/4$ throughout the planar proof.
\begin{proposition}[Weighted comparison]\label{prop:comparison}
For all sufficiently large $N$, the transported indicators
$f_t=\ind_{R_t}$ and $g_t=\ind_{A_t^c}$ satisfy
\begin{equation}\label{eq:evolution-bound}
 \left|\mathcal E(f_T,g_T)-\mathcal E(f_0,g_0)\right|
 \le C_d\A
 \begin{cases}
 \sqrt{N}\,[\log\log N]^{1/4}, & d=2,\\[6pt]
 \sqrt{N\log N}, & d\ge3 .
 \end{cases}
\end{equation}
\end{proposition}

\subsection{Proof of the main theorem}\label{sec:main-proof}

\begin{proof}[Proof of Theorem~\ref{main}]
At time zero, $\dist(R_0,A_0^c)=1/8>2r_0$. Choose continuous weights
$b_i$ equal to four within $2r_0$ of $R_0$ and zero on $A_0^c$.
For $x\in R_0$ and any $y$, either $b_i(y)=4$ or
$C_i(x,y)\ge4$. Hence $v_i=4$ on $R_0$ and $W=0$ on $A_0^c$.
Both terms in \eqref{eq:weighted-functional} vanish, so
$\mathcal E(f_0,g_0)=0$.

At time $T$ pair points of $R_T$ with points of $A_T^c$ by the measure
\begin{equation}\label{eq:stripe-pairs}
 \dd\pi_T(x,y)=\ind_{R_T}(x)\ind_{A_T^c}(y)
 \frac{\ind_{\{\dist(x,y)<\varepsilon\}}}{|B_\varepsilon|}\dd x\dd y .
\end{equation}
Its marginals are bounded by $f_T\dd x$ and $g_T\dd y$, since the
normalized ball kernel has integral one in either variable.
Incompressibility gives $|R_T|=|R_0|=1/4$. By \eqref{mixing} and
our choice $\kappa_*=1-\kappa_2$,
\[
 \pi_T(\T^d\times\T^d)=\int_{R_T}(1-p_\varepsilon(x))\dd x
 \ge \kappa_* |R_T|=\kappa_*/4 .
\]

Fix admissible weights and a pair in the support of $\pi_T$.
At every radius, $C_i(x,y)\le(\varepsilon/r_i)^2\le1/16$.
If $b_i(y)\le1/2$, then $\psi(v_i(x))=1$. If $b_i(y)>1/2$, then
\[
 \Lambda\phi(b_i(y))=\min\{\Lambda b_i(y),(\Lambda b_i(y))^\theta\}\ge1
\]
for large $N$, since $\Lambda\ge2$. When $W(y)<M$ these contributions
sum over all radii. When $W(y)\ge M$ the penalty alone contributes
$\Lambda M=|\mathcal J|$. Integrating against \eqref{eq:stripe-pairs},
using its marginal bounds and taking the infimum over the weights gives
\begin{equation}\label{eq:stripe-gain}
 \mathcal E(f_T,g_T)-\mathcal E(f_0,g_0)
 \ge \tfrac14\kappa_*|\mathcal J|.
\end{equation}
Since $|\mathcal J|\simeq N$, dividing \eqref{eq:stripe-gain} by the
coefficient of the action in \eqref{eq:evolution-bound} gives
\eqref{planar-result} and \eqref{higher-result}. The approximation at
the start of Section~\ref{sec:weighted} concludes the proof for $BV$
velocities.
\end{proof}

It remains to prove \eqref{eq:evolution-bound}. Section~\ref{sec:common}
bounds the derivative of $\mathcal E$ by a signed integral of velocity
differences over minimizing pairs. Sections~\ref{sec:higher}
and~\ref{sec:planar} estimate the integral over $[0,T]$.
The estimates also apply to the time-reversed transported indicators.

\section{Estimates for the entropy}\label{sec:common}

Summing \eqref{eq:cutoff-derivative} separately over all dyadic radii
gives only an $O(N\A)$ bound; improving it requires coupling the scales.
The first marginal has bounded density, but many points $x$ can have minimizing points $y=Y_i(x)$ in the same small ball, so the estimate for the initial average near $y$ depends on its width. Varying an optimal weight controls
this local mass. Between the endpoints, monotonicity of the minimizing
map bounds the tangential density along an oblique segment. Even for smooth $u$,
averaging at a scale chosen for each block of radii allows us to sum the
linearization errors, because the heat-time intervals have bounded overlap.
On the normal segment all radii use the same nearest point so that
the bound on the total penalty controls their sum.

\subsection{Differentiation of the weighted minimum and the entropy}\label{sec:differentiation}

Fix $t$, write $f=f_t$, $g=g_t$, and take optimal weights in
\eqref{eq:weighted-functional}. Choose $Y_i(x)$ to minimize
$C_i(x,y)+b_i(y)$ on the torus. This cost is Borel in $(t,x)$ and
continuous in $y$, so Section~\ref{sec:weights} gives a Borel choice. Extend $b_i$ periodically to
$\R^d$, write $r=r_i$ and let $\widetilde v_i$ be the minimum before
truncation there. It is the quadratic infimal convolution of $b_i$,
also called its Moreau--Yosida envelope with parameter $r_i^2/2$
\cite{Moreau,Santambrogio}. Since $b_i$ need not be convex,
we use differentiability only almost everywhere.
Completing the square gives the convex function
\begin{equation*}
 \Phi_i(x)=\tfrac12|x|^2-\tfrac12r^2\widetilde v_i(x)
 =\sup_{y\in\R^d}\bigl\{x\cdot y-\tfrac12|y|^2-\tfrac12r^2b_i(y)\bigr\}.
\end{equation*}
This is the convex potential for the quadratic cost \cite{Villani}.
Every minimizer belongs to $\partial\Phi_i(x)$, since its affine
function touches $\Phi_i$ at $x$. At differentiability points it
therefore equals $Y_i(x)=\nabla\Phi_i(x)$. On $1<v_i(x)<4$ the minimum is below the truncation threshold, $|x-Y_i(x)|<2r$ and
$\nabla v_i(x)=2(x-Y_i(x))/r^2$ almost everywhere. Define
\begin{equation}\label{eq:active-plan}
 \dd\pi_i(x,y)=-\psi'(v_i(x)) f(x)\dd x\,\delta_{Y_i(x)}(\dd y),
 \qquad \mu_i=(\mathrm{pr}_2)_\#\pi_i,\qquad
 P=\supp(\ind_{\{W<M\}}g\dd y).
\end{equation}
We call a pair $(x,Y_i(x))$ (and its endpoints) \emph{active} at radius
$r_i$ when $-f(x)\psi'(v_i(x))>0$.
The first marginal is bounded by $\|\psi'\|_\infty\dd x$.

Vary $b_i$ to $b_i+s h$ for continuous $h\ge0$ and $s\ge0$.
Write $v_i^{(s)},W^{(s)}$ for the perturbed quantities. At almost every
active $x$ the minimizing point is unique. If $y_s$ minimizes the perturbed
cost, compactness gives $y_s\to Y_i(x)$ as $s\downarrow0$. Testing the two
minima against one another bounds their difference quotient between
$h(y_s)$ and $h(Y_i(x))$. Thus
\[
 \left.\partial_s^+v_i^{(s)}(x)\right|_{s=0}=h(Y_i(x)),\qquad
 \left.\partial_s^+\min\{W^{(s)}(y),M\}\right|_{s=0}
 =\ind_{\{W<M\}}(y)\,\phi'_+(b_i(y))h(y).
\]
The derivative of the truncated penalty is zero on $W=M$ because $h\ge0$.
Optimality and dominated convergence give
\begin{equation}\label{eq:marginal}
 \mu_i\le\Lambda\,\ind_{\{W<M\}}\,\phi'_+(b_i)\,g\dd y .
\end{equation}
Consequently all $\mu_i$ are carried by the same set $P$.
Continuity gives $W\le M$ on $P$.
If $P$ is empty, the plans vanish.

For the time variation, transport the optimal weights by
$X_{t+s,t}=X_{t+s}\circ X_t^{-1}$. The penalty stays constant and
the varying cost is $C_i(X_{t+s,t}x,X_{t+s,t}y)$.
The costs on the finite grid are uniformly Lipschitz in $s$, so
comparison in both time directions gives a Lipschitz value function.
At almost every active $x$, compactness and uniqueness localize the
minimizers for small $s$ to the region where the squared distance is smooth. Testing the perturbed and unperturbed minima against each
other differentiates the cost there.  Outside the active set
$\psi'=0$. At a differentiability time the transported competitor gives
\begin{equation}\label{eq:cutoff-derivative}
 \frac{\dd}{\dd t}\mathcal E(f_t,g_t)
 \le 2\sum_i\int\frac{x-y}{r_i}\cdot
                 \frac{u(t,y)-u(t,x)}{r_i}\dd\pi_i(x,y).
\end{equation}

Truncating $W$ inside the penalty integral over $\supp g$ preserves
$\mathcal E(f_0,g_0)=0$, as used in Section~\ref{sec:main-proof}.
It also permits all upward variations $b_i\mapsto b_i+sh$ with $h\ge0$
needed to derive \eqref{eq:marginal}.

\subsection{Geometry of minimizing maps}\label{sec:minimizing-maps}

The sign in \eqref{eq:cutoff-derivative} will determine the orientation of
the comparison paths. To estimate their density, we first compare the
minimizers of two points $x$.
On $\R^d$ take any minimizing selector $Y$ for the cost before truncation
at radius $r_i$. The subgradient relation in Section~\ref{sec:differentiation}
and the two supporting inequalities for $\Phi_i$ give
\begin{equation}\label{eq:selector-monotonicity}
 (x-x')\cdot(Y(x)-Y(x'))\ge0 .
\end{equation}

\begin{lemma}[Tangent interpolation]\label{lem:tangent-sampling}
Fix a unit vector $e$. Write $z_n=z\cdot e$ and
$z_\top=P_{e^\perp}z=z-z_ne$. On each slice of fixed $x_n$ and for
$0<\lambda\le1$, the map
\begin{equation}\label{eq:tangent-interpolation}
 T_\lambda(x_\top)=\lambda x_\top+(1-\lambda)Y_\top(x)
\end{equation}
is injective and sends a density bounded by one to a density bounded
by $\lambda^{-(d-1)}$.
\end{lemma}
\begin{proof}
On $x_n=x'_n$, \eqref{eq:selector-monotonicity} gives
\[
 (T_\lambda(v)-T_\lambda(v'))\cdot(v-v')\ge\lambda|v-v'|^2 .
\]
The inverse on the image is $1/\lambda$-Lipschitz. The Lipschitz bound for
Hausdorff measure gives the asserted estimate on each slice.
\end{proof}

\subsection{Smoothing, localization and linearization errors}\label{sec:heat}

For the smooth velocity obtained in Section~\ref{sec:weighted}, counting
the full gradient at every radius gives a bound of $|\mathcal J|\A$. We compare
two heat averages on each block. A fine scale keeps the endpoint replacement error small
throughout a block, and a coarse scale covers its comparison paths. For a
fixed matrix norm $\Phi$, the integrated linearization error is controlled by the
decrease of $\int_{\T^d}\Phi(S_sDu)$ between these two heat times. Bounded
overlap of the time intervals lets us sum these decreases across blocks.

On the grid \eqref{eq:scale-parameters} take
\begin{equation}\label{eq:final-heat-parameters}
 \eta=N^{-2},\qquad K=\lceil\log N\rceil .
\end{equation}
Group the radii in decreasing order into blocks of $K$ consecutive
indices, allowing a shorter last block. For a block $\mathfrak b$ write
\[
 r_{\mathfrak b}^-=\min_{i\in\mathfrak b}r_i,\qquad R_{\mathfrak b}=\max_{i\in\mathfrak b}r_i,\qquad
 \tau_{\mathfrak b}=(\eta r_{\mathfrak b}^-)^2,\qquad u_{\mathfrak b}=S_{\tau_{\mathfrak b}}u,
\]
where $S_\tau=e^{\tau\Delta}$ has periodic heat kernel $h_\tau$,
so $S_\tau g(x)=\int_{\T^d}g(x-v)h_\tau(v)\dd v$ for $\tau>0$.

Choose a smooth radial probability density $p_{\rm c}$ supported in
the closed unit ball. With $p_{\mathfrak b}$ the periodization of
$R_{\mathfrak b}^{-d}p_{\rm c}(\cdot/R_{\mathfrak b})$, the average of a function $G$ of the
center $x_c$ is $\int_{\T^d}G(x_c)p_{\mathfrak b}(x-x_c)\dd x_c$.
Fix $R_{\rm loc}\ge3$ large enough to cover all comparison points,
their averaging regions and the fixed enlargements used for the level arcs in
Appendix~\ref{app:chords}. When $p_{\mathfrak b}(x-x_c)>0$, these lie in
$B_{R_{\rm loc}R_{\mathfrak b}}(x_c)$. Choose $r_0=\min\{2^{-12},(16R_{\rm loc})^{-1}\}$.
Let $k_{\mathfrak b}$ be the periodization of $R_{\mathfrak b}^{-d}k(\cdot/R_{\mathfrak b})$,
where $0\le k\le1+\|p_{\rm c}\|_\infty$ is a fixed smooth cutoff,
equal to its upper bound on $B_{R_{\rm loc}}$ and supported in
$B_{2R_{\rm loc}}$. In particular, on active pairs,
\begin{equation}\label{eq:localization-domination}
 p_{\mathfrak b}(x-x_c)\le k_{\mathfrak b}(y-x_c).
\end{equation}
Moving a point by at most $R_{\rm loc}R_{\mathfrak b}$ enlarges the support of
this majorant to $B_{3R_{\rm loc}R_{\mathfrak b}}(x_c)$ with the same bound.

Use the same fine gradient and coarse reference matrix throughout $\mathfrak b$, setting
\begin{equation}\label{eq:block-heat-choices}
 F_{\mathfrak b}=Du_{\mathfrak b},\qquad m_{\mathfrak b}=S_{\tau_{\mathfrak b}}|Du|_F,\qquad
 Q_{\mathfrak b}(x_c)=S_{C_{\rm loc}R_{\mathfrak b}^2}Du(x_c),\qquad
 C_{\rm loc}=1+36R_{\rm loc}^2 .
\end{equation}
Let $H_{\mathfrak b}=Q_{\mathfrak b}/|Q_{\mathfrak b}|_F$ when $Q_{\mathfrak b}\ne0$ and $H_{\mathfrak b}=e_1\otimes e_2$
otherwise. Incompressibility gives $\operatorname{tr}H_{\mathfrak b}=0$,
and $|H_{\mathfrak b}|_F=1$ in both cases.

Fix a matrix norm $\Phi$ equivalent to $|\cdot|_F$ with dimensional
constants, and let $\Phi^\circ$ denote its dual norm. A matrix $Z$ lies
in $\partial\Phi(Q)$ exactly when $\Phi^\circ(Z)\le1$ and $Z:Q=\Phi(Q)$.
These conditions give a Borel graph with compact sections for the choice
$Z_{\mathfrak b}(x_c)\in\partial\Phi(Q_{\mathfrak b}(x_c))$. Put
\begin{equation}\label{eq:calibrated-defect}
 \D_{\Phi,\mathfrak b}(z,x_c)=\Phi(F_{\mathfrak b}(z))-Z_{\mathfrak b}(x_c):F_{\mathfrak b}(z)\ge0 .
\end{equation}
If a subgradient is prescribed only on a measurable set of $(t,x_c,\mathfrak b)$,
extend it by the subgradient of least norm elsewhere.
Nonnegativity then bounds the integral on that set by the full
integral. For a family of norms, apply the next lemma with its
parameter fixed before summing in the parameter.

Two identities will also be used for scalar averages. If $K$ is a
probability convolution, $Q=(K*G)(y)$ and $Z$ is a subgradient
of a norm or seminorm $\Phi$ at $Q$, then
\begin{equation*}\tag{J}\label{eq:common-jensen}
 (K*\Phi(G))(y)-\Phi(Q)
   =\bigl(K*[\Phi(G)-Z:G]\bigr)(y)\ge0 .
\end{equation*}
The left-hand side is a Jensen gap. The subgradient $Z$ is fixed inside each integral. For any fixed linear
minorant $Z$ of $\Phi$, the linearization error $\Phi-Z$ is convex, hence
$(\Phi-Z)(K*G)\le K*[(\Phi-Z)(G)]$.
Integrating the left side of \eqref{eq:common-jensen} over the torus
gives $\int\Phi(G)-\int\Phi(K*G)$ by translation invariance.

\begin{lemma}[Rows and contractions]\label{lem:row-contraction}
Let $|H|_F=1$, $|e|=1$, $a=|H^Te|>0$, $n=H^Te/a$, $v=F^Te$,
$m=|F|_F$ and $D=m-H:F$. Then
\begin{equation*}\tag{R}\label{eq:row-control}
 |v|-n\cdot v\le D/a,\qquad m\le 2|v|/a+2D/a^2 .
\end{equation*}
Let $L$ be a probability average and $P$ a linear contraction from
Frobenius matrices to a Euclidean space. With $Q=LG$ and
$\bar m=L|G|_F$,
\begin{equation*}\tag{V}\label{eq:contraction-variance}
 0\le L|PG|-|PQ|\le\sqrt{\bar m^2-|Q|_F^2}
       \le\sqrt{2\bar m(\bar m-|Q|_F)} .
\end{equation*}
\end{lemma}
\begin{proof}
Since $|F-mH|_F^2=2mD$, we have
$2am(|v|-n\cdot v)\le |v-amn|^2\le 2mD$ and
$am\le |v|+\sqrt{2mD}\le|v|+am/2+D/a$.
For \eqref{eq:contraction-variance} weight $L$ by $|G|_F/\bar m$.
The resulting probability law has mean $Q/\bar m$ for the unit
vector $G/|G|_F$ and variance $1-|Q|_F^2/\bar m^2$. The triangle
inequality and Cauchy--Schwarz give the claim after multiplication by
$\bar m$. Zero masses give the inequalities directly.
\end{proof}

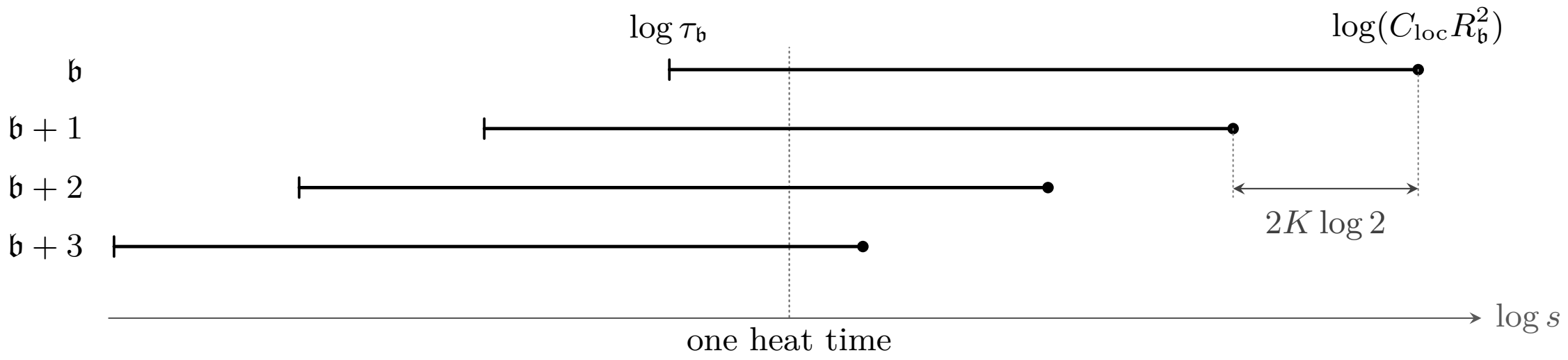
\begin{figure}[!htb]
\centering
\begin{tikzpicture}[x=1cm,y=1cm,font=\footnotesize,>=stealth,line cap=round]
 \draw[->,black!65,thin] (1.15,.28)--(14.20,.28) node[right] {$\log s$};
 \draw[black!60,densely dotted] (7.62,.29)--(7.62,2.85);
 \foreach \offset/\y/\lab in {0/2.64/{\mathfrak b},1.76/2.08/{\mathfrak b+1},3.52/1.52/{\mathfrak b+2},5.28/.96/{\mathfrak b+3}} {
   \node[anchor=east,inner sep=1pt] at (.95,\y) {$\lab$};
   \draw[line width=.9pt] ({6.48-\offset},\y)--({13.60-\offset},\y);
   \draw[line width=.7pt] ({6.48-\offset},{\y-.095})--({6.48-\offset},{\y+.095});
   \fill ({13.60-\offset},\y) circle (1.55pt);
 }
 \node[above=3pt] at (6.48,2.64) {$\log\tau_{\mathfrak b}$};
 \node[above=3pt] at (13.60,2.64) {$\log(C_{\rm loc}R_{\mathfrak b}^2)$};
 \draw[black!50,densely dotted] (11.84,2.08)--(11.84,1.43)
                                (13.60,2.64)--(13.60,1.43);
 \draw[<->,black!75,thin] (11.84,1.51)--(13.60,1.51)
       node[midway,below=2pt] {$2K\log 2$};
 \node[anchor=north,inner sep=2pt] at (7.62,.27) {one heat time};
\end{tikzpicture}
\caption{Fine and coarse heat times for four consecutive full blocks of
dyadic radii. Each segment has length at most $C_dK$ on the logarithmic
axis, and consecutive right endpoints are $2K\log 2$ apart. A given
heat time therefore occurs in only boundedly many blocks. The decrease
of $G(s)=\int_{\T^d}\Phi(S_sDu)$ over one interval is used once for
each of the at most $K=\lceil\log N\rceil$ radii in that block.}
\label{fig:heat-blocks}
\end{figure}

\begin{lemma}[Estimates for the heat averages]\label{lem:heat-budget}
Write $\mathfrak b(j)$ for the block containing $r_j$ and set
\[
 \int_* F=\sum_{j\in\mathcal J}\int_0^T\int_{\T^d}\int_{\T^d}
 k_{\mathfrak b(j)}(z-x_c)F(t,z,x_c,j)\dd x_c\dd z\dd t .
\]
Then
\begin{align}
 \int_*\D_{\Phi,\mathfrak b}&\le C_d\A\log N,\label{eq:heat-defect-budget}\\
 \int_*m_{\mathfrak b}&\le C_dN\A.\label{eq:heat-mass-budget}
\end{align}
Counting each block once gives $C_d\A$ and $C_d(1+N/K)\A$,
respectively. All four bounds hold for every nonnegative kernel bounded by
$C_dR_{\mathfrak b}^{-d}\ind_{\{|z-x_c|\le3R_{\rm loc}R_{\mathfrak b}\}}$.
With $m=|F_{\mathfrak b}|_F$ and $D_F=m-H_{\mathfrak b}:F_{\mathfrak b}$, we also have
\begin{equation}\label{eq:polar-identity}
 R=F_{\mathfrak b}-mH_{\mathfrak b},\qquad |R|_F^2=2mD_F\le2m_{\mathfrak b}D_F .
\end{equation}
\end{lemma}
\begin{proof}
Fix $t$. Put $s_{\mathfrak b}=C_{\rm loc}R_{\mathfrak b}^2-\tau_{\mathfrak b}\simeq R_{\mathfrak b}^2$.
The periodic Gaussian $h_{s_{\mathfrak b}}(z-x_c)$ dominates each stated kernel
up to a dimensional constant. Let $G(s)=\int_{\T^d}\Phi(S_sDu)$.
The semigroup property and \eqref{eq:common-jensen} give $G$ nonincreasing,
$G(0)\le C_dD(t)$ and, since $S_{s_{\mathfrak b}}F_{\mathfrak b}=Q_{\mathfrak b}$,
\[
 \int_{\T^d}\!\int_{\T^d}h_{s_{\mathfrak b}}(z-x_c)\D_{\Phi,\mathfrak b}(z,x_c)
                 \dd z\dd x_c
 =G(\tau_{\mathfrak b})-G(C_{\rm loc}R_{\mathfrak b}^2).
\]
The intervals $[\tau_{\mathfrak b},C_{\rm loc}R_{\mathfrak b}^2]$ have bounded overlap
(Figure~\ref{fig:heat-blocks}).
Indeed, on the logarithmic axis their lengths are at most
$\log C_{\rm loc}+2\log(1/\eta)+2(K-1)\log 2\le C_d K$,
while successive right endpoints are $2K\log 2$ apart.
The sum of these decreases is at most $C_dG(0)$.
Each block contains at most $K$ radii, giving \eqref{eq:heat-defect-budget}
after integration in time. For \eqref{eq:heat-mass-budget}, integrate
the kernel in $x_c$ and use $\int m_{\mathfrak b}=D(t)$ and $|\mathcal J|\le2N$.
Finally $m\le m_{\mathfrak b}$ by Jensen, and expanding $|F_{\mathfrak b}-mH_{\mathfrak b}|_F^2$ gives
\eqref{eq:polar-identity}.
\end{proof}

Completing the square in \eqref{eq:polar-identity} gives the
absorption estimate used below. For $A,\alpha\ge0$ and $B>0$,
\begin{equation*}\tag{A}\label{eq:common-absorption}
 (A\alpha|R|_F-B\alpha^2m)_+\le \frac{A^2}{2B}D_F .
\end{equation*}
Indeed, for $m>0$ the maximum over $\alpha$ is
$A^2|R|_F^2/(4Bm)$, and for $m=0$ both sides vanish.

For the periodic extension of $u(t)$, integration on line segments gives
$\|u(t,\cdot)-u(t,\cdot-y)\|_1\le |y|D(t)$. Average this bound with
$y=\sqrt{\tau_{\mathfrak b}}z$ against the Euclidean heat density
$(4\pi)^{-d/2}e^{-|z|^2/4}$. Its finite first moment gives, for $j\in\mathfrak b$,
\begin{equation}\label{eq:heat-first-moment}
 \|u(t,\cdot)-u_{\mathfrak b}(t,\cdot)\|_{L^1(\T^d,\R^d)}
 \le C_d\sqrt{\tau_{\mathfrak b}}\,D(t)\le C_d\eta r_jD(t).
\end{equation}
Taking $\Phi=|\cdot|_F$, $Z_{\mathfrak b}=H_{\mathfrak b}$, Cauchy--Schwarz in
\eqref{eq:polar-identity} gives
\begin{equation}\label{eq:polar-integrated}
 \int_*|R|_F\le C_d\sqrt{N\log N}\,\A.
\end{equation}

For $H=H_{\mathfrak b}$ let $U_1,V_1$ be paired leading singular vectors,
$h_2=\sigma_2(H)$, and $F=F_{\mathfrak b}$. Fix $1\le c_*\le C_d$ and the norm
$\Phi_{c_*}(F)=\max\{\|F\|_*,c_*|F|_F\}$. Where $\|H\|_*\le c_*$,
$c_*H$ supports this norm at $Q_{\mathfrak b}$, also when $Q_{\mathfrak b}=0$. Thus
$D^+=\Phi_{c_*}(F)-c_*H:F\ge c_*D_F$. On this set,
\begin{equation}\label{eq:nuclear-tail}
 \|P_{U_1^\perp} F P_{V_1^\perp}\|_*
 \le C_d D^+ + C_d(c_*-1+h_2^2)m .
\end{equation}
Complete $U_1,V_1$ to orthogonal matrices $U,V$. Pinching $U^TFV$
to its first coordinate and the complementary block gives
$|U_1^TFV_1|+\|P_{U_1^\perp}FP_{V_1^\perp}\|_*\le\|F\|_*$
\cite[(IV.52), p.~97]{Bhatia}.
Here $\|F\|_*-m\le D^++(c_*-1)m$. For $m>0$ the squared triangle
inequality for $F/m,H,U_1\otimes V_1$ gives
$m-U_1^TFV_1\le2D_F+2m(1-\sigma_1(H))$.
Since $|H|_F=1$, $1-\sigma_1(H)\le\sum_{j\ge2}\sigma_j(H)^2
\le(d-1)h_2^2$.

\subsection{Integration along oblique segments}\label{sec:slants}

Use the coordinates of Lemma~\ref{lem:tangent-sampling}. To compare
$\sigma(v(z_0)-v(x))$ for a scalar $v$ and a sign $\sigma\in\{-1,1\}$,
first move from $z_0$ to the normal line through $x$ with slope $\beta>0$,
then follow that line to $x$. If $L(x,z_0)=|x_\top-(z_0)_\top|$,
the two paths, for $0\le s\le1$, are
\begin{equation}\label{eq:slant}
 \begin{aligned}
 z_\sigma(s;x,z_0)&=z_0+s\bigl(x_\top-(z_0)_\top\bigr)
                         +\sigma\beta sL(x,z_0)e,\\
 w_\sigma(s)&=(1-s)z_\sigma(1;x,z_0)+sx .
 \end{aligned}
\end{equation}
By the fundamental theorem of calculus the comparison is at most the
integral of $[-\sigma(v\circ z_\sigma)']_+$ plus the corresponding
integral on $w_\sigma$. On the first path the integrand is at most
$L(x,z_0)(|P_{e^\perp}\nabla v|-\beta\partial_e v)_+(z_\sigma(s))$.
This also covers $L=0$, when the first path is constant.

We estimate the contribution of the first path for $k=d-1\ge2$.
Fix the time, radius $r=r_i$, localization center, normal $e$, sign
$\sigma$ and slope $\beta\le C_d a$. Work in local Euclidean
coordinates. Let $\Omega$ be any measurable set of active points $x$
with $y=Y_i(x)$ and $|x_\top-y_\top|\le C_d a r$.
For $0<\rho\le a/2$ and $0<a\le4$, integrate over points $z_0$ near $y$
with conditional probability density $p_x$. Assume
\[
 p_x(z_0)\le
 \frac{C_d}{(\rho r)^k\,a\rho r}\,
 \ind_{\{|(z_0-y)_\top|\le C_d\rho r,\ |(z_0-y)_n|\le C_d a\rho r\}} .
\]
For every nonnegative Borel function $E$, extended by zero outside
the region of comparison,
\begin{equation}\label{eq:slant-occupation}
 \int_{\Omega}\!\int_{\R^d} p_x(z_0)\frac{L(x,z_0)}{r}
 \biggl[\int_0^1 E\bigl(z_\sigma(s;x,z_0)\bigr)\dd s\biggr]\dd z_0\dd x
 \le C_d\frac{a^{k-1}}{\rho^k}\int_{\R^d}E(z)\dd z .
\end{equation}

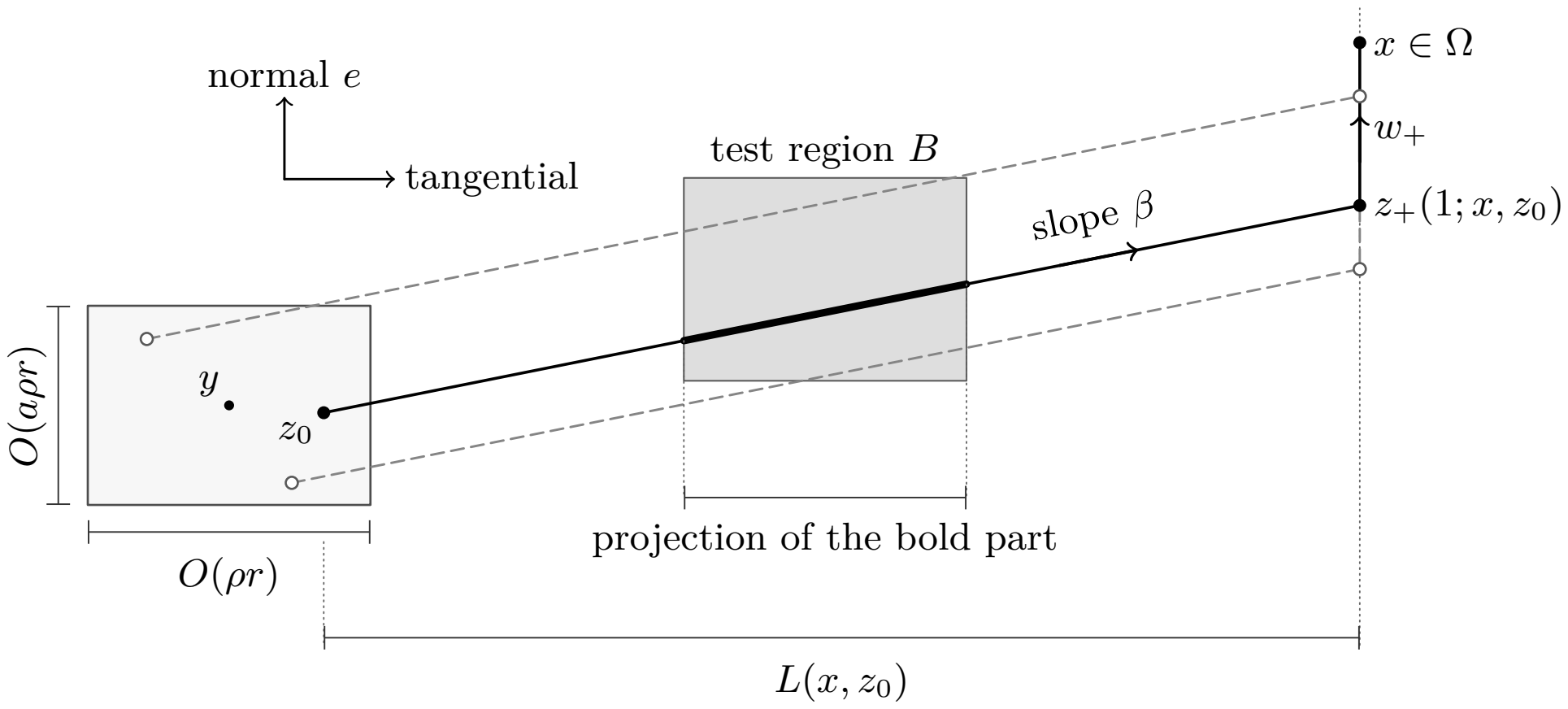
\begin{figure}[H]
\centering
\begin{tikzpicture}[x=1cm,y=1cm,font=\footnotesize,line cap=round,line join=round,
  alt/.style={draw=black!48,line width=.55pt,dash pattern=on 3pt off 1.7pt},
  guide/.style={draw=black!60,line width=.35pt,densely dotted},
  dim/.style={draw=black!80,line width=.36pt,|-|},
  point/.style={circle,fill=black,inner sep=0pt,minimum size=3pt}]
  \coordinate (sample) at (3.17,1.75);
  \coordinate (bend) at (11.60,3.436);
  \coordinate (obs) at (11.60,4.76);
  \coordinate (enter) at (6.10,2.336);
  \coordinate (exit) at (8.40,2.796);
  \filldraw[fill=black!3,draw=black!70,line width=.5pt]
    (1.25,1.00) rectangle (3.55,2.62);
  \draw[dim] (1.25,.78)--(3.55,.78)
    node[midway,below=2pt] {$O(\rho r)$};
  \draw[dim] (1.01,1.00)--(1.01,2.62);
  \node[anchor=south,rotate=90,inner sep=2pt] at (.99,1.81) {$O(a\rho r)$};
  \filldraw[fill=black!13,draw=black!63,line width=.4pt]
    (6.10,2.01) rectangle (8.40,3.66);
  \node[above,inner sep=2pt] at (7.25,3.66) {test region $B$};
  \draw[guide] (11.60,-.14)--(11.60,5.04);
  \draw[alt] (1.73,2.35)--(11.60,4.324);
  \draw[alt] (2.91,1.18)--(11.60,2.918)--(bend);
  \foreach \p in {(1.73,2.35),(2.91,1.18)}
    \filldraw[draw=black!65,fill=white,line width=.5pt] \p circle (1.4pt);
  \draw[line width=.68pt] (sample)--(bend)--(obs);
  \draw[->,line width=.73pt] (9.16,2.948)--(9.80,3.076);
  \draw[->,line width=.73pt] (11.60,3.79)--(11.60,4.17);
  \draw[line width=1.7pt] (enter)--(exit);
  \node[above=3pt,inner sep=2pt,rotate=11.31] at (9.48,3.012)
    {slope $\beta$};
  \node[point] at (sample) {};
  \node[below left,inner sep=2pt] at (sample) {$z_0$};
  \fill (2.40,1.81) circle (1.15pt) node[above left,inner sep=2pt] {$y$};
  \foreach \p in {(11.60,4.324),(11.60,2.918)}
    \filldraw[draw=black!65,fill=white,line width=.5pt] \p circle (1.4pt);
  \node[point] at (bend) {};
  \node[anchor=west,inner sep=3pt] at (bend) {$z_+(1;x,z_0)$};
  \node[point] at (obs) {};
  \node[anchor=west,inner sep=3pt] at (obs) {$x\in\Omega$};
  \node[anchor=west,inner sep=3pt] at (11.60,4.02) {$w_+$};
  \draw[guide] (enter)--(6.10,1.06);
  \draw[guide] (exit)--(8.40,1.06);
  \draw[dim] (6.10,1.06)--(8.40,1.06)
    node[midway,below=2pt] {projection of the bold part};
  \draw[guide] (3.17,.70)--(3.17,-.14);
  \draw[dim] (3.17,-.08)--(11.60,-.08) node[midway,below=2pt] {$L(x,z_0)$};
  \draw[->,line width=.55pt] (2.85,3.65)--(2.85,4.32)
    node[above,inner sep=2pt] {normal $e$};
  \draw[->,line width=.55pt] (2.85,3.65)--(3.75,3.65)
    node[right,inner sep=2pt] {tangential};
\end{tikzpicture}
\caption{Oblique segments from three possible starting points near $y=Y_i(x)$ for a single point $x$, drawn in a plane containing the normal $e$
with $\sigma=+1$. The outlined box bounds the support of $p_x$.
Each start gives an oblique segment of slope $\beta$, then a segment on the same
normal line to $x$. For the filled start $z_0$, the bold part lies
in $B$. The brackets show its tangential projection and the full
tangential length $L(x,z_0)$.}
\label{fig:slant-occupation}
\end{figure}

For $E=\ind_B$, the inner integral multiplied by $L/r$ measures
the tangential length inside $B$ in units of $r$
(Figure~\ref{fig:slant-occupation}). This length is averaged first
over starts $z_0$ conditional on $x$, then integrated over points $x\in\Omega$ with Lebesgue measure.

On a fixed $x_n$-slice the tangential coordinate of the oblique segment is
$T_s(x_\top)+(1-s)(z_0-Y_i(x))_\top$. Holding the tangential offset fixed
in the majorant for $p_x$, Lemma~\ref{lem:tangent-sampling} gives the
density factor $s^{-k}$. Near the start, integrating first in $(z_0)_\top$
at fixed $x$ gives $C_d(a/\rho)^k$. The bounds agree at $s=\rho/a$,
where we split the integral. Integration in the normal variable, including the factor $L/r$, contributes at most $C_d/\rho$. Appendix~\ref{app:slant} gives the change of
variables, including the logarithm when $k=1$.

The first marginal in \eqref{eq:active-plan} can replace $\dd x$ in \eqref{eq:slant-occupation} up to a fixed constant factor. A coefficient in $[0,\gamma]$ multiplies the bound
by at most $\gamma$. If the sign varies with the auxiliary point, sum the two
fixed-sign bounds. The final segment has $z_\top=x_\top$.
Its integrated arclength divided by $r$ is bounded by $C_d$, since for
each $z_n$ the eligible $x_n$ lie in an interval of length $C_dr$.

We now choose the normal so that the term $-\beta\partial_e v$ on
the oblique segment permits the absorption in \eqref{eq:common-absorption}.
For the scalar estimates write $F=F_{\mathfrak b}$, $H=H_{\mathfrak b}$, $m=|F|_F$ and
$D_F=m-H:F$. Fix a unit vector $f$ satisfying $f^THf=0$ and $|H^Tf|\ge b_*>0$. Take $e=H^Tf/|H^Tf|$ and
$c_1=2^{-12}$. For $0<a\le4$ and $c_1a\le\beta\le2c_1a$,
\begin{equation}\label{eq:strong-cone}
 (|P_{e^\perp}F^Tf|-\beta f^TFe)_+
 \le E_a:=(2|R|_F-c_1ab_*m)_+,\qquad
 aE_a\le C_{b_*}D_F .
\end{equation}
Insert $F=mH+R$ and use $H^Tf=|H^Tf|e$ and $1+\beta\le2$.
The second inequality is \eqref{eq:common-absorption} with $\alpha=a$.

\subsection{A nearest point for all radii}\label{sec:nearest}

\begin{figure}[!htb]
\centering
\begin{tikzpicture}[x=1cm,y=1cm,font=\footnotesize,>=stealth,line cap=round,
 line join=round,dim/.style={<->,thin},pt/.style={circle,fill=black,inner sep=0pt,minimum size=3pt}]
 \begin{scope}
  \node[anchor=west] at (0,3.98) {\textbf{(a)}\enspace Minimizers and the nearest point};
  \filldraw[fill=black!6,draw=black!55] (2.12,1.30) circle (1.13);
  \node at (1.50,.75) {$P$};
  \coordinate (x) at (4.39,3.12);
  \coordinate (yi) at (1.44,2.18);
  \coordinate (yj) at (2.69,1.65);
  \coordinate (ys) at (3.25,1.30);
  \coordinate (w) at (5.38,1.30);
  \draw[densely dashed] (yi)--(x)--(yj);
  \draw[line width=.72pt] (ys)--(w) node[midway,above=2pt] {$d_P(w)$};
  \node[pt,label=above:$x$] at (x) {};
  \node[pt] at (yi) {};
  \node[above left,inner sep=2.5pt] at (yi) {$Y_i(x)$};
  \node[pt] at (yj) {};
  \node[below left,inner sep=1.8pt] at (yj) {$Y_j(x)$};
  \node[pt] at (ys) {};
  \node[below right,inner sep=2pt] at (ys) {$y_*(w)$};
  \node[pt,label=right:$w$] at (w) {};
 \end{scope}
 \begin{scope}[shift={(7.0,0)}]
  \node[anchor=west] at (0,3.98) {\textbf{(b)}\enspace The normal segment at $r=r_i$};
  \coordinate (y) at (1.60,.88);
  \coordinate (obs) at (3.75,3.22);
  \coordinate (bend) at (3.75,1.03);
  \coordinate (z) at (3.75,1.84);
  \coordinate (w) at (4.70,1.45);
  \coordinate (near) at (5.38,1.73);
  \draw[thin,densely dotted] (.36,3.22)--(obs) (.36,.88)--(3.75,.88)--(3.75,.34) (y)--(1.60,.34);
  \draw[dim] (.46,.88)--(.46,3.22) node[midway,left] {$|k_0|$};
  \draw[dim] (1.60,.42)--(3.75,.42) node[midway,below] {$h$};
  \draw[black!55,dashed] (y)--(obs);
  \draw[line width=1.0pt] (bend)--(obs);
  \draw[->,line width=.75pt] (3.75,2.44)--(3.75,2.72);
  \draw[dashed] (z)--(w)--(near);
  \node[pt] at (y) {};
  \node[below left,inner sep=2.5pt] at (y) {$y=Y_i(x)$};
  \node[pt,label=above:$x$] at (obs) {};
  \draw[fill=white] (bend) circle (1.4pt);
  \node[pt,label=left:$z$] at (z) {};
  \node[pt,label=below:$w$] at (w) {};
  \node[pt,label=right:$y_*(w)$] at (near) {};
 \end{scope}
\end{tikzpicture}
\caption{In (a) the weights can select different points at two radii.
For fixed $w$, the same nearest point $y_*(w)$ supplies a competitor
in both minima. In (b) the heavy segment lies on $z_\top=x_\top$.
The route from $x$ through $z,w$ to $y_*(w)$ bounds the competing distance
by $|x_n-z_n|+\dist(z,w)+d_P(w)$. Weighted minimality gives
$h^2+k_0^2\le\dist(x,y_*(w))^2+r^2 b_i(y_*(w))$, the inequality used in
\eqref{eq:normal-angle}.}
\label{fig:common-nearest}
\end{figure}
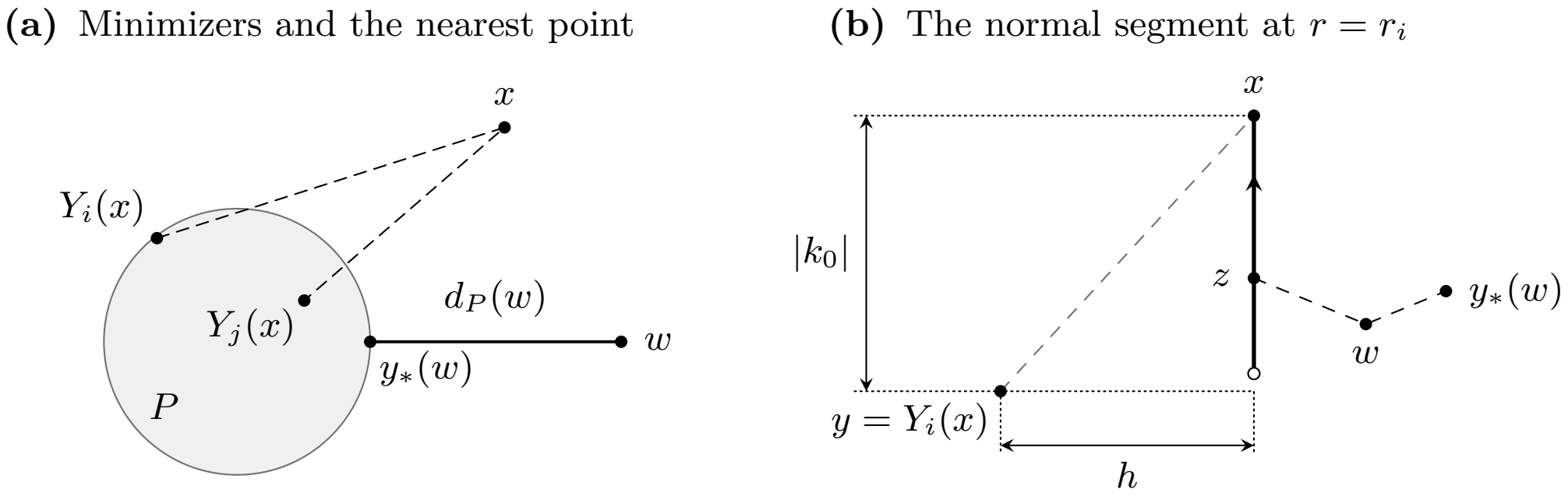

The density on the normal segment is bounded at each radius, but
adding those bounds would count all $|\mathcal J|$ radii. At each point of $P$ the total penalty satisfies $\sum_i\phi(b_i)\le M$.
The minimizers $Y_i(x)$ may change with $i$. For each integration point $w$ in the heat-kernel formula we
therefore test all the minima against the same nearest point of $P$.
Figure~\ref{fig:common-nearest} shows the competing points and the normal line
on which the comparison is used.

\begin{lemma}[A nearest point for all radii]\label{lem:normal-reserve}
Fix $t$ with $P\ne\varnothing$. For each $w$ choose one nearest
point $y_*(w)\in P$ for all radii. Its initial point is $X_t^{-1}y_*(w)$.
Write $d_P(w)=\dist(w,P)$ and set
\begin{equation}\label{eq:nearest-g}
 g_i(z,w)=\min\left\{1,\,
       \frac{d_P(w)+8\dist(z,w)}{r_i}+b_i(y_*(w))\right\}.
\end{equation}
For an active pair at $r=r_i$, write $h=|x_\top-y_\top|$ and
$k_0=x_n-y_n$ in any orthonormal splitting. On the line $z_\top=x_\top$,
\begin{equation}\label{eq:normal-angle}
 |x_n-z_n|\le |k_0|+h^2/(64r)
 \quad\Longrightarrow\quad h/r\le C_d\sqrt{g_i(z,w)} .
\end{equation}
Also $g_i(z,w)\ge1/4$ whenever $|x-z|\le r/8$.
\end{lemma}
\begin{proof}
Write $\nu_t=\ind_{\{W<M\}}g_t\dd y$. For $s>0$ the equivalence
$d_{P(t)}(w)<s\iff\nu_t(B_s(w))>0$ shows that the distance is Borel
in $(t,w)$ when $P(t)\ne\varnothing$. The nearest points thus have a Borel graph with nonempty compact
sections, as required in Section~\ref{sec:weights}.

It suffices to treat $g_i<1$, since $h\le2r$. Put
$\delta=h^2/(64r)+d_P(w)+\dist(z,w)$. The triangle inequality and
the hypothesis give $\dist(x,y_*(w))\le |k_0|+\delta$. Testing the
same minimum against $y_*(w)$ gives
\[
 h^2+k_0^2\le (|k_0|+\delta)^2+r^2 b_i(y_*(w)).
\]
Since $2|k_0|+\delta\le6r$, the excess over $k_0^2$ is at most
$6r\delta+r^2 b_i(y_*(w))$. Absorbing $6h^2/64$ proves
\eqref{eq:normal-angle}. If $|x-z|\le r/8$ and $g_i<1/4$, the same
competitor yields $v_i(x)\le(1/8+1/4)^2+1/4<1$, contrary to activity.
\end{proof}

The same competitor belongs to $P$ at every radius. Since $W\le M$ on $P$,
\[
 s_i:=b_i(y_*(w)),\qquad \sum_{i\in\mathcal J}\phi(s_i)
 =W(y_*(w))\le M=|\mathcal J|h_0 .
\] This bounds the sum of the contributions from the normal segments. For a fixed $C_0>0$ and nonnegative $J_i$, set
\[
 \mathcal I_t(J)=\sum_{i\in\mathcal J}\int_{\T^d}|Du(t,w)|_F
 \int_{\{d_P(z)\le C_0 r_i\}}
       h_{\tau_{\mathfrak b(i)}}(z-w)J_i(z,w)\dd z\dd w .
\]
This controls the same integrals with a localization factor
$k_{\mathfrak b(i)}(z-x_c)$ integrated in $x_c$, since $\int k_{\mathfrak b(i)}\le C_d$.
With $U=N/\Lambda^\theta$,
\begin{align}
 \mathcal I_t(\sqrt{g_i})&\le C_d(1+N/\sqrt\Lambda)D(t),
 \qquad \mathcal I_t(g_i)\le C_d(1+U)D(t),\label{eq:linear-reserve}\\
 \mathcal I_t(\ind_{\{g_i\ge c h^2\}})
 &\le C_{d,c}\,[h^{-2}+U h^{-2\theta}]D(t),
 \quad c'\sqrt{h_0}\le h\le C_d .\label{eq:threshold-reserve}
\end{align}
Here $c,c'>0$ are fixed, with $c'$ an absolute constant.
To see the geometric contribution, fix $w$. On $d_P(z)\le C_0r_i$,
\[
 g_i(z,w)\le G_i(z,w)+\min(1,s_i),\qquad
 G_i(z,w)=\frac{8\dist(z,w)}{r_i}
      +\frac{d_P(w)}{r_i}\ind_{\{d_P(w)\le(C_0+1)r_i\}} .
\]
Indeed $d_P(w)>(C_0+1)r_i$ forces $\dist(z,w)>r_i$ on this region.
For $\alpha=1/2,1$, the second term to the power $\alpha$ sums to a
bounded geometric series in $i$. The first has heat average at most
$C_d\eta^\alpha$ at each radius, since $\sqrt{\tau_{\mathfrak b(i)}}\le\eta r_i$.
Thus $\mathcal I_t(G_i^\alpha)\le C_dD(t)$ by $N\eta^\alpha\le1$.

Since $\theta\ge1/2$, the two expressions in \eqref{eq:weight-penalty} give
\[
\begin{aligned}
 \sum_i\sqrt{\min(1,s_i)}
 &\le |\mathcal J|\sqrt{h_0}+h_0^{-1/2}\sum_i\phi(s_i)
 \le 2|\mathcal J|\sqrt{h_0},\\
 \sum_i\min(1,s_i)&\le h_0^{\theta-1}\sum_i\phi(s_i)
 \le |\mathcal J|h_0^\theta .
\end{aligned}
\]
Together with $|\mathcal J|\lesssim N$ this proves \eqref{eq:linear-reserve}.
The bound $W(y_*)\le M$ alone permits $s_i=h_0/2$ at every radius, for which
$\sum_i\sqrt{s_i}=|\mathcal J|/\sqrt{2\Lambda}$. Any improvement
of this last power needs information on the minimizing weights
beyond the common bound on the total penalty.
For \eqref{eq:threshold-reserve}, the contribution of
$G_i\ge ch^2/2$ is bounded by $C h^{-2}D(t)$. The number of indices
with $s_i\ge ch^2/2$ is at most
$M/\phi(ch^2/2)\le C U h^{-2\theta}$ in the stated range.

\subsection{Local comparisons and the error in the initial average}\label{sec:local-comparisons}

Fix $(t,x_c,\mathfrak b)$. Decompose $\nu=(x-y)/r_i$ into scalar directions in
this fixed orthonormal basis, incorporating each sign in the direction $q$.
For any oriented path $z$ from $y$ to $x$,
\[
 q\cdot(u_{\mathfrak b}(y)-u_{\mathfrak b}(x))\le\int[-q^TF_{\mathfrak b}(z(s))\dot z(s)]_+\dd s .
\]
For a starting law $\lambda_{x,y}$ near $y$, let
$\langle G\rangle=\int G(z_0)\,\lambda_{x,y}(\dd z_0)$ and $V=q\cdot u_{\mathfrak b}$.
Using a path $z$ from $z_0$ to $x$ gives
\[
 V(y)-V(x)\le
 \underbrace{V(y)-\langle V\rangle}_{\text{error in the initial average}}
 +\underbrace{\left\langle\int[-q^TF_{\mathfrak b}(z(s))\dot z(s)]_+\dd s\right\rangle}
             _{\text{comparison from }z_0\text{ to }x}.
\]
For a combined component, the bound inside the average must hold for every selected vector $q$.

A term depending only on $y$ is integrated against $\mu_i$.
Near $x$ we use the first marginal, bounded by $\|\psi'\|_\infty\dd x$,
and along a path we use the enlarged cutoff of Section~\ref{sec:heat}.
In particular, the error in replacing $u$ by $u_{\mathfrak b}$ at both endpoints of \eqref{eq:cutoff-derivative} is at most $C_dN\eta(1+\Lambda)D(t)$.
Indeed $|x-y|/r_i\le2$, \eqref{eq:heat-first-moment} supplies a
factor $\eta r_i$, and \eqref{eq:marginal} bounds the second marginal
by $\Lambda\dd y$.

\subsection{Local mass of the second marginal and the global comparison}
\label{sec:assembly}

To estimate the error in an initial average near $y$, we need the mass of
the second marginal on balls smaller than $r_i$. The geometry of the
weighted minimum refines \eqref{eq:marginal} on these balls.
\begin{lemma}\label{lem:local-marginal}
For $0<\tau\le1$ and any $z$,
\begin{equation}\label{eq:local-marginal}
 \mu_i(B_{\tau r_i}(z))
 \le C_d(\tau r_i)^d
 \min\{\tau^{-d},\Lambda,\Lambda^\theta\tau^{\theta-1}\}.
\end{equation}
\end{lemma}
\begin{proof}
Put $r=r_i$ and $V(y)=\max_{x:\,1\le v_i(x)\le4}(v_i(x)-C_i(x,y))$.
If the index set is empty, $\pi_i=0$. Otherwise $V\le b_i$, with
equality at every active second endpoint. For $0<s\le1$ and $0<H\le r$
we first show
\begin{equation}\label{eq:layer}
 |B_H(z)\cap\{|V|\le s\}|\le C_d H^{d-1}\min(H,sr).
\end{equation}
For $s\le1/8$ a maximizing $x$ in this layer satisfies
$1-s\le |x-y|^2/r^2\le4+s$, in the local Euclidean coordinates. Choose a signed coordinate direction towards $x$ with projection
at least $c_dr$. Moving a distance $0<l<c'_dr$ in that direction
increases this competitor by at least $c_d l/r$. Two layer points
assigned to the same direction on such a line segment are therefore
at most $C_d sr$ apart. Each line in $B_H(z)$ needs only boundedly
many segments. Integrating across these lines and summing over the
$2d$ directions proves \eqref{eq:layer}. For $s\ge1/8$ use the volume
of the ball.

Let $B=B_{\tau r}(z)$. By \eqref{eq:layer},
\[
 |B\cap\{|V|\le s\}|\le C_d |B|\min\{1,s/\tau\}\qquad(s\ge0).
\]
Since $\phi'_+$ is nonincreasing, its superlevel sets are initial
intervals. Layer-cake integration of the last bound therefore gives
\[
 \int_B\phi'_+(|V(y)|)\dd y
 \le \frac{C_d|B|}{\tau}\int_0^\tau\phi'_+(s)\dd s
 = C_d|B|\frac{\phi(\tau)}{\tau}.
\]
At active second endpoints $V=b_i\ge0$. Equation~\eqref{eq:marginal}
now yields both density bounds, since
$\Lambda\phi(\tau)/\tau=\min\{\Lambda,\Lambda^\theta\tau^{\theta-1}\}$.
Finally each contributing $x$ lies in $B_{(2+\tau)r}(z)$, so the
first marginal gives $\mu_i(B)\le C_dr^d$. Taking the minimum
proves \eqref{eq:local-marginal}.
\end{proof}

With $\mathfrak b=\mathfrak b(i)$, the error in replacing $u$ by
$u_{\mathfrak b}$ in \eqref{eq:cutoff-derivative} is at most
$C_dN\eta(1+\Lambda)\A\le C_d\A$. It remains to prove the one-sided estimate
\begin{equation}\label{eq:signed-block-comparison}
 2\int_0^T\sum_{i\in\mathcal J}\int
 \frac{(x-y)\cdot[u_{\mathfrak b}(t,y)-u_{\mathfrak b}(t,x)]}{r_i^2}\dd\pi_i\dd t
 \le C_d\A
 \begin{cases}
 \sqrt N\,[\log\log N]^{1/4}, & d=2,\\
 \sqrt{N\log N}, & d\ge3 .
 \end{cases}
\end{equation}
For $d\ge3$, Section~\ref{sec:higher} combines \eqref{eq:local-marginal}
near the minimizing point, \eqref{eq:slant-occupation} on the oblique segment and
\eqref{eq:linear-reserve} on the normal segment. In the plane the oblique segment has just one tangential variable, and the density factor $s^{-1}$
has a logarithmic integral. To obtain the smaller planar factor,
Section~\ref{sec:planar} counts signed crossings of the same level curves
for several directions. Applying \eqref{eq:signed-block-comparison} to both the forward
and the time-reversed flow proves Proposition~\ref{prop:comparison}.

\section{The comparison estimate in higher dimensions}\label{sec:higher}

In \eqref{eq:signed-block-comparison} an oblique segment controls a scalar component
when its normal derivative can absorb the tangential error. A translated average controls the initial error at $y$. When $a_\perp(H,\nu)$ in
\eqref{eq:transverse-size} is bounded below, finitely many directions
suffice in every dimension. For the remaining pairs we choose a basis with $d-1$ vectors
$e_i$ satisfying $|H^Te_i|\ge b_*$. When $\nu$ is close to the
leading right singular direction, we compare the scalar components
associated with the remaining row separately. For larger tangential
distances, combining that row with one of the $d-1$ selected rows
supplies the required normal derivative. Section~\ref{sec:higher-parameters}
gives the choice of orthonormal basis and the precise threshold.

\subsection{Moving the center of a scalar average}\label{sec:moving-center}

\begin{lemma}[Scalar averages]\label{lem:scalar-moving-center}
Let $f$ be a smooth periodic scalar in dimension $m\ge1$. Write
$B_s=B_s(0)\subset\R^m$. Fix a smooth radial probability density
$J_1$ on $\R^m$ once for each dimension, supported
in the closed unit ball and positive on $B_{1/2}$. Set
$J_t(v)=t^{-m}J_1(v/t)$. To average at widths $s/2,s/4,\ldots$,
start with $K_s^{(1)}=J_{s/2}$. For $n\ge1$ set
\[
 K_s^{(n+1)}(v)=\int_{B_1} K_s^{(n)}(v-2^{-n-1}s h)J_1(h)\dd h,
 \qquad K_s(v)=\lim_{n\to\infty}K_s^{(n)}(v).
\]
We use the periodic extension of $f$ and write
\[
 f_s(z)=\int_{B_s} f(z+v)K_s(v)\dd v,\qquad U_s=\nabla f_s .
\]
For some integer $j_0=j_0(m)$ there are nonnegative continuous
Jensen gaps $D_s,\widetilde D_s$ and measurable unit directions $e_s(y)$
such that
\begin{equation}\label{eq:scalar-average-step}
 f_s(z)\le f_{2s}(z+3s e_s(y))+CsD_s(y),
 \qquad |z-y|\le4s,
\end{equation}
and
\begin{align}
 \sum_s\int_{\T^m}\bigl(D_s(y)+\widetilde D_s(y)\bigr)\dd y
 &\le C_m\|\nabla f\|_1,\label{eq:scalar-average-telescope}\\
 D_s(y)&\le C_m\widetilde D_s(w)
       \quad\text{if }|y-w|\le s.\label{eq:scalar-average-shift}
\end{align}
The sums in \eqref{eq:scalar-average-telescope} are over any
shifted dyadic chain. These assertions also hold for $-f$.

For $m=d\ge2$, fix a dyadic $0<\lambda\le1$ and take $f_i=S_{\tau_i}f$
with heat times $\tau_i\ge0$ nondecreasing with $r_i$. For each $y$
there is a center $c_i(y)$ within $3\lambda r_i$ of $y$ such that
\[
 f_i(y)\le\int_{B_{\lambda r_i}} f_i(c_i(y)+v)K_{\lambda r_i}(v)\dd v
             +E_i(y),\qquad E_i\ge0 .
\]
The point $c_i(y)+v$ lies in $B_{4\lambda r_i}(y)$ and its density
is bounded by $C_d(\lambda r_i)^{-d}$.
For the actual second marginals in \eqref{eq:local-marginal},
\begin{equation}\label{eq:scalar-capped}
 \sum_i \frac1{r_i}\int_{\T^d}E_i(y)\dd\mu_i(y)
 \le C_{d,\theta}\Lambda^{\theta(d-1)/(d-1+\theta)}\|\nabla f\|_1 .
\end{equation}
\end{lemma}

\begin{proof}
The kernels $K_s^{(n)}$ are even probabilities on $B_s$.
Their derivatives are bounded by those of the first factor $J_{s/2}$.
The summable translation lengths therefore give convergence in every
$C^k$, with $K_s(v)=s^{-m}K_1(v/s)$ and $f_{2s}=J_s*f_s$.
Let $L_s$ be the convolution of the factors $J_t$ for
$t=s/2,s,\ldots,2^{j_0-1}s$. Thus $L_s*U_{s/2}=U_{2^{j_0}s}$.
Put
\[
 D_s=L_s*|U_{s/2}|-|U_{2^{j_0}s}|
\]
and take $e_s(y)$ in the direction of $U_{2^{j_0}s}(y)$, with a
fixed unit choice at zero. By \eqref{eq:common-jensen}, $D_s(y)$
averages $|U_{s/2}|-e_s(y)\cdot U_{s/2}$. Choose $j_0=j_0(m)$
so large that $L_s$ is bounded below by $c_m s^{-m}$ on $B_{16s}$.
This follows by scaling from positivity of the factors on their
half-balls. Thus $J_{s/2}(w-\cdot)\le C_m L_s(y-\cdot)$ for
$|w-y|\le15s$, also after periodization. Convexity now gives
\[
 |U_s(w)|-e_s(y)\cdot U_s(w)\le C_mD_s(y).
\]
For $|h|\le1$ and every vector $v$,
$[-v\cdot(3e+h)]_+\le C(|v|-e\cdot v)$.
Integrate along $z+\tau s(3e_s(y)+h)$ for $0\le\tau\le1$.
Integration in $h$ yields
\[
 f_s(z)\le\int_{B_1} f_s\bigl(z+s(3e_s(y)+h)\bigr)J_1(h)\dd h
            +C_m sD_s(y).
\]
The integral is $f_{2s}(z+3s e_s(y))$, proving \eqref{eq:scalar-average-step}.
Increasing $j_0$ by a fixed integer defines
$\widetilde D_s$. The larger kernel at $w$
dominates the entire smaller kernel at $y$ when $|w-y|\le s$.
Using the minimizing direction for the larger-kernel Jensen gap as a
competitor in the smaller-kernel Jensen gap proves
\eqref{eq:scalar-average-shift}.

One telescoping sum covers both $f$ and its heat regularizations.
Fix $s/r$, put $f_r=S_{\tau(r)}f$ and write $D_{s,r}$ for its Jensen gap.
Set $\tau(r)=0$ for the unsmoothed case, and otherwise extend the
nondecreasing heat times constantly beyond the grid. Put
\[
 G_r=\int_{\T^m}\left|\int_{B_{s/2}}
         \nabla f_r(y+v)K_{s/2}(v)\dd v\right|\dd y .
\]
In the integrated identity \eqref{eq:common-jensen}, the coarse
width $2^{j_0}s$ is the fine width for $2^{j_0+1}r$.
The additional heat convolution at that radius contracts the $L^1$ norm, so
\[
 \int_{\T^m}D_{s,r}\dd y\le G_r-G_{2^{j_0+1}r}.
\]
Summing along the dyadic chain leaves at most $j_0+1$ fine terms,
each bounded by $\|\nabla f\|_1$. The same argument with the larger
kernel bounds $\widetilde D_{s,r}$ and proves
\eqref{eq:scalar-average-telescope}. For the directional averages in
Appendix~\ref{app:outer}, the pointwise argument applies on any line,
and each translation along a fixed line preserves measure on the ambient torus.

For $f_i$ let $e_{t,i}$ be the minimizing direction at width $t$.
At width $s$ the center is $y+3\sum_{t<s}t e_{t,i}(y)$, with the
sum taken on the dyadic chain ending at $s$. Its distance from $y$
is at most $3s$. Smoothness permits iteration of
\eqref{eq:scalar-average-step} from arbitrarily small scales.
At $s=\lambda r_i$ this gives $c_i(y)$ and the integral with
density $K_{\lambda r_i}$. Figure~\ref{fig:scalar-centers} separates
the motion of the center from the final integration about that center.

\begin{figure}[!htb]
\centering
\begin{tikzpicture}[x=1cm,y=1cm,font=\footnotesize,line join=round,line cap=round,>=stealth]
  \begin{scope}[shift={(.2,.2)}]
    \node[anchor=west] at (-.28,3.8) {\textbf{(a)}\enspace Dyadic translations};
    \coordinate (initial) at (0,1.12);
    \coordinate (first) at (.57,1.12);
    \coordinate (second) at (.855,1.6136345);
    \coordinate (third) at (1.970088,1.376614);
    \coordinate (end) at (4.019260,2.376111);
    \draw[densely dotted,semithick] (initial)--(first);
    \draw[->,semithick] (first)--(second);
    \draw[->,semithick] (second)--(third);
    \draw[->,semithick] (third)--(end);
    \foreach \point in {initial,first,second,third,end}{\fill (\point) circle (1.25pt);}
    \node[below left,inner sep=2pt] at (initial) {$y$};
    \node[above left,inner sep=2pt] at (.70,1.45) {$t=s/8$};
    \node[below,inner sep=2pt] at (1.46,1.45) {$s/4$};
    \node[above left,inner sep=2pt] at (3.17,1.97) {$s/2$};
    \node[right,inner sep=3pt] at (end) {$c_i(y)$};
  \end{scope}
  \begin{scope}[shift={(8.4,1.66)}]
    \node[anchor=west] at (-2.05,2.34) {\textbf{(b)}\enspace Region for the final average};
    \coordinate (origin) at (0,0);
    \coordinate (center) at (1.21635,.38013);
    \draw[dashed,black!68] (origin) circle (1.84);
    \filldraw[fill=black!13,draw=black] (center) circle (.46);
    \draw[densely dotted] (origin)--(center);
    \draw[thin] (origin)--(-1.28,-1.322);
    \node[fill=white,inner sep=1pt] at (-.68,-.70) {$4s$};
    \draw[thin] (center)--(1.48,.757);
    \node[above,inner sep=2pt] at (1.44,.78) {$s$};
    \fill (origin) circle (1.3pt) node[left,inner sep=2pt] {$y$};
    \fill (center) circle (1.3pt);
    \draw[thin] (center)--(1.08,-.24) node[below,inner sep=1.5pt] {$c_i(y)$};
  \end{scope}
\end{tikzpicture}
\caption{The moving center at the final width $s=\lambda r_i$.
Each solid arrow in (a) is $3t e_{t,i}(y)$ at the indicated width $t$.
The dotted segment collects the smaller steps. The full chain has
length $3\sum_{t<s}t=3s$. The shaded ball in (b) contains the kernel
support and adds at most $s$ to the distance from $y$.}
\label{fig:scalar-centers}
\end{figure}
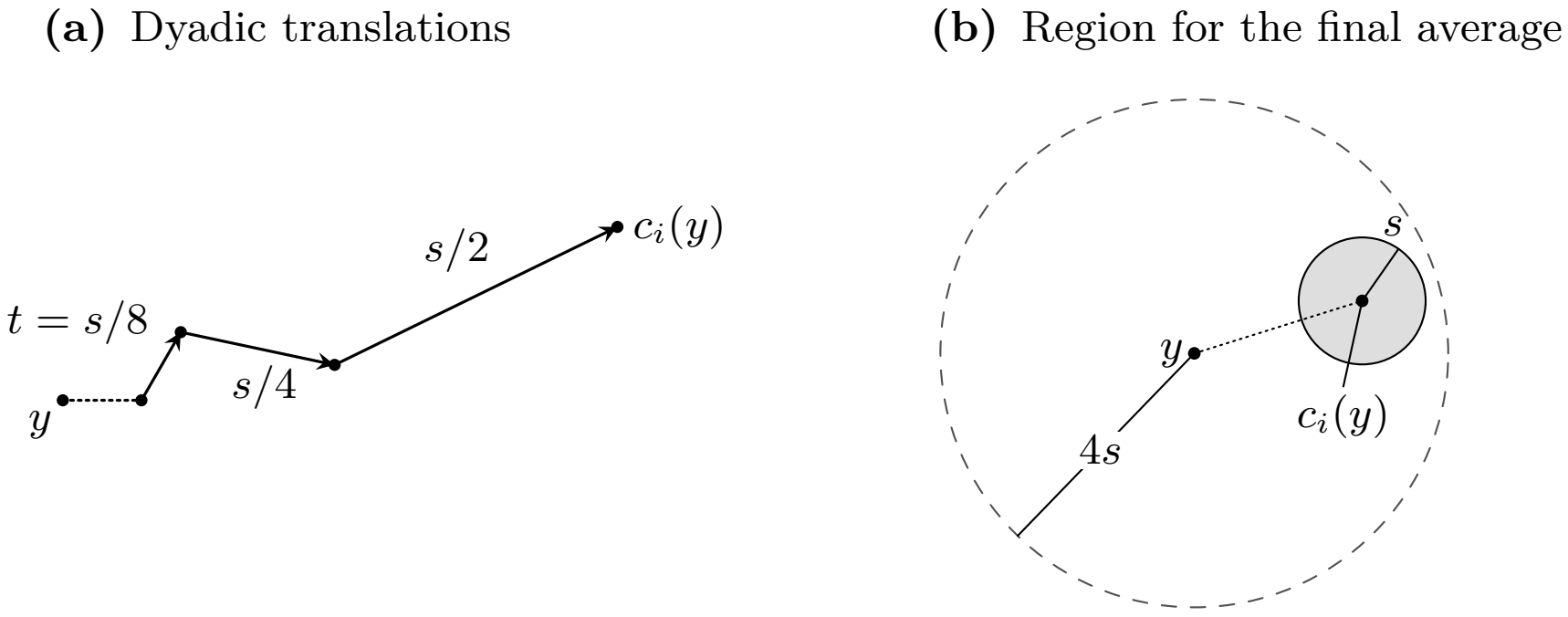

Summing the errors in \eqref{eq:scalar-average-step} gives
$E_i=C\sum_{s<\lambda r_i}s\,D_{s,i}$ over dyadic
$s/r_i$, with the Jensen gap taken for $f_i$. Fix $\sigma=s/r_i$.
Integrate \eqref{eq:scalar-average-shift} against
$|B_s|^{-1}\ind_{B_s(y)}(w)\dd w\dd\mu_i(y)$. By Fubini and
\eqref{eq:local-marginal}, $\int D_{s,i}(y)\dd\mu_i(y)$ is bounded by
\[
 C_{d,\theta}\min\{\sigma^{-d},\Lambda^\theta\sigma^{\theta-1},\Lambda\}
 \int_{\T^d}\widetilde D_{s,i}(w)\dd w .
\]
At fixed $\sigma$ telescoping in heat time bounds the sum of the last
integrals by $C_d\|\nabla f\|_1$. Put
$\sigma_*=\Lambda^{-\theta/(d-1+\theta)}$. Summing over the dyadic
ratios $\sigma=2^{-n}\lambda$, $n\ge1$, gives
\[
\begin{aligned}
 \sum_{\sigma<\lambda}\sigma\min\{\sigma^{-d},
             \Lambda^\theta\sigma^{\theta-1},\Lambda\}
 &\le \Lambda^\theta\sum_{\sigma\le\sigma_*}\sigma^\theta
              +\sum_{\sigma>\sigma_*}\sigma^{1-d}\\
 &\le C_{d,\theta}\bigl(\Lambda^\theta\sigma_*^\theta+
                  \sigma_*^{1-d}\bigr)
 =2 C_{d,\theta}\Lambda^{\theta(d-1)/(d-1+\theta)} .
\end{aligned}
\]
Both series are geometric since $\theta>0$ and $d\ge2$. This proves
\eqref{eq:scalar-capped}, including when $\sigma_*\ge\lambda$.
\end{proof}

\smallskip\noindent\emph{Straight segments from a ball average.}
Fix a dyadic $\lambda>0$ as in Lemma~\ref{lem:scalar-moving-center}. At an active pair
let $r=r_i$ and integrate over $Z=c_i(y)+v$ with density $K_{\lambda r}(v)$. Since
$|Z-y|\le4\lambda r$ and $|x-y|\le2r$, the conditional density of
$z=x+s(Z-x)$ for $0<s\le1$ is at most
\begin{equation*}\tag{S}\label{eq:ball-segment}
 C_{d,\lambda}(sr)^{-d}\ind_{B_{(2+4\lambda)sr}(x)}(z).
\end{equation*}
Integrating in $x$ against the bounded first marginal in \eqref{eq:active-plan}
cancels $(sr)^{-d}$. Since $|\dd z|/r\le(2+4\lambda)\dd s$, the normalized
occupation density is bounded at each radius. If $|x-y|/r+4\lambda\le1/8$,
the whole segment also satisfies $g_i(z,w)\ge1/4$ by Lemma~\ref{lem:normal-reserve}.

\subsection{A finite family of scalar directions}\label{sec:finite-directions}

At an active minimizing pair put $\nu=(x-y)/r$ and define
\begin{equation}\label{eq:transverse-size}
 a_\perp(H,\nu)
 :=|\nu|\|P_{\nu^\perp}H^T\|_{\mathrm{op}},
 \qquad a_\perp(H,0):=0.
\end{equation}
The matrix $H=H_{\mathfrak b}(t,x_c)$ is the normalized coarse matrix of
Section~\ref{sec:heat}.

\begin{lemma}[Finite-direction comparison]\label{lem:finite-direction-comparison}
Let $d\ge2$ and $0<\delta\le1$. On the active pairs with
$a_\perp(H,\nu)\ge\delta$, the contribution to
\eqref{eq:cutoff-derivative} after heat smoothing is bounded by
\begin{equation}\label{eq:finite-direction-cost}
 C_{d,\theta}\left[
 \Lambda^{\theta(d-1)/(d-1+\theta)}
 +\delta^{-2d}\log N+\delta^{-2}(1+U)
 \right]\A,\qquad U=N/\Lambda^\theta .
\end{equation}
The same bound holds on any subcollection of these pairs.
\end{lemma}

\begin{proof}
Normalize two nonzero $d\times d$ matrices $U,V$ to operator norm one.
For each normalized pair there is an orthonormal basis $(q_j)$ avoiding
$\ker U\cup\ker V$ in every column: almost every orthogonal basis has
this property, since each kernel is a proper subspace. By continuity,
the positive minimum of $|Uq_j|$ and $|Vq_j|$ over the columns drops
by at most half on some neighborhood of the pair. A finite subcover
of the compact set of normalized pairs gives a finite list of bases
and a common lower bound $c_d>0$ depending only on $d$.
Choose the first basis meeting both bounds. This choice is Borel.

Apply this construction to $U=H^T$ and
$V=P_{\nu^\perp}H^T$. For each selected $q$, write
\[
 e=H^Tq/|H^Tq|,\qquad
 h=r|P_{e^\perp}\nu|\ge c_d\delta r,
 \qquad |H^Tq|\ge c_d.
\]
Expand $\nu$ in this orthonormal basis and include both signs of each
vector in the finite list. The resulting nonnegative coefficients sum to
at most $\sqrt d\,|\nu|\le2\sqrt d$. At fixed signed $q$, the normal
$e$ depends on the localization parameters, but not on $x$.

Choose a dyadic $\lambda\simeq c_d\delta^2$ and
$\beta=c'_d\delta$, with fixed sufficiently small
constants. Apply Lemma~\ref{lem:scalar-moving-center} to $q\cdot u$
with heat times $\tau_{\mathfrak b}$, which are nondecreasing with $r$.
By \eqref{eq:scalar-capped} the error in the initial average, summed over the entire
fixed family of signed directions, is at most
$C_{d,\theta}\Lambda^{\theta(d-1)/(d-1+\theta)}\A$.
The errors depend only on $y,r$ and the fixed direction, so the
probability density of the localization center integrates to one.

In the remaining integral put $Z_0=c_i(y)+v$, with
$v\in B_{\lambda r}$ integrated against $K_{\lambda r}(v)\dd v$.
Then $|Z_0-y|\le4\lambda r$ and the density is at most
$C_d(\lambda r)^{-d}$. From $Z_0$ use the oblique segment
\eqref{eq:slant}, with normal $e$, comparison sign $+1$ and
slope $\beta$, and then follow the normal line to $x$.
Write $F=Du_{\mathfrak b}$, $m=|F|_F$, $R=F-mH$ and $D_F=m-H:F$.
The negative part of the directional derivative per unit tangential length is at most
\[
 (|P_{e^\perp}F^Tq|-\beta q^TFe)_+
 \le(C_d|R|-c_d\beta m)_+
 \le C_d\beta^{-1}D_F,
\]
by \eqref{eq:common-absorption} with $\alpha=\beta$. The auxiliary point lies in the box of
Section~\ref{sec:slants} with $a=2$, $\rho=\lambda$. For $d\ge3$,
\eqref{eq:slant-occupation} bounds the density of the normalized path occupation measure
by $C_d\lambda^{-(d-1)}$. For $d=2$, Appendix~\ref{app:slant} bounds this density
by $C\lambda^{-1}(1+\log(2/\lambda))$.
In either case the contribution after multiplication by $\beta^{-1}$ is at most
$C_d\delta^{-2d}$. Apply \eqref{eq:heat-defect-budget}.

The tangential length $L$ of the oblique segment is at most $h+4\lambda r$.
Since $h\ge c_d\delta r$, the choices of $\lambda$ and $\beta$
give $4\lambda r+\beta L\le h^2/(64r)$ when their dimensional
constants are small enough.
Every point of the normal segment satisfies
\eqref{eq:normal-angle}, so
$1\le C_d\delta^{-2}g_i(z,w)$ there.
The normalized occupation measure of this segment has bounded density. At fixed
$z_{\top}=x_{\top}$ the possible $x_n$ occupy an interval
of length at most $C_dr$.
The linear-$g$ estimate \eqref{eq:linear-reserve}
gives the last term in \eqref{eq:finite-direction-cost}.
\end{proof}

\subsection{Orthonormal bases and dimensional parameters}\label{sec:higher-parameters}

For the rest of the section put $k=d-1\ge2$ and use
\begin{equation}\label{eq:higher-new-parameters}
 \theta=\tfrac12,\qquad \Lambda=N/\log N,\qquad
 h_*=\sqrt{(\log N)/N}=\Lambda^{-1/2},\qquad \eta=N^{-2}.
\end{equation}
Take a sufficiently small fixed $\delta_d=\delta_d(d)>0$.
Lemma~\ref{lem:finite-direction-comparison} handles
$a_\perp(H,\nu)\ge\delta_d$. In \eqref{eq:finite-direction-cost} the first term is at most
$\sqrt\Lambda$, since $(d-1)/(2d-1)<1/2$. The other two terms
are $O_d(\log N+N/\sqrt\Lambda)$.
The remaining pairs have
$a_\perp(H,\nu)<\delta_d$. For $\nu\ne0$ this gives

\begin{equation}\label{eq:small-transverse-consequences}
 |P_{(H^Tf)^\perp}\nu|\le C_d\delta_d
       \quad\text{if }|H^Tf|\ge b_*(d)>0,
 \qquad |\nu|\sigma_2(H)\le a_\perp(H,\nu).
\end{equation}
Here $f$ is a unit vector. The first bound follows from
$|P_{(H^Tf)^\perp}\nu|=|\nu|\,|P_{\nu^\perp}H^Tf|/|H^Tf|$.
The rank-one approximation $P_{\R\nu}H^T$ gives the second by
\cite[Problem~III.6.3, p.~75]{Bhatia}. In particular, applying the first
bound with a leading left singular vector shows that the tangential
distance relative to the leading right singular vector is at most
$C_d\delta_d r$.

\begin{lemma}\label{lem:higher-frames}
Let $d\ge2$. If $\operatorname{tr}H=0$ and $|H|_F=1$, there is an orthonormal
basis $(e_i)$ with $e_i^THe_i=0$ and at least $d-1$ row norms
$|H^Te_i|\ge d^{-1/2}$. There is also a zero-diagonal orthonormal
basis in which all the row norms are at least $c_d\sigma_2(H)$.
\end{lemma}
Appendix~\ref{app:matrix} derives both bases from simultaneous
hollowization and gives the quantitative second bound.
The defining conditions for both bases give Borel graphs with compact
sections in $O(d)$, as do the conditions for the ordered singular bases below
and the planar orthonormal coordinates in Section~\ref{sec:plane-frame}.

At fixed $(t,x_c)$ and a fixed block, write $H=H_{\mathfrak b}(t,x_c)$
and $F=F_{\mathfrak b}(t,z)$ at a fine point $z$. Choose an ordered
singular decomposition
\[
 H=U\operatorname{diag}(h_1,\ldots,h_d)V^T,
 \qquad h_1\ge\cdots\ge h_d\ge0,
 \qquad b:=V_1,\quad \widehat F:=U^TFV.
\]
Fix a positive constant $c_{\rm bas}$ for which the second
assertion of Lemma~\ref{lem:higher-frames} holds with row
bounds $c_{\rm bas}\sigma_2(H)$. As in \eqref{eq:strong-cone},
$c_1=2^{-12}$. For the endpoint distances take
$C_{\rm end}=4+84\sqrt k$.

\paragraph{The remaining basis vector.}
In the first basis of Lemma~\ref{lem:higher-frames}, choose $d-1$ vectors $e_1,\ldots,e_{d-1}$ satisfying $|H^Te_i|\ge d^{-1/2}$ and denote the remaining basis vector by $e_0$. Orient it so that
$b\cdot e_0\ge0$. Assume for this estimate that
$h_2\le1/(2d)$. The zero diagonal and these row bounds imply
\begin{equation}\label{eq:higher-weak-frame}
 |P_{b^\perp}e_0|\le C_dh_2,\qquad b\cdot e_0\ge1-C_dh_2^2,
 \qquad |U_1\cdot e_0|\le C_dh_2^2.
\end{equation}
Indeed, for $1\le i\le d-1$ the row bound gives
$|U_1\cdot e_i|\ge c_d$. The zero diagonal then gives $|b\cdot e_i|\le C_dh_2$,
so $e_0$ is $O(h_2)$ from $b$. Since the tail of $H$ vanishes on $b$,
its value on $e_0$ is $O(h_2^2)$, and $e_0^THe_0=0$ proves the
last estimate. Fix constants $C_{\rm fr}\ge1$,
$c_{\rm fr}\in(0,1]$, and $t_{\rm fr}\in(0,1/(2d)]$
from these estimates such that, whenever $h_2\le t_{\rm fr}$,
\[
 |P_{b^\perp}e_0|\le C_{\rm fr}h_2,\quad
 |U_1\cdot e_0|\le C_{\rm fr}h_2^2,\quad
 b\cdot e_0\ge\tfrac12,\quad
 \min_{i\ne0}|U_1\cdot e_i|\ge c_{\rm fr}.
\]

\paragraph{A cone estimate for a combined component.}
Let $c_{\rm g}=c_{\rm fr}/(8\sqrt k)$. We choose a dimensional
$\Lambda_d$ large enough for the following estimate and for the basis
bounds in Section~\ref{sec:higher-grouped}. For each aperture $a$ set
\begin{equation}\label{eq:higher-group-defect}
 c_a=1+(d-1)a^2/\Lambda_d^2,
 \qquad \Psi_a^+(F)=\max\{\|F\|_*,c_a|F|_F\},
 \qquad D_a^+=\Psi_a^+(F)-c_aH:F.
\end{equation}
For a fixed vector $q$ write $V_q=q\cdot u_{\mathfrak b}$ and
$\sigma=\sgn(q\cdot U_1)$. Assume
\begin{equation}\label{eq:higher-Lambda-choice}
 \begin{gathered}
  0<a\le2,\qquad h_2\le\min\{t_{\rm fr},a^2/\Lambda_d^2\},\\
  |q|\le3,\qquad c_{\rm g}a/2\le|q\cdot U_1|\le4a .
 \end{gathered}
\end{equation}
Then $\|H\|_*\le c_a$, so $D_a^+$ is a linearization error of the form
\eqref{eq:calibrated-defect}. The estimate we use on the oblique segment is
\begin{equation}\label{eq:higher-group-cone}
 \sup_{\beta\in[c_1a,2c_1a]}
 (|\nabla_{b^\perp}V_q|-\beta\partial_{\sigma b}V_q)_+
 \le C_{\rm cmp}D_a^+.
\end{equation}
Here $C_{\rm cmp}$ depends only on $d$. Indeed, the leading component
of $q$ gives a positive normal derivative of order $am$ up to an
error $C_d|R|_F$. The tangential derivative is bounded by the nuclear
tail \eqref{eq:nuclear-tail} and $C_da|R|_F$.
Appendix~\ref{app:matrix} gives the absorption and fixes $\Lambda_d$.

\paragraph{Fixed thresholds.}
With $\Lambda_d$ fixed, set
\begin{equation}\label{eq:higher-dimensional-choices}
 \begin{split}
 t_0&:=\min\{t_{\rm fr},(128C_{\rm end}^2\Lambda_d^2)^{-1}\},\\
 b_*&:=\min\{d^{-1/2},c_{\rm bas}t_0\}.
 \end{split}
\end{equation}
On the remaining set $a_\perp(H,\nu)<\delta_d$, use the second basis of
Lemma~\ref{lem:higher-frames} if $h_2\ge t_0$ and its first basis otherwise.
In either basis the selected rows have norm at least $b_*$. For $h_2<t_0$ the
reference aperture is
\[
 a_{\rm ref}=\Lambda_d
 \begin{cases}
 h_*,& h_2\le h_*^2,\\
 \sqrt{s},& h_*^2<h_2<t_0,\quad s/2<h_2\le s,\quad s\in2^{\mathbb Z}.
 \end{cases}
\]
\begin{center}\small
\renewcommand{\arraystretch}{1.18}
\begin{tabular}{@{}p{.309\linewidth}@{\hspace{.022\linewidth}}p{.463\linewidth}@{\hspace{.018\linewidth}}p{.165\linewidth}@{}}
\hline
\textbf{Condition}&\textbf{Components compared}&\textbf{Estimate}\\ \hline
$h_2\ge t_0$ & All $d$ row norms are at least $b_*$. & \S\ref{sec:strong}\\
$h_2<t_0$, $|P_{b^\perp}\nu|\le a_{\rm ref}$ &
\raggedright Compare the selected $d-1$ components separately. Expand $e_0$ in the vectors $f_j$ of
\eqref{eq:higher-weak-output}. & \S\ref{sec:strong}, \S\ref{sec:weak-small}\\
$h_2<t_0$, $|P_{b^\perp}\nu|>a_{\rm ref}$ &
\raggedright Combine the remaining row with one selected row. Estimate the other $d-2$ separately. &
\S\ref{sec:higher-grouped}, \S\ref{sec:strong}\\ \hline
\end{tabular}
\end{center}

For $a\ge h_*$ set
\begin{equation}\label{eq:width}
 \rho(a)=c_da(h_*/a)^{1/(2k)},\qquad
 \sum_a\sqrt{\rho(a)/a}\le C_d,\qquad
 \sum_a a^{k-1}/\rho(a)^k\le C_d/h_* .
\end{equation}
The sums run over values of $a$ in a geometric progression of ratio $2$ or $\sqrt2$, bounded
above by a dimensional constant. The terms of the last series are
$C_da^{-1}(a/h_*)^{1/2}$. The factor $c_d$ is chosen small enough
for the tangent and normal offsets below.

For the initial segment, fix the reference orthonormal basis, class and sign. Average over an offset in a box of tangential width $\rho r$ and normal width $\rho h r$
with density at most $C_d/[(\rho r)^d h]$, where $0<h\lesssim_d1$.
At fraction $0<\lambda\le1$ the dilated density is bounded by
$C_d/[(\lambda\rho r)^d h]$. For a fixed point $z$ the possible starting points
lie in a box covered by $C_d h^{-(d-1)}$ balls of radius
$C_d\lambda\rho h r$. The same cover applies to translations bounded
in box units and to oblique coordinates with bounded distortion in those units.
By \eqref{eq:local-marginal} with $\theta=1/2$, the resulting density
after integration against $\mu_i$ is at most
\[
 \frac{C_d}{(\lambda\rho r)^d h}\,
 h^{-(d-1)}(\lambda\rho h r)^d
 \sqrt{\frac{\Lambda}{\lambda\rho h}}
 = C_d\sqrt{\frac{\Lambda}{\lambda\rho h}} .
\]
Here $\rho$ has the small dimensional prefactor in \eqref{eq:width}.
The speed bound $C_d\rho r$ and the normalization $1/r$ give
\[
 \rho\int_0^1\sqrt{\frac{\Lambda}{\lambda\rho h}}\dd\lambda
 =2\sqrt\Lambda\sqrt{\rho/h}.
\]
A component of size $\mu$ therefore contributes at most
\begin{equation}\label{eq:prefix-density}
 C_d\mu\sqrt\Lambda\sqrt{\rho/h}\int_* E
\end{equation}
for any nonnegative majorant $E$ of the negative part of the directional derivative, with the
usual enlarged localization.

We will use the same summation for the selected rows and for a combined component.
Suppose the negative part of the directional derivative, including the component coefficient,
is bounded by $\rho(a)r G_a$ in the unit-interval parametrization
of the initial segment and by $L(x,z_0)G_a$ on the oblique segment. Suppose also that
$\int_* G_a\le C_d\A\log N$ on the eligible centers at each fixed
$a$. If $h=a$, \eqref{eq:prefix-density} for the first segment and
\eqref{eq:slant-occupation} for the second give the total bound
\[
 C_d\sum_a\left(\sqrt\Lambda\sqrt{\rho(a)/a}
       +\frac{a^{k-1}}{\rho(a)^k}\right)\int_*G_a
 \le C_d(\sqrt\Lambda+h_*^{-1})\A\log N ,
\]
where each integral is restricted to the eligible centers.
The last inequality is exactly \eqref{eq:width}.
The normal segment will use the nearest-point bound.

For a component of size at most $h_*$, use both signs of the coordinate
vectors and a fixed dyadic ball width $\lambda r$. For a bounded number of
rows, \eqref{eq:scalar-capped} for the initial errors and \eqref{eq:ball-segment}
at each of the $O(N)$ radii give a total of $C_d h_*(\sqrt\Lambda+N)D(t)$.

\subsection{Rows with norm bounded below}\label{sec:strong}

For a unit basis vector $f$ with $|H^Tf|\ge b_*$, put $e=H^Tf/|H^Tf|$ and
$\omega=\sgn(\nu\cdot f)$. Let $a/2<|P_{e^\perp}\nu|\le a$.
Since $f\perp e$, the coefficient $\mu=|\nu\cdot f|$ is at most
$a$. For $a<h_*$ use the small-component estimate just
proved. Otherwise let $B_\top$ be the unit ball in $e^\perp$.
At path parameter $0\le\lambda\le1$, the average of a bounded Borel function
$G$ is
\[
 \frac{1}{c_1|B_\top|}\int_{c_1}^{2c_1}\!\int_{B_\top}
 G\bigl(y+\omega\lambda\rho(a)r(v+\beta a e)\bigr)\dd v\dd\beta .
\]
To compare $\omega[f\cdot u_{\mathfrak b}(y)-f\cdot u_{\mathfrak b}(x)]$, use this auxiliary point,
then \eqref{eq:slant} with $v=f\cdot u_{\mathfrak b}$, $\sigma=\omega$ and
slope $c_1a$, followed by the final
normal segment. On the first two segments \eqref{eq:strong-cone}
gives $\mu E_a\le a E_a\le C_dD_F$ per unit length of the tangential
motion (per $\rho(a)r$ on the initial step). Thus the preceding
summation applies with $G_a=C_dD_F$. The shift in normal coordinate
from $y$ to the start of the final segment is at most
$[2c_1a\rho+c_1a(a+\rho)]r\le a^2r/256$.
On the final line \eqref{eq:normal-angle} therefore bounds $\mu$
by $C_d\sqrt{g_i}$. For a fixed row these classes partition the points $x$, and fixing $z_\top=x_\top$ leaves a normal interval
of length $C_dr$. Thus \eqref{eq:linear-reserve} bounds the weighted contribution
along the normal segments, summed over all classes.

\subsection{The remaining row at small tangential distance}\label{sec:weak-small}

Use the singular coordinates fixed above and define the
matrix norm and a subgradient at $Q_{\mathfrak b}$
\begin{equation}\label{eq:higher-spectral}
 \begin{aligned}
 \Phi(F)=\sum_{i=1}^d(d-i+1)\sigma_i(F),\qquad
 &Z=U\operatorname{diag}(d,d-1,\ldots,1)V^T,\\
 D=\Phi(F)-Z:F,\qquad &D_0=D_F+D.
 \end{aligned}
\end{equation}
Write $K_j(F)=\sum_{i=1}^j\sigma_i(F)$. Then
$\Phi=\sum_{j=1}^d K_j$. Fan's formula \cite[Theorem~1, (4), p.~762]{Fan}, in its formulation using two orthonormal bases \cite[Problem~III.6.6, p.~76]{Bhatia}, gives
$K_j(F)\ge\sum_{i=1}^j\widehat F_{ii}$, with equality at the
reference $Q_{\mathfrak b}$. Summing gives the stated subgradient at repeated
and zero singular values as well. The $j=d$ summand shows that
$D_*=\|F\|_*-\operatorname{tr}\widehat F\le D$.
All the bounds for the summed linearization errors below are for fixed norms, as in
Lemma~\ref{lem:heat-budget}.

\begin{lemma}\label{lem:higher-spectral}
Put $A_i=\max_{j\ge i}(\widehat F_{jj})_+$. Then
\begin{equation}\label{eq:higher-offdiag}
 0\le A_i-(\widehat F_{ii})_+\le C_dD,\qquad
 \frac{|\widehat F_{ij}|^2}{A_i+A_j+|\widehat F_{ij}|}\le C_dD\quad(i\ne j).
\end{equation}
For a fixed $C_0\ge1$, if $q_iw_i\ge q_i^2$ and
$|w_i|\le C_0\sum_{j\le i}|q_j|$, then
\begin{equation}\label{eq:higher-triangular}
 q^T\widehat Fw\ge\frac12\sum_iA_iq_i^2-C_{d,C_0}D|q|^2.
\end{equation}
\end{lemma}
In \eqref{eq:higher-offdiag} a zero numerator and denominator give
a zero quotient. These estimates let us absorb the off-diagonal
terms of $q^T\widehat Fw$ into its positive diagonal part. The
two-coordinate calculation is given in Appendix~\ref{app:matrix}.

For $h_2\ge t_0$, all rows satisfy the lower norm bound and are covered by Section~\ref{sec:strong}. Suppose henceforth that
$h_2<t_0$ and use the remaining basis vector $e_0$ fixed above.
With $\xi=He_0$ and $\xi_i=U_i\cdot\xi$, define
\begin{equation}\label{eq:higher-weak-output}
 f_2=U_2-(\xi_2/\xi_1)U_1,\qquad
 f_j=U_2+U_j-((\xi_2+\xi_j)/\xi_1)U_1\quad(3\le j\le d).
\end{equation}
Here $\xi_1\ge c_d$ and $|\xi_i|\le C_dh_2^2$ for $i\ge2$.
These vectors form a uniformly conditioned basis of $\xi^\perp$,
$e_0=\sum_{j=2}^dc_jf_j$ with $\sum|c_j|\le C_d$, and
\begin{equation}\label{eq:higher-zero-normal}
 f_j^THe_0=0.
\end{equation}

For $f=f_j$, let $I_2=\{2\}$ and $I_j=\{2,j\}$ for
$j\ge3$. Define $\mathcal Q_f\subset b^\perp$ by
\[
 \mathcal Q_f=\left\{\sum_{i=2}^dw_iV_i:
   2\le w_i\le3\ (i\in I_j),\quad
   -1\le w_i\le1\ (i\notin I_j)\right\},
\]
where volume is measured in the tangent hyperplane.
For every $W\in\mathcal Q_f$ we have
\begin{equation}\label{eq:higher-weak-coercivity}
 A_W:=f^TFW\ge c_d(\widehat F_{22})_+-C_dD_0,
 \qquad B_f:=f^TFe_0,\quad |B_f|\le C_d|R|.
\end{equation}
To estimate the tail, restrict the variational formula for each
$K_j$ to bases whose first vectors are the first singular directions
of $H$. This gives
$K_j(F)\ge\widehat F_{11}+K_{j-1}(\widehat F_{2:d,2:d})$, with $K_0=0$.
Subtract the ordered diagonal supporting functional and sum in $j$. The linearization error of
the tail is therefore at most $D$. Apply \eqref{eq:higher-triangular} in that tail with
$q=(\ind_{I_j}(i))_{i=2}^d$, taking the coordinates of $W$
in $[2,3]$ for $i\in I_j$ and in $[-1,1]$ otherwise.
The $U_1$ coefficient is $O_d(h_2^2)$ and $U_1^THW=0$, so the error
is at most $C_d h_2|R|_F$. For $m>0$,
$mh_2\le (\widehat F_{22})_++|R|_F$ gives
$mh_2^2\le2(\widehat F_{22})_++4D_F$.
By \eqref{eq:common-absorption} the error is at most
$\varepsilon mh_2^2+C_{d,\varepsilon}D_F$.
Choose $\varepsilon$ to retain half the positive diagonal term.
The case $m=0$ is immediate.
The second assertion follows from \eqref{eq:higher-zero-normal}.

Here $|P_{b^\perp}\nu|\le a_{\rm ref}$. With the reference classes of
Section~\ref{sec:higher-parameters}, put $a=a_{\rm ref}/\Lambda_d$, so
$|P_{b^\perp}(x-y)|\le\Lambda_d a r$. For each vector
$f=f_j$ in \eqref{eq:higher-weak-output}, with coefficient
$(\nu\cdot e_0)c_j$, include its sign in $\omega$.

For the classes with $h_2>h_*^2$ define
\begin{equation}\label{eq:higher-soft}
 \Psi_s(F)=\max\{\Phi(F),(d+c_*s)|F|_F\},\qquad
 E_s=D_F+\Psi_s(F)-Z:F,\qquad c_*=(d-1)/8.
\end{equation}
Since $t_0\le1/(2d)$ and $s/2<h_2\le s$,
\[
 \Phi(H)\ge d-d(d-1)h_2^2+(d-1)h_2
       \ge d+(d-1)s/4.
\]
Thus $Z$ supports $\Psi_s$ at the reference and $E_s\ge D_0$.
At fixed $s$ its integral is at most $C_d\A\log N$ on this class.
The ordered diagonal bounds in \eqref{eq:higher-offdiag} give
$Z:F\le dm+C_d[(\widehat F_{22})_++D]$. Since
$\Psi_s(F)\ge(d+c_*s)m$, it follows that
$sm\le C_d[(\widehat F_{22})_++E_s]$. Substitution in
\eqref{eq:higher-weak-coercivity} gives the lower bound
\begin{equation}\label{eq:higher-soft-coercivity}
 A_W\ge c_dsm-C_dE_s .
\end{equation}

\begin{figure}[!htb]
\centering
\begin{tikzpicture}[x=1cm,y=1cm,font=\footnotesize,
  line cap=round,line join=round,>=stealth]
 \begin{scope}
  \node[anchor=west,inner sep=0pt] at (0,4.12)
    {\textbf{(a)}\enspace Path for a direction $f_j$};
  \draw[->,thin] (.28,2.35)--(.28,3.15)
    node[above,inner sep=1.5pt] {$b$};
  \draw[densely dashed,gray] (1.35,3.02)--(6.05,3.02);
  \filldraw[fill=black!13,draw=black!55]
     (1.38625,.96)--(2.03625,.96)--(2.07375,1.20)--(1.42375,1.20)--cycle;
  \draw[black!55,line width=2.1pt] (4.39,1.19)--(5.72,1.19);
  \draw[->,thick] (.105,1.08)--(1.73,1.19);
  \draw[->,thick] (1.73,1.19)--(5.13,1.19);
  \draw[->,thick] (5.13,1.19)--(5.4159375,3.02);
  \draw[->,thick] (5.4159375,3.02)--(2.42,3.02);
  \foreach \x/\y in {.105/1.08,1.73/1.19,5.13/1.19,5.4159375/3.02,2.42/3.02}
     \fill (\x,\y) circle (1.35pt);
  \node[below,inner sep=2.5pt] at (.105,1.04) {$y$};
  \node[above,inner sep=2.5pt] at (1.58,1.24) {$z_0$};
  \node[above,inner sep=2.5pt] at (4.94,1.25) {$z_*$};
  \node[above,inner sep=2.5pt] at (5.46,3.04) {$\widehat z$};
  \node[above,inner sep=2.5pt] at (2.36,3.04) {$x$};
  \node[above,inner sep=2pt] at (3.92,3.06) {$z\cdot b=x\cdot b$};
  \node[anchor=west,align=left,inner sep=1.5pt] at (5.44,2.08)
    {parallel\\[-1pt]to $e_0$};
  \node[above,align=center,inner sep=1.5pt] at (3.32,1.32)
    {independent\\[-1pt]tangential increment};
  \draw[thin,gray] (1.70,.94)--(1.45,.44);
  \node[anchor=north,inner sep=1pt] at (1.45,.40)
    {$\rho r\times a\rho r$};
  \draw[thin] (4.39,.67)--(5.72,.67);
  \draw[thin] (4.39,.60)--(4.39,.74) (5.72,.60)--(5.72,.74);
  \node[below,inner sep=2pt] at (5.055,.64) {$ar$};
 \end{scope}

 \begin{scope}[xshift=7.85cm]
  \node[anchor=west,inner sep=0pt] at (0,4.12)
    {\textbf{(b)}\enspace Tangential support at fraction $t'$};
  \coordinate (apex) at (3.16,1.00);
  \fill[black!9] (apex)--(.97,3.27)--(5.35,3.27)--cycle;
  \draw[gray,densely dashed] (.97,3.27)--(apex)--(5.35,3.27);
  \draw[gray] (.97,3.27)--(5.35,3.27);
  \draw[gray] (2.065,2.135)--(4.255,2.135);
  \draw[<-,thick] (apex)--(4.84,3.27);
  \fill (apex) circle (1.35pt);
  \fill (4.00,2.135) circle (1.35pt);
  \fill (4.84,3.27) circle (1.35pt);
  \node[anchor=south,inner sep=2.5pt] at (4.84,3.29) {$\widehat z_\top$};
  \draw[thin,gray] (4.05,2.11)--(4.52,1.82);
  \node[anchor=west,inner sep=1.5pt] at (4.54,1.80) {$z_\top$};
  \node[anchor=north,inner sep=2.5pt] at (3.16,.96) {$x_\top$};
  \node[anchor=east,inner sep=2pt] at (.80,3.27) {$1$};
  \node[anchor=east,inner sep=2pt] at (.80,2.135) {$t'$};
  \node[anchor=east,inner sep=2pt] at (.80,1.00) {$0$};
  \draw[->,thin] (.87,.95)--(.87,3.58);
  \node[anchor=north,inner sep=0pt] at (3.16,.44)
   {$\underbrace{O\bigl((t'ar)^{-k}\bigr)}_{\substack{\text{\vphantom{gp}tangential}\\\text{\vphantom{$x_\top$}density}}}
     \cdot
     \underbrace{O\bigl((t'ar)^k\bigr)}_{\substack{\text{\vphantom{gp}volume of}\\\text{eligible }x_\top}}
     =O(1)$};
 \end{scope}
\end{tikzpicture}
\caption{The first panel projects the path onto one tangential coordinate and the $b$-coordinate.
Conditional on $x,z_0$, the second tangential step gives $z_*$ tangential extent $ar$ and
fixed normal coordinate. On the final segment $z_n=x_n$. The shaded
region bounds $|z_\top-x_\top|$ by $C_d t'ar$, so at fixed $z$ the
eligible $x_\top$ occupy volume at most $C_d(t'ar)^{d-1}$.}
\label{fig:weak-component-geometry}
\end{figure}
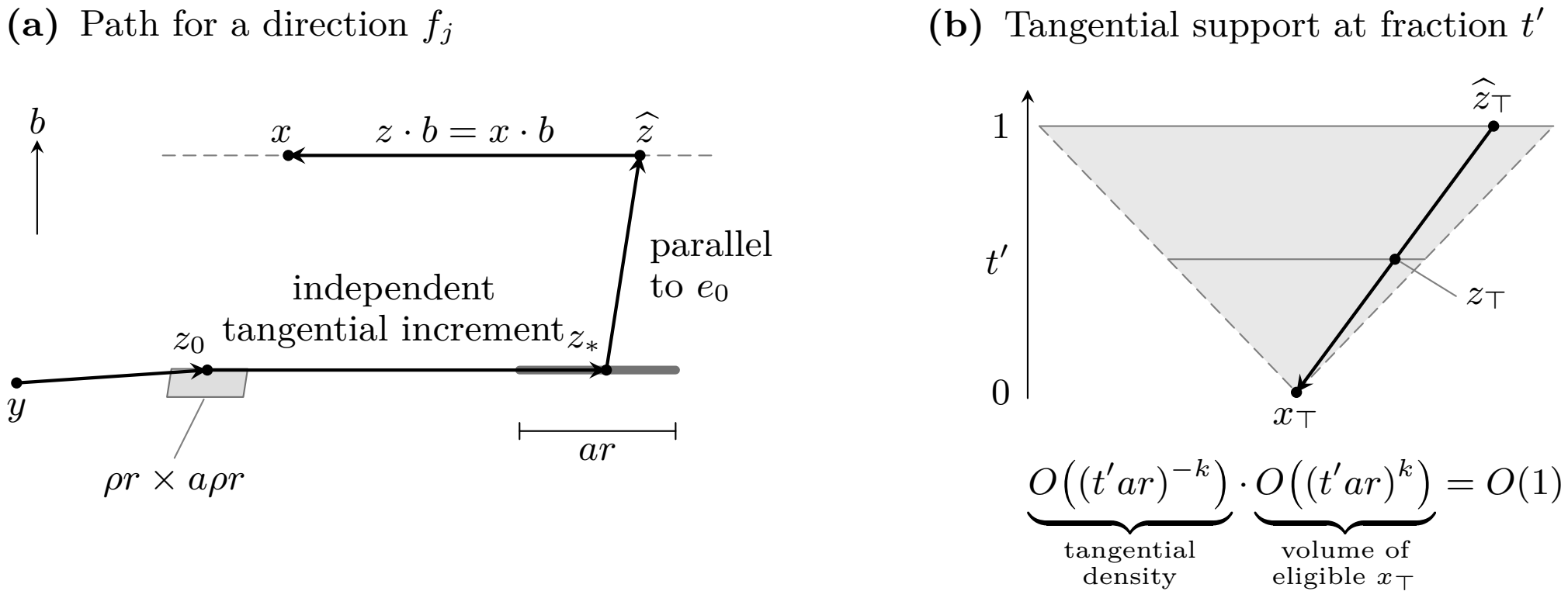

Figure~\ref{fig:weak-component-geometry}(a) shows the four segments of
the comparison in one tangential coordinate and the $b$-coordinate.
Write $\rho=\rho(a)$ at every width.
For $0\le t'\le1$, average a bounded Borel function $G$ along the first path by
\[
 \frac{1}{2|\mathcal Q_f|}\int_{-1}^{1}\!\int_{\mathcal Q_f}
 G\bigl(y+\omega t'\rho r(w+a\lambda_0 e_0)\bigr)
             \dd w\dd\lambda_0 .
\]
The box has relative thickness comparable to $a$ because
$|b\cdot e_0|\ge c_d$. When $h_2>h_*^2$, $a=\sqrt s$.
By \eqref{eq:higher-soft-coercivity} the signed derivative in units
of $\rho r$ is bounded below by
\[
 A_W+a\lambda_0 B_f
 \ge c_da^2m-C_dE_s-C_da|R|_F\ge-C'_dE_s ,
\]
by \eqref{eq:common-absorption} and $D_F\le E_s$.
Equations \eqref{eq:width} and \eqref{eq:prefix-density}, with the
heat bound at fixed $s$, give a total bound of
$C_d\sqrt\Lambda\A\log N$. In the class $h_2\le h_*^2$, where $a=h_*$,
\eqref{eq:higher-weak-coercivity} bounds the negative part of the directional derivative by
$C_d(D_0+h_*|R|_F)$, giving the bound
$C_d\sqrt\Lambda(\log N+h_*\sqrt{N\log N})\A$.

From the first endpoint $z_0$ take an independent tangential step
using the same rectangle. At $0\le l\le a$ its average is
\[
 \frac1{|\mathcal Q_f|}\int_{\mathcal Q_f}
      G(z_0+\omega l r w)\dd w .
\]
The tangential density after the two convolution steps is bounded by
$C_d[r\max(\rho,l)]^{-k}$ and the normal density by
$C_d/(a\rho r)$. Indeed, conditional on the normal offset, the two tangential increments use independent kernel variables. The set of admissible points $x$ has volume at most
$C_d(ar)^k r$. By \eqref{eq:higher-weak-coercivity} the negative part of the directional
derivative is bounded by $C_dD_0$. For $k>1$ its coefficient is
\[
 \frac{C_da^{k-1}}{\rho}\int_0^a\max(\rho,l)^{-k}\dd l
 \le C_d a^{k-1}/\rho^k .
\]
The sum is at most $C_d/h_*$ by \eqref{eq:width}.
Denote the endpoint at $l=a$ by $z_*$. Move parallel to $e_0$ until
the $b$-coordinate equals that of $x$, arriving at
\[
 \widehat z=z_*+\frac{(x-z_*)\cdot b}{e_0\cdot b}e_0 .
\]
Then move in $b^\perp$ to $x$. To see why both segments have bounded
occupation, condition on $x,z_0$ and use coordinates normal to $b$.
The tangential coordinate of $z_*$ has density at most $C_d(ar)^{-k}$
from the independent tangential increment in $\mathcal Q_f$, and its normal coordinate
is fixed. At any height of the first segment this density is merely
translated. An admissible point $x$ is within $C_d ar$ tangentially and
$C_dr$ normally, since $|P_{b^\perp}e_0|\le C_{\rm fr} h_2$ and
$h_2\le a^2$. Normalized arclength is at most $2|\dd z_n|/r$
as $e_0\cdot b\ge1/2$. Integrating the first marginal over this box cancels the density and $1/r$. Since $f^THe_0=0$,
\eqref{eq:polar-integrated} bounds this segment by
$C_d\sqrt{N\log N}\A$.

For the last segment write $z=x+t'(\widehat z-x)$, $0<t'\le1$, as in
Figure~\ref{fig:weak-component-geometry}(b).
On $z_n=x_n$ its tangential density is at most
$C_d(t'ar)^{-k}$ on $|z_\top-x_\top|\le C_d t'ar$. Integration in
$x_\top$ cancels this factor. More precisely, the two tangential increments,
$|P_{b^\perp}(x-y)|\le\Lambda_d a r$ and
\eqref{eq:higher-weak-frame} give
$|\widehat z-x|\le C_{\rm end}\Lambda_d a r$.
When $h_2>h_*^2$, $a^2=s<2t_0$, so
\eqref{eq:higher-dimensional-choices} puts the whole segment within
$r/8$ of $x$. When $h_2\le h_*^2$, this holds for all sufficiently large
$N$ since $a=h_*$. Here $g_i\ge1/4$, so
\eqref{eq:linear-reserve} bounds the sum by $C_d(1+U)\A$.
At fixed block and center only one of these reference classes occurs.

\subsection{Combined components at larger tangential distance}\label{sec:higher-grouped}

Suppose $h_2<t_0$. Assume also that $|P_{b^\perp}\nu|>a_{\rm ref}$.
Let $a\in\{2,1,2^{-1},\ldots\}$ be the unique value with
$a/2<|P_{b^\perp}(x-y)|/r\le a$.
Then $a\ge\Lambda_d h_*$ and $h_2\le a^2/\Lambda_d^2$.
Among the $d-1$ selected rows choose the one with largest $|\nu\cdot e_j|$,
breaking ties by the least index. The resulting decomposition is
\[
 \begin{aligned}
 i&=\min\operatorname*{arg\,max}_{1\le j\le d-1}|\nu\cdot e_j|,\qquad
 q^{\rm fix}=(\nu\cdot e_i)e_i+(\nu\cdot e_0)e_0,\\
 \nu&=q^{\rm fix}+\sum_{\substack{1\le j\le d-1\\ j\ne i}}(\nu\cdot e_j)e_j .
 \end{aligned}
\]
With $\Lambda_d$ chosen as in Appendix~\ref{app:matrix},
\eqref{eq:higher-weak-frame} gives
$|q^{\rm fix}|\le2$ and
$c_{\rm g}a\le|q^{\rm fix}\cdot U_1|\le3a$.
Indeed the norm of the projection of $\nu$ onto $\operatorname{span}(e_1,\ldots,e_{d-1})$ lies between
$a/4$ and $5a/4$, and the contribution of $(\nu\cdot e_0)e_0$ along $U_1$ has magnitude at most $2C_{\rm fr}h_2^2$.
Compare this combined component once, and compare each of the
other $d-2$ components by Section~\ref{sec:strong}.
Use the linearization error \eqref{eq:higher-group-defect} and the cone
estimate \eqref{eq:higher-group-cone} for this combined component.

Keep $q=q^{\rm fix}$ fixed along the path for this pair and put
$\sigma=\sgn(q\cdot U_1)$. The vector $q$ may depend on $x$.
The majorant \eqref{eq:higher-group-cone} is uniform over these vectors, and the averaging box depends on the pair only through
the class, the starting point and the sign. Put $\rho=\rho(a)$ and
$Q=[-k^{-1/2},k^{-1/2}]^k$. For $v=(v_2,\ldots,v_d)\in Q$ let
$v_\top=\sum_{j=2}^d v_jV_j$. At $0\le l\le1$ the path average is
\[
 \frac{1}{c_1|Q|}\int_{c_1}^{2c_1}\!\int_Q
   G\bigl(y+l\rho r(v_\top+\sigma\beta a b)\bigr)\dd v\dd\beta
\]
for each bounded Borel function $G$.
Follow this auxiliary point by the oblique segment \eqref{eq:slant} with normal
$\sigma b$ and slope $c_1a$. The pointwise bound
\eqref{eq:higher-group-cone} applies on both segments with
$G_a=C_dD_a^+$. At each fixed $a$, Lemma~\ref{lem:heat-budget}
controls this linearization error on the centers in \eqref{eq:higher-Lambda-choice}.
The common sum following \eqref{eq:prefix-density} therefore bounds the contributions from both segments.
The normal offset from the two segments is at most $3c_1a^2r$.
On the normal line,
\[
 q^TFb=m\sigma_1(H)(q\cdot U_1)+q^TRb.
\]
The first coefficient is $O_d(a)$, so \eqref{eq:normal-angle} and
\eqref{eq:linear-reserve} apply. The sign chosen for the combined component is
$\sgn(q\cdot U_1)$, whereas the orientation of the last segment
depends on the order of its endpoints on the normal line.
At a fixed center, the angular classes partition the admissible points $x$,
and their union has bounded normal occupation density. We bound the matrix
remainder absolutely using \eqref{eq:polar-integrated}.

\paragraph{The remainder on normal segments.}
Let $\mathcal R$ be the contribution of $q^TRb$ along these segments,
integrated over $[0,T]$. Since $|q|\le2$, we have
$|q^TRb|\le2|R|_F$. At each radius, bounded normal occupation density and
localization give a density dominated by the kernel in
Lemma~\ref{lem:heat-budget}. Hence \eqref{eq:polar-integrated} gives
\[
 |\mathcal R|\le C_d\int_*|R|_F
 \le C_d\sqrt{N\log N}\,\A.
\]

\subsection{Completion of the comparison}\label{sec:higher-completion}

Over $[0,T]$, the bounds of
Sections~\ref{sec:higher-parameters}--\ref{sec:higher-grouped} give the following
coefficients of $C_d\A$.
\[
\begin{array}{ll}
 \text{starting paths and oblique segments} & (\sqrt\Lambda+h_*^{-1})\log N,\\
 \text{nearest-point terms on the last segments} & 1+N/\sqrt\Lambda,\\
 \text{small components and the remainder }R & h_*(N+\sqrt\Lambda)+\sqrt{N\log N},\\
 \text{replacement of }u\text{ by }u_{\mathfrak b} & N\eta(1+\Lambda).
\end{array}
\]
The finite-direction bound \eqref{eq:finite-direction-cost} at $\delta_d$
is $O_d(\sqrt\Lambda+\log N+1+N/\sqrt\Lambda)$ per unit action.
With $h_*=\Lambda^{-1/2}$ and $\Lambda=N/\log N$, the largest terms satisfy
\begin{equation}\label{eq:higher-final-evolution}
 \sqrt\Lambda\,\log N=\frac{\log N}{h_*}
 =\frac{N}{\sqrt\Lambda}=Nh_*=\sqrt{N\log N} .
\end{equation}
Conversely the two displayed coefficients involving $h_*$ obey
$\max\{h_*^{-1}\log N,Nh_*\}\ge\sqrt{N\log N}$ for every
$h_*>0$. This optimizes the present estimates in that parameter.
An additional difficulty with a planar level-curve argument is already
visible for $H=e_3\otimes e_1$ in three dimensions. Incompressibility
gives $\partial_1u_1=-\partial_2u_2-\partial_3u_3$ and leaves
$\partial_2u_2$ in the relation with the third row.
In particular, this does not yield the planar level-curve comparison
for the remaining row.

The class $h_2\le h_*^2$ also uses $h_*\sqrt{N\log N}=\log N$.
The replacement of $u$ by $u_{\mathfrak b}$ contributes a factor $N\eta(1+\Lambda)\lesssim1$.
Inserting these bounds in \eqref{eq:cutoff-derivative} and reversing
time proves \eqref{eq:evolution-bound} for $d\ge3$.
For comparison, when $k=1$ the integral along the oblique segment and the integral along the second segment for a direction $f_j$ have factor
$C[1+\log(a/\rho(a))]/\rho(a)$. At $a\simeq 2^n h_*$ the choice
$\rho(a)=c\sqrt{a h_*}$ bounds this by
$C h_*^{-1}(1+n)2^{-n/2}$, which still sums to $C/h_*$.
In that case there is only one direction $f_2$ for the remaining row and $\mathcal Q_f$ is
an interval. Thus the same choice $\theta=1/2$
gives the scale \eqref{eq:higher-final-evolution} also in the plane.
Section~\ref{sec:planar} uses $\theta=3/4$ to obtain the smaller
planar factor in \eqref{eq:evolution-bound}.

\section{The planar refinement}\label{sec:planar}

The estimate along the oblique segments sums the length of every passage through a region.
For the sharper planar bound in \eqref{eq:signed-block-comparison} we
retain the orientation of the crossings. Incompressibility gives
$\partial_2 v=-\partial_1 q$, where
$(q,v)=u_{\mathfrak b}$. We write $\mathfrak b=\mathfrak b(\ell)$ for the
heat block containing $r_\ell$ and reserve $b$ for a trial width. In the inner angular
range, the leading terms in the normal derivatives of the two linear combinations
in \eqref{eq:tilts} are components of the same rotated gradient $\nabla^\perp q$,
by \eqref{eq:current}. We can therefore compare both combinations on the level curves
of $q$. The initial average must be wide enough to control its error at $y$ and narrow
enough for a crossing to constrain the point $x$. A test on the level
curves determines the width. The last three subsections estimate the crossing errors,
integrate over the admissible points $x$ and sum the contributions.

\subsection{The planar orthonormal coordinates}\label{sec:plane-frame}

Since $H$ is trace free, an orthogonal change of axes makes
\[
 H_{11}=H_{22}=0,\quad H_{12}\ge1/\sqrt2,\quad |H_{21}|\le H_{12},\qquad
 F=\begin{pmatrix}f&A_1\\ A_{21}&-f\end{pmatrix},\qquad (q,v)=u_{\mathfrak b} .
\]
Indeed the quadratic form of $\operatorname{sym}H$ has a unit null
vector, and trace zero makes the perpendicular direction null as well.
Exchanging and signing the axes orders the off-diagonal entries. Write
$m=|F|_F$, $s_H=1$ if $H_{21}\ge0$ and $s_H=-1$ otherwise. The sum of
the Frobenius and nuclear norms has linearization error
\begin{equation}\label{eq:polar}
 D_0=m-H:F+\|F\|_*-A_1-s_H A_{21} .
\end{equation}
The off-diagonal matrix with entries $1,s_H$ is a nuclear-norm
subgradient at $Q_{\mathfrak b}$, by operator-norm duality, including at $Q_{\mathfrak b}=0$.
Consequently $|F-mH|_F^2\le2mD_0$, $f^2\le2mD_0$,
$(-A_1)_++(-s_H A_{21})_+\le D_0/2$, and $A_1<m/2$ implies
$m\le CD_0$.

Taking $e=e_1$ in \eqref{eq:row-control} gives $n=e_2$ and
$a=H_{12}\ge1/\sqrt2$. Hence
$|\nabla q|-\partial_2q\le C D_0$.

Fix a sufficiently large dyadic integer $S$. We choose the remaining
constants in the following order. An arrow means that the constants
to its right may depend on those already chosen.
\[
\begin{gathered}
 S\ \longrightarrow\ (c_{\rm sp},c_4,D,c_{\rm sm},c_g)\ \longrightarrow\ C_4
 \ \longrightarrow\ (C_1,C_2)\\
 \longrightarrow\ (M_{\rm slab},K_{\rm tile})\ \longrightarrow\ C_*
 \ \longrightarrow\ C_{\rm ang}\ \longrightarrow\ (c_p,c_e,c_f,c_\Lambda).
\end{gathered}
\]
Here $c_{\rm sp}$ is the spectral-gap threshold and $D$ fixes the strip
height. Take $c_{\rm sm}$ and $c_g$ sufficiently small for the angle
cutoff $c_{\rm sm}b/S$ and the slope spacing, respectively.
Take $C_4>2c_4$ large for the
spanning estimate. Choose the tangential translation $C_1$ before the normal translation $C_2$, then the slab length and the tile subdivision. The
large-angle translation is purely tangential, so the strip enlargement used
to choose $C_4$ is independent of $C_2$. Take $C_*$ large for the
angular estimates and the estimates at the finer averaging scales.
Next choose $C_{\rm ang}\ge8C_*$ for Appendix~\ref{app:angular},
then take the last four constants sufficiently small,
with $c_f$ small compared with $c_e^2$.
For $d=2$ use the parameters
\begin{equation}\label{eq:plane-parameters}
 \begin{gathered}
 \theta=\tfrac34,\qquad
 \Lambda=\frac{c_\Lambda N}{[\log\log N]^{1/2}},\qquad
 h_0=\Lambda^{-1},\qquad U=N/\Lambda^{3/4},\\
 \beta\simeq N^{-1/2},\qquad
 p\simeq c_p\,\frac{\sqrt\Lambda}{N}.
 \end{gathered}
\end{equation}
Take $\beta,p$ dyadic, rounding down, with $c_p>0$ fixed and small.
The crossing estimate contributes $p^{-1}$ and the initial averages contribute
$\Lambda p\log\log N$ per unit action. With the choices above these
are of the same order, since
\begin{equation}\label{eq:planar-balance}
 p^{-1}\simeq\frac{N}{\sqrt\Lambda}
 \simeq\sqrt N\,[\log\log N]^{1/4},
 \qquad \Lambda p^2\log\log N\simeq1 .
\end{equation}
Set $a_i=4\sqrt{(\log N)/N}\,2^i$ and $e_i=c_e\sqrt{h_0}\,4^i$
with $c_e>0$ sufficiently small. Take $J$ to be the largest index
with $a_J\le p\log N$ and put $a_H=a_J$ and $e_*=e_0$.
Here $i=0,\ldots,J$ indexes angular
intervals, independently of the dyadic radii.
For large $N$ we have $a_0\le p\log N$ and
$\tfrac12 p\log N<a_H\le p\log N$. Moreover,
\[
 \frac{e_i}{a_i^2}=\frac{c_e N}{16\sqrt\Lambda\,\log N}
        \lesssim \frac{c_e}{p\log N} .
\]
Thus $e_i/a_i$ is uniformly small with $c_e$, although the number
of angular classes grows. We also have $p\le e_*$, $Sp/e_*\to0$, and
\begin{equation}\label{eq:outer-scale-balance}
 U\sqrt{a_H}\simeq\sqrt{\log N}\,[\log\log N]^{1/4}
 =o(\log N).
\end{equation}
In the planar comparison $N$ is sufficiently large, and
at a dyadic radius $r=r_\ell$ we write $g(z,w)=g_\ell(z,w)$
and $\mu=\mu_\ell$. The angular index $i$ is independent of $\ell$.
A nonnegative error integrated against the second marginal $\mu$
is at most $\Lambda$ times its Lebesgue integral, by \eqref{eq:marginal}.

\subsection{The complementary angular range}\label{sec:outer-main}

In the planar orthonormal coordinates,
\[
 a_\perp(H,\nu)=\sqrt{H_{12}^2\nu_1^2+H_{21}^2\nu_2^2}
 \ge\max\{H_{12}|\nu_1|,|H_{21}|\,|\nu|\}.
\]
Fix a small absolute $c_s>0$. The first two cases below remove the short
and transverse pairs. On their complement $|\nu|\ge c_s$ and
$\max\{|H_{21}|,|\nu_1|\}<N^{-1/20}$. The last column gives the
factor multiplying the action in each upper bound.
\begin{center}\small
\renewcommand{\arraystretch}{1.17}
\begin{tabular}{@{}p{.415\linewidth}@{\hspace{.022\linewidth}}p{.355\linewidth}@{\hspace{.02\linewidth}}p{.15\linewidth}@{}}
\hline
\textbf{Active pairs}&\textbf{Comparison}&\textbf{Factor}\\ \hline
$|\nu|<c_s$ & Ball average and straight path & $\lesssim\sqrt N$\\
$|\nu|\ge c_s$, $\max\{|H_{21}|,|\nu_1|\}\ge N^{-1/20}$ &
Finite directions, Lemma~\ref{lem:finite-direction-comparison} & $\lesssim\sqrt N$\\
Complement, $|\nu_1|>a_H$ & Two line averages, Lemma~\ref{lem:outer} & $\lesssim p^{-1}$\\
Complement, $|\nu_1|\le a_H$ & \raggedright Linear combinations $w_\gamma$, Sections~\ref{sec:scalar}--\ref{sec:planar-completion} & $\lesssim p^{-1}$\\ \hline
\end{tabular}
\end{center}
For the transverse pairs apply Lemma~\ref{lem:finite-direction-comparison} with
$\delta=\min(c_s,1/\sqrt2)N^{-1/20}$. Since $\theta=3/4$,
their contribution is at most
\[
 C\bigl[\Lambda^{3/7}+N^{1/5}\log N+N^{1/10}(1+U)\bigr]\A
 \le C\sqrt N\,\A .
\]
Indeed $U\simeq N^{1/4}[\log\log N]^{3/8}$ and $\Lambda\lesssim N$.

For $|\nu|<c_s$, use both signs of the coordinate vectors and fix a dyadic
$\lambda$ with $c_s+4\lambda<1/8$. Equation~\eqref{eq:scalar-capped} gives
$C\Lambda^{3/7}\A$ for the initial errors. By \eqref{eq:ball-segment} the
segments have bounded occupation density, lie within $Cr$ of $y\in P$ and satisfy
$g\ge1/4$, so \eqref{eq:linear-reserve} gives $C(1+U)\A$ for their sum.
It remains to consider $|H_{21}|,|\nu_1|<N^{-1/20}$ and
$|\nu_2|\ge c_*>0$.

\begin{lemma}\label{lem:outer}
For active pairs with $|\nu|\ge c_s$ and $a_H<|\nu_1|\le N^{-1/20}$,
the signed comparison for both velocity components is bounded by
$Cp^{-1}\A$, including the initial averages.
\end{lemma}

Use the angular classes $a_i/2<|\nu_1|\le a_i$, $a_i=2^{i+1}a_H$, truncating the
last at $N^{-1/20}$. Let $p_{\rm out}$ be $N^{-1/2}$ rounded down to
a dyadic number and $k_i=a_i/p_{\rm out}$. At width $p_{\rm out}r$,
average $v$ horizontally in each class and $q$ along a line of slope
$a_i/16$. The common horizontal average incurs one initial averaging error per sign.
For each point $x$ and selected column, consider the union of normal
comparison segments (the \emph{original column}, defined precisely in
Section~\ref{sec:scalar}). Include an interval $I$ of length
comparable to $a_i r$ once if its arc, a finer chord or a triangle of the subdivision
meets this column at an admissible abscissa. Let $S_i$ be the resulting integral
over intervals with $(U_I)_1>1/2$. Appendix~\ref{app:outer} proves
\begin{equation}\label{eq:sqrt-outer-footprint}
 S_i\le C\bigl[(\log N)/a_i^2+U/a_i^{2\theta}\bigr]\A .
\end{equation}
The crossing terms are $a_iS_i$, $\sqrt{S_i\A\log N}$ and
$\sqrt{S_i k_i\A}$. Their sum over angular classes is at most $C(\A/a_H)\log N$.
The same appendix bounds the initial averaging errors and remaining segments.
We can therefore restrict the rest of the comparison
to $|\nu_1|\le a_H$.

\subsection{Averages of the two scalar combinations}\label{sec:scalar}

On a line with direction $t$ or an ellipse with axes $t_\tau,n_\tau$
and aspect $b$, the two averages of a scalar $f$ at $y$ are
\[
 \int_{\R}f(y+v t)K_s(v)\dd v,\qquad
 \int_{\R^2} f(y+v_1t_\tau+bv_2n_\tau)K_s(v)\dd v ,
\]
with $K_s$ from Lemma~\ref{lem:scalar-moving-center} in dimension one
or two, respectively. As in Lemma~\ref{lem:scalar-moving-center}, the ambient torus integral is translation invariant even for a line of irrational slope.
In the coordinates of integration, \eqref{eq:scalar-average-step}
applies to either sign. At the final width $\lambda r$ the translated
kernel is supported within $4\lambda r$ of the starting point in
these coordinates. Its density satisfies
$\|\nabla K_s\|_\infty\le C_m s^{-m-1}$ by scaling.
The Jensen gaps are continuous in $y$ even when the centers change.

On the remaining pairs $|\nu_1|\le a_H$ and $|\nu_2|\ge c_*>0$. For each angular
class fix a finite ordered set of values in the block coordinates. Given a pair in the
$i$th class, choose two consecutive values $\gamma_-,\gamma_+$ such that
\[
 |\nu_1|\in
 \begin{cases}
 [0,a_0],&i=0,\\
 (a_i/2,a_i],&1\le i\le J,
 \end{cases}
 \qquad
 \gamma_-\le\gamma_*=\nu_1/\nu_2\le\gamma_+,\qquad
 \gamma_+-\gamma_-\le e_i .
\]
The ordered sets are fixed before the pair is selected.
Choose $\lambda_\gamma\ge0$ on $\{\gamma_-,\gamma_+\}$ with
$\sum_\gamma\lambda_\gamma(1,\gamma)=(1,\gamma_*)$. Put
\begin{equation}\label{eq:tilts}
 w_\gamma=v+\gamma q,\quad d_\gamma=\sqrt{1+\gamma^2},\quad
 t_\gamma=(1,-\gamma)/d_\gamma,\quad n_\gamma=(\gamma,1)/d_\gamma .
\end{equation}
Then $\nu\cdot u_{\mathfrak b}=\nu_2\sum_\gamma\lambda_\gamma w_\gamma$ and
$|\nu\cdot t_\gamma|\le 2 e_i$ at both selected directions. For $i\ge1$
one can preassign only the two signed intervals
$c_\gamma a_i\le|\gamma|\le C_\gamma a_i$, extended by one spacing at each end. The condition $|\nu|\ge c_s$ determines $c_\gamma$ and $C_\gamma$. In all uses
$a_{\max}=\max_i C_\gamma a_i=O(N^{-1/2}\log N)$, $p\le e_i$,
and $e_i/a_i$ is sufficiently small.

\paragraph{Comparison columns.}
Fix $r,\gamma,y$ and a sign $\sigma$. Write
$Y=y+s t_\gamma+z n_\gamma$ and denote the joint density of its
coordinates by $k_{r,\gamma,y}^\sigma(s,z)$, of integral one.
The signed comparison to be proved in Section~\ref{sec:fat} is
\[
 \sigma w_\gamma(y)\le S_{r,\gamma}(y)+
 \int_{\R}\!\int_{\R}
 \sigma w_\gamma(y+s t_\gamma+z n_\gamma)
 k_{r,\gamma,y}^\sigma(s,z)\dd s\dd z ,
\]
where $S_{r,\gamma}$ is an upper bound for the initial averaging error with this sign.
Each contributing kernel is supported where $|s|\le Cpr$ and $|z|\le h_i r$.
For a narrow averaging column $h_i\le Ce_i^2$. A wider averaging column at width $b$
has $h_i\le Cbp$ and uses the crossing condition of
Section~\ref{sec:fat}. At fixed $z$ the inner integral runs along $t_\gamma$. The density is a mixture of the translated kernels estimated in
\eqref{eq:column-slices}. From $Y$ move normally to height
$x\cdot n_\gamma$, then tangentially to $x$. At fixed starting height $z$,
the \emph{original column} for a kernel $K$ is the union of these normal
segments over $s$ with $K(s,z)>0$. Both ends of each normal segment
have heights independent of $s$ at fixed $z$. The scalar,
supports and error bound are defined on each heat block.

\paragraph{The rotated gradient of $q$.}
In the middle segment the exact identity is
\begin{equation}\label{eq:current}
 \partial_{n_\gamma}w_\gamma
  =-\partial_{t_\gamma}q+
              \frac{\gamma}{d_\gamma}(A_{21}+\gamma f),\qquad
 -\partial_{t_\gamma}q=n_\gamma\cdot\nabla^\perp q,\quad
 \nabla^\perp q=(q_2,-q_1).
\end{equation}
All selected directions therefore use the level curves of the
same $q$. At fixed
normal height, the sign and orientation are constant across the column.
For each fixed $\gamma$, all admissible points $x$ lie in a rectangle of widths
$C(p+e_i)r$ and $Cr$. Multiplying its area by the normalized kernel
bound $C/(pr^2)$ gives occupation density at most $C(1+e_i/p)$.

The remainder in \eqref{eq:current} is bounded by
$Ca_i[N^{-1/20}m+|F-mH|_F]$ since $|H_{21}|\le N^{-1/20}$,
$H_{11}=0$ and $|\gamma|\le Ca_i\ll1$. The radius sums for $m$ and
$|F-mH|_F$ are bounded by $CN\A$ and $C\sqrt{N\log N}\A$,
respectively. The number of selected values and the factors $1+e_i/p$ are
bounded by fixed powers of $\log N$. As
$a_i\le C N^{-1/2}\log N$, the total remainder is at most
\[
 C[\log N]^C N^{-1/2}
        [N^{19/20}+\sqrt{N\log N}]\A=o(\sqrt N)\A .
\] The last tangential segment stays
within $r/8$ of $x$. Retain the support condition
$\dist(z,P)\le Cr$, then enlarge the signed arclength displacement
from $x$ to the interval $[-C(p+e_i)r,C(p+e_i)r]$. Each displacement
is a translation of $x$, so \eqref{eq:linear-reserve}, with $g\ge1/4$
there, bounds the normalized contribution by $C(p+e_i)(1+U)\A$ per direction.

\subsection{Dyadic subdivision of the level curves}\label{sec:arcs}

A level arc can cross a comparison column several times. To keep track of
these passages at different radii, we compare the arc with its chords
on a single dyadic subdivision in arclength.
Fix $t,\mathfrak b,x_c$ and use the same regular level components of
$q=(u_{\mathfrak b})_1$ at every radius in this block and for all direction
choices. Orient each by $T=(q_2,-q_1)/|\nabla q|$. The coarea formula \cite[\S3.4]{EvansGariepy} gives
\begin{equation}\label{eq:arc-energy}
 \int_{\R}\int_{\{q=\ell\}} |T-e_1|^2\dd\mathcal H^1\dd\ell
 =2\int_{\T^2}(|\nabla q|-\partial_2q)\dd x
 \le C\int_{\T^2}D_0\dd x .
\end{equation}
This is also a local measure inequality. Denote by $P_c$ the length of
a regular component and parametrize it by oriented arclength
$s\mapsto z(s)$ modulo $P_c$. Use a single nested subdivision with interval lengths
$2^{-k}P_c$. For a target length $L\le P_c$, take the generation with
$L/2<|I|\le L$.

The origins for arclength can be chosen measurably in $(q,\ell)$.
Near a regular pair in $C^2(\T^2)\times\R$, the implicit function
theorem in tubular coordinates represents the nearby level curves as
normal graphs over the finitely many reference components. Transport
one origin on each component and use oriented arclength. The periods
and dyadic cuts vary continuously in this neighborhood. Choosing the
first applicable neighborhood of a countable cover gives Borel
parametrizations. For each $q$, its critical values have measure zero
by Sard's theorem.

Once a component is shorter than the prescribed length, its contribution
in a crossing comparison is bounded directly by the length of the closed curve.
Indeed all lengths used are $O(r_0)$ below the torus systole, and its
closed chord is zero. Its entire length equals $\int(1-T_1)$. We omit it from the chord sums at those radii.

For an interval $I$ let $U_I=|I|^{-1}\int_I T(s)\dd s$.
We call $I$ \emph{good} if $(U_I)_1>3/4$ and then write
$t_I=U_I/|U_I|$. On a bad interval, $|I|\le4\int_I(1-T_1)\dd s$.
In local Euclidean coordinates, let $\Gamma_I$ interpolate the endpoints
of $z|_I$ affinely in arclength and continue it with slope $U_I$ on $I^*$, the interval obtained by adjoining a fixed number of grid intervals on each side.
We continue $s$ through a period endpoint when necessary. Put
\[
 e_I(s)=|z(s)-\Gamma_I(s)|,\qquad E_I=\sup_{s\in I}e_I(s),
 \qquad E_I^*=\sup_{s\in I^*}e_I(s).
\]

Fix a ratio $0<h\le C$ of the target arclength to the dyadic radius.
Write $\mathcal G(\ell,h r)$ for the chosen generation on all regular
components of $\{q=\ell\}$ of length at least $h r$. The localized
sum of a nonnegative quantity $L(I)$ is
\[
 \mathcal S_h[L]=
 \sum_{\mathfrak b}\sum_{j\in\mathfrak b}\int_0^T\!\int_{\T^2}\!\int_{\R}
 \sum_{I\in\mathcal G(\ell,h r_j)}
 \Big(\sup_{s\in I} k_{\mathfrak b}(z(s)-x_c)\Big)L(I)
                 \dd\ell\dd x_c\dd t .
\]
As in Lemma~\ref{lem:heat-budget}, a fixed enlargement of the cutoff
is allowed. Let $\widehat I$ be the interval in the preceding generation
that contains $I$, with $\widehat I=I$ when $I$ is a full period. Then
\begin{align}
 \mathcal S_h\!\left[|I|\,|U_I-U_{\widehat I}|^2\right]
    &\le C\A,\label{eq:rung}\\
 \mathcal S_h\!\left[|I|\left(E_I^*/|I|\right)^2\right]
    &\le C\A .\label{eq:sag}
\end{align}
Only intervals shorter than a full period contribute to the first sum. Since $|I^*|\le C|I|$,
\eqref{eq:sag} also bounds the sum of
$\int_{I^*}e_I(s)^2\dd s/|I|^2$.

On a dyadic root interval $R$, the changes of mean tangent under bisection are
the Haar differences of $T$ \cite[(6.4.1)--(6.4.2), p.~465]{Grafakos}. Bessel's
inequality, coordinatewise on the translated and rescaled root, gives
\[
 \sum_{I\subsetneq R}|I|\,|U_I-U_{\widehat I}|^2
 \le \int_R|T-U_R|^2\dd s\le \int_R|T-e_1|^2\dd s .
\]
For \eqref{eq:sag} we apply the one-dimensional affine approximation
estimate to $z(s)-se_1$, whose derivative is $T-e_1$.
Appendix~\ref{app:chords} passes from an affine approximant to the
extended chord and localizes both estimates. Halving $r$ advances
one generation on the same curve. Counting each radius separately
gives $\mathcal S_h[|I|]\le CN\A$ by coarea. On good intervals
$|(t_I)_2|^2\le C|I|^{-1}\int_I |T-e_1|^2\dd s$, so the $O(\log N)$
radii per block give
$\mathcal S_h[\ind_{\{I\ {\rm good}\}}|I|\,|(t_I)_2|^2]
\le C\A\log N$.

\begin{figure}[!htb]
\centering
\begin{tikzpicture}[x=1cm,y=1cm,font=\footnotesize,line cap=round,
                    line join=round,>=stealth]
  \def\refnodes{%
    \coordinate (A) at (0,0); \coordinate (B) at (5.8,0);
    \coordinate (M) at (2.5180042,2.6171874);
    \coordinate (Qm) at (.6280385,2.0099436);
    \coordinate (Qp) at (4.3388829,1.5453070);
    \coordinate (aff) at (2.9,0);}
  \def\refarc{\draw[overlay,densely dotted,line width=.55pt]
     (A) .. controls (.35,3.7) and (3,3.5) .. (B);}
  \def\refedge#1#2#3{%
    \draw[#3,line width=.65pt] (#1)--(#2);
    \path (#1)--(#2) coordinate[pos=.31] (beginarrow)
                     coordinate[pos=.46] (endarrow);
    \draw[->,line width=.65pt] (beginarrow)--(endarrow);}
  \def\reflabels{%
    \fill (A) circle (1.05pt) node[below left,inner sep=2pt] {$A$};
    \fill (B) circle (1.05pt) node[below right,inner sep=2pt] {$B$};
    \fill (M) circle (1.12pt) node[above,inner sep=3pt] {$M$};}
  \begin{scope}
    \refnodes
    \fill[black!14] (A)--(M)--(B)--cycle;
    \refarc
    \refedge{A}{M}{solid}\refedge{M}{B}{solid}
    \refedge{B}{A}{dashed}
    \draw[thin,densely dotted] (M)--(aff);
    \draw[fill=white,thin] (aff) circle (1.4pt)
      node[below,inner sep=3pt] {$M_0$};
    \reflabels
    \node at (2.9,-.72) {\textbf{(a)}\enspace First bisection};
  \end{scope}
  \begin{scope}[xshift=7.1cm]
    \refnodes
    \fill[black!14] (A)--(Qm)--(M)--cycle;
    \fill[black!14] (M)--(Qp)--(B)--cycle;
    \refarc
    \refedge{M}{A}{dashed}\refedge{B}{M}{dashed}
    \refedge{A}{Qm}{solid}\refedge{Qm}{M}{solid}
    \refedge{M}{Qp}{solid}\refedge{Qp}{B}{solid}
    \fill (Qm) circle (1.05pt) node[above left,inner sep=2pt] {$Q_-$};
    \fill (Qp) circle (1.05pt) node[above right,inner sep=2pt] {$Q_+$};
    \reflabels
    \node at (2.9,-.72) {\textbf{(b)}\enspace Second bisection};
  \end{scope}
\end{tikzpicture}
\caption{Two dyadic refinements of the dotted level arc.
$M=z(s_m)$ bisects the arc in arclength, $M_0=\Gamma_I(s_m)$ bisects the chord $AB$,
and $Q_-,Q_+$ bisect the two half-arcs. Arrows orient the shaded
triangle boundaries. The solid chords $AM$ and $MB$ on the left
return as reversed dashed chords on the right and cancel.}
\label{fig:contour-refinement}
\end{figure}
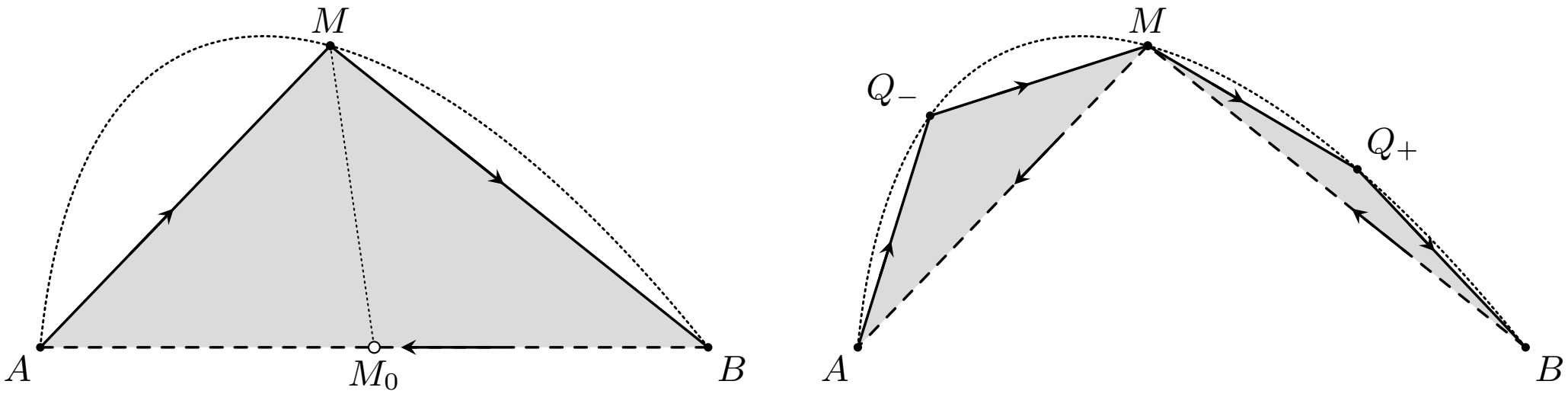

Let $A$ and $B$ be the endpoints of an oriented arc $I=[s_-,s_+]$.
At $s_m=(s_-+s_+)/2$, the arc passes through $M=z(s_m)$ and its chord
passes through $M_0=\Gamma_I(s_m)=(A+B)/2$.
Bisect $I$ into $I_-$ and $I_+$. Their chords have displacements $(|I|/2)U_{I_-}$ and
$(|I|/2)U_{I_+}$. Consequently
\[
 M-M_0=\tfrac14|I|(U_{I_-}-U_{I_+}),\qquad
 |\triangle AMB|\le\tfrac12 |B-A|\,|M-M_0|
       \le\tfrac18|I|^2|U_{I_-}-U_{I_+}|.
\]
For a dyadic subinterval $J$ orient its triangle $\Delta_J$ as
$(A,M,B)$. Let $\mathcal D_j(I)$ be the dyadic subintervals of $I$ at generation $j$.
For the one-form $\omega=k(s)\eta(v)\,\dd v$, Green's theorem gives the
finite refinement identity
\[
 \sum_{J\in\mathcal D_n(I)}\int_{\Gamma_J}\omega-\int_{\Gamma_I}\omega
 =\sum_{j=0}^{n-1}\sum_{J\in\mathcal D_j(I)}
       \int_{\partial\Delta_J}\omega
 =\sum_{j=0}^{n-1}\sum_{J\in\mathcal D_j(I)}
       \int_{\Delta_J} k'(s)\eta(v)\,\dd s\,\dd v .
\]
Here $(s,v)$ are the tangential and normal coordinates of the column.
Each internal chord occurs with opposite orientations
(Figure~\ref{fig:contour-refinement}). The polygonal
interpolants converge uniformly to the arc and their derivatives, the
dyadic averages of $T$, converge in $L^1(I)$. This passes the finite
refinement identity to the limit for smooth tests. The total triangle
area at generation $j$ is at most $C2^{-j}|I|^2$, and the area formula
gives zero $|\dd v|$ mass to a fixed height on the arc. Bounded
approximation therefore also allows height indicators.

\begin{lemma}[Crossings and triangles on dyadic subintervals]\label{app:crossing-count}
Fix an enclosing interval $I$, a projection direction $t_\gamma$ with
$|\gamma|\ll1$ and a column of tangential width $O(w)$ centered at
abscissa zero. At almost every abscissa $s$, the full oriented polygon
in $I$ has $n_+(s)\le1+n_-(s)$ forward and backward crossings.
Let $P_J$ be the projection intervals of selected good edges at one generation, with coefficients $0\le c_J\le c$. Selection requires an intersection
of the edge or its refinement triangle with the original column.
Let $\chi$ indicate at least one such intersection and put
$\bar k(s)=w^{-1}\ind_{\{|s|\le C_0w\}}$. Then
\[
 \sum_{J\ {\rm selected}}c_J\int_{P_J}\bar k(s)\dd s
 \le Cc\min\{1,|I|/w\}\chi
     +2c\int_{\cup_{J\ {\rm selected}}P_J}\bar k(s)n_-(s)\dd s .
\]
At relative generation $j\ge0$, with $|J|\simeq2^{-j}w$, the triangle
area divided by $w^2$ is bounded, after an intersection, by
$C2^{-j}|U_{J_1}-U_{J_2}|\int_{P_J}\bar k(s)\dd s$.
\end{lemma}
\begin{proof}
Successive transverse crossings of a line alternate in sign. At each
abscissa retain the eligible forward crossing with largest coefficient.
Together the discarded crossings contribute at most $2c n_-(s)$.
The projected range has length at most $|I|$, giving the first term.
The area formula \cite[\S3.3]{EvansGariepy} also yields, for the arc,
\[
 \int_{\R}n_-(s)\dd s
 =\int_I(-T\cdot t_\gamma)_+\dd s\le C\int_I(1-T_1)\dd s .
\]
For a polygon the same upper bound follows by convexity on each edge.
The triangle area is at most $C|J|^2|U_{J_1}-U_{J_2}|$.
On a good edge $|P_J|\simeq|J|$, and an intersection puts $P_J$ inside
$[-C_0w,C_0w]$ for a fixed $C_0$. This gives the last bound using a
single $\bar k$ for all dyadic subintervals.
\end{proof}

\paragraph{Estimates at one generation.}
Let $\omega$ be a positive measure on the intervals of $\mathcal G(\ell,hr)$,
including the integrations in $\mathcal S_h$. Suppose
$\int G\,\dd\omega\le L\mathcal S_h[|I|G(I)]$ for every $G\ge0$.
For $u_I=|U_I-U_{\widehat I}|$ or $u_I=|U_{I_-}-U_{I_+}|$, Cauchy--Schwarz
and \eqref{eq:rung} give
\begin{equation*}\tag{G}\label{eq:generation-crossings}
 \int u_I\dd\omega
 \le \bigl(\omega(1)\,L\mathcal S_h[|I|u_I^2]\bigr)^{1/2}
 \le C\sqrt{\omega(1)\,L\A}.
\end{equation*}
Here $\omega(1)$ is the total mass. For the second choice of $u_I$, use
$U_I=(U_{I_-}+U_{I_+})/2$ and apply \eqref{eq:rung} to the two halves
with the allowed cutoff enlargement. On good intervals tangent normalization
changes the estimate by at most a constant.
At the same generation, a weight bounded by $L$ per unit length on bad intervals
or short components, or per unit of backward projected length, contributes
at most $CLK\A$. Each of these lengths is bounded by
$C\int(1-T_1)\dd s$ on its arc, as shown above. Equation~\eqref{eq:arc-energy}
and Lemma~\ref{lem:heat-budget} sum this integral with at most $K$ radii per block.

\subsection{Choice of the averaging width and control of the initial error}\label{sec:fat}

Fix a selected coefficient $\gamma$ in the interval of aperture $a_i$,
so $|\nu\cdot t_\gamma|\le Ce_i$. We first give the column estimate
for an average in an ellipse, then construct the averaging law.

\paragraph{Integration at fixed normal height.}
At radius $r$, a smooth kernel in axes $(t_\tau,n_\tau)$ with
semiaxes $pr,bpr$ and $|\gamma-\tau|\le Cb$ has the following density in the coordinates $Y=y+s t_\gamma+z n_\gamma$:
\[
 K(s,z)=\frac1{b(pr)^2}\,
 k_{\rm col}\!\left(\frac{(Y-y)\cdot t_\tau-s_0}{pr},
            \frac{(Y-y)\cdot n_\tau-z_0}{bpr}\right).
\]
Here $s_0,z_0$ are the center offsets along $t_\tau,n_\tau$, respectively,
and $k_{\rm col}$ is a probability density with uniformly bounded support
and $C^1$ norm. For a fixed center the support in $z$ has length $Cbpr$.
Tangential differentiation gives a factor of at most $C/(pr)$ since the angle
between the axes is $O(b)$. Thus
\begin{equation}\label{eq:column-slices}
 \int\sup_s K(s,z)\dd z\le\frac{C}{pr},\qquad
 \int\sup_s|\partial_s K(s,z)|\dd z\le\frac{C}{(pr)^2}.
\end{equation}
These slice bounds persist under any probability mixture of centers:
take the supremum inside the mixture, then integrate in $z$.
For each height the endpoints of the normal segment are independent of
the tangential abscissa. Thus the triangle correction differentiates
only its kernel, as in Lemma~\ref{app:crossing-count}.
The two interpolation weights have sum one.

For a narrow column the bound $h_i\le Ce_i^2$ lets us absorb
the endpoint errors in \eqref{eq:side} whenever
$d=|n_\gamma\cdot t_I|\ge C_* e_i$ and $|\nu\cdot t_I|\gtrsim d$.
Section~\ref{sec:stop-parent} gives the corresponding argument for
a wider column stopped at a width at which the crossing condition fails.

We also need the gradient in the coordinates of the averaging
ellipse. Put $d_\tau=\sqrt{1+\tau^2}$ and
$\delta=\max\{b,|\tau|,|\gamma|\}$. Direct
differentiation of $w_\gamma=v+\gamma q$ gives
\[
 \begin{aligned}
 d_\tau\,\partial_{t_\tau}w_\gamma
      &=A_{21}+(\gamma+\tau)f-\tau\gamma A_1,\\
 d_\tau\,b\partial_{n_\tau}w_\gamma
      &=b\bigl[\tau A_{21}+(\tau\gamma-1)f+\gamma A_1\bigr].
 \end{aligned}
\]
Since $d_\tau-1\le\tau^2/2$, the gradient
$(\partial_{t_\tau}w_\gamma,b\partial_{n_\tau}w_\gamma)$
differs from $(A_{21},0)$ by at most $C(\delta|f|+\delta^2m)$.
This estimate also applies to the smoothed matrix $B$.

In these coordinates convolve the nested kernel of
Section~\ref{sec:scalar} with the common kernel specified below.
Both kernels are related across successive dyadic scales by convolution with even kernels. The common kernel fits inside the averaging ellipse. Its addition preserves the domination used in
\eqref{eq:scalar-average-step}, since the largest factor of the ellipse kernel has
a positive central part and $j_0$ can be increased by a fixed amount.

In normalized ellipse coordinates, write $f_h$ for the smoothed scalar
and $\ell_h=J_1*j_h$ for the even probability density of the combined
one-step translation divided by $h$. For a prescribed shift $v_0$,
the convolution identity between consecutive scales and the fundamental theorem of calculus give
\[
 \sigma f_h(z)-\sigma f_{2h}(z+hv_0)
 =-h\int_{\R^2}\!\int_0^1
 \sigma\nabla f_h(z+\lambda h(v_0+v))\cdot(v_0+v)
              \,\ell_h(v)\dd\lambda\dd v .
\]
Here $j_h$ is the normalized one-step density of the common kernel.
At fine scales we choose $v_0$ by the scalar comparison. At coarser
scales we prescribe the shifts below, bound the negative part of the directional derivative
and sum the steps up to $pr$.

\paragraph{Block estimates and the smallest width.}
Fix an even, conjugation-invariant matrix norm $\Phi$ with
$\Phi(B)\le C_\Phi|B|_F$. For $s_1/s_2=2^{m_0}$, let $K$ be the even
probability density taking width $s_2$ to $s_1$, of diameter at most
$C\lambda r$. In the block coordinates this means
\[
 P_{s_1}(z)=\int_{\R^2}P_{s_2}(z-v)K(v)\dd v,\qquad
 F_s(z)=\int_{\R^2}F(z+v)P_s(v)\dd v .
\]
Keep $s_1/r,s_2/r$ fixed within each heat block. Integrating the
Jensen gap \eqref{eq:common-jensen} for $G=F_{s_2}$ and
$Q=F_{s_1}$ against the common enlarged cutoff and summing in $r$ gives
\begin{equation}\label{eq:compact-block}
 C C_\Phi\bigl[m_0+\lambda^2(1+N/\log N)\bigr]\A .
\end{equation}
To see this, fix $x_c$ and a subgradient $Z$ of $\Phi$ at $Q_{\mathfrak b}(x_c)$, and put
$d_s=\Phi(F_s)-Z:F_s$. Evenness of $K$ rewrites the integral exactly as
\[
 \int k_{\mathfrak b}(d_{s_2}-d_{s_1})+\int(K*k_{\mathfrak b}-k_{\mathfrak b})d_{s_2},
\]
with both cutoffs centered at $x_c$. The first term telescopes
within each block, leaving at most $m_0$ terms at the finest scales. At these scales
$d_s\le P_s*[\Phi(F)-Z:F]$ by convexity, so the enlarged cutoff
and the once-per-block bound in Lemma~\ref{lem:heat-budget} give the
first term in \eqref{eq:compact-block}. For the second, the first
moment of $K$ vanishes and $\|D^2k_{\mathfrak b}\|_\infty\le C R_{\mathfrak b}^{-d-2}$.
Taylor's formula bounds $|K*k_{\mathfrak b}-k_{\mathfrak b}|$ by $C(\lambda r/R_{\mathfrak b})^2$
times the enlarged cutoff majorant. Use $d_{s_2}\le 2 C_\Phi P_{s_2}*|F|_F$
and $\sum_{r\in\mathfrak b}(r/R_{\mathfrak b})^2\le 4/3$ for the mass term.
For the entry $c_{\rm phys}(F)=e_2^TFe_1$, the supporting form for
$|c_{\rm phys}|$ is $s_H c_{\rm phys}$ by \eqref{eq:polar}.

Let $a$ be a fixed multiple of $a_J$. The two initial trial widths are dyadic approximations to
$b_{\max}=C_{\rm w} a\log N$ and $a$, with a fixed $C_{\rm w}\ge1$. The tangential length used to test
for a crossing is a fixed multiple of $Spr$. Choose the smallest width $b_{\rm f}$ by rounding
$c_f h_0/p$ down to a dyadic number. Choose $c_f>0$ small
compared with the fixed support constants in the column estimates. Write $H_r=b_{\rm f}pr$. Then
\begin{equation}\label{eq:floor-scales}
 \beta\ll b_{\rm f}\simeq
 \frac{[\log\log N]^{3/4}}{\sqrt N}\ll a_H,\qquad
 H_r\simeq h_0 r\simeq e_*^2r .
\end{equation}
Indeed $b_{\rm f}/a_H\simeq(\log\log N)/\log N$. Both lists
therefore start above $S b_{\rm f}$. At $b>b_{\rm f}$ let $\tau$ be
the nearest multiple of $b$ to $\gamma$, so $|\gamma-\tau|\le Cb$.
At every width $|\tau|\le Ca$, $b_{\max}=o(1)$ and
$N b_{\max}^2\le C[\log N]^4$.

We record the algebra for the signed translations. In the ordered block coordinates put
$J=\bigl(\begin{smallmatrix}0&-1\\1&0\end{smallmatrix}\bigr)$.
Then $S_B=JB$ is symmetric for every trace-free $2$-by-$2$ matrix $B$. For a reference matrix
$Q$ put $m_Q=|Q|_F$. If $Q$ has a fixed relative
spectral gap for $JQ$, choose $s\in\{-1,1\}$ so that the eigenspace
closer to the vertical in the block coordinates is the eigenspace corresponding to the larger eigenvalue of $sJQ$.
For any $B$ write
\[
 sJB=y_B I+d_B v\otimes v,\qquad
 y_B=\lambda_{\min}(sJB),\quad d_B=\lambda_{\max}(sJB)-y_B .
\]
Here $v$ is a unit leading eigenvector, chosen arbitrarily when $d_B=0$.
Choose a unit leading eigenvector $u_*$ of $sJQ$, let $\omega$ be the
unoriented angle between $u_*$ and $v$, and put $s_{\min}=\sgn(y_Q)$.
At a reference with $d_Q\ge c m_Q>0$, set
\[
 D_{\rm sp}=|y_B|-s_{\min} y_B+d_B\sin^2\omega .
\]
The Frobenius linearization error at $Q$ controls $d_B\sin^2\omega$. The
nuclear-norm linearization error in the same eigenbasis controls $|y_B|-s_{\min} y_B$.
Both fall under the block estimate \eqref{eq:compact-block}. Appendix~\ref{app:translations} proves both
inequalities. If $Q=0$ use the zero
Frobenius subgradient. If the eigenvalue gap is smaller than a sufficiently
small multiple of $m_Q$, the scalar part is bounded away from zero
relative to $m_Q$ and supplies the sign. A small fixed cone about $Q/m_Q$
preserves the favorable sign of a sufficiently large tangential
translation. Outside that cone the Frobenius linearization error controls
$m_B=|B|_F$.

Take $P_h$ to be the image of the radial kernel $K_h$ under
$\operatorname{diag}(c\beta/b_{\max},c\beta)$ in the block coordinates.
It fits even the ellipse of aspect $\beta$ in the axes $(t_\gamma,n_\gamma)$:
$|\gamma|\lesssim a\ll b_{\max}$ bounds the projection of its long
semiaxis onto $n_\gamma$ by $C\beta h$. Choose $c$ small.
Convolving the oriented nested kernel with this common one gives
convolution identities with positive kernels between consecutive scales. Take $J_*=\lceil C_*\log\log N\rceil$
and $s_{\rm fine}=2^{-J_*-2}pr$. For every coarser step
$1\le j\le J_*$ and every width use
\[
 B(z)=\int_{\R^2}F(z+v)P_{s_{\rm fine}}(v)\dd v,\qquad
 q'(z)=\int_{\R^2}q(z+v)P_{s_{\rm fine}}(v)\dd v,\qquad F=Du_{\mathfrak b} .
\]
Each convolution at a step $1\le j\le J_*$ contains the factor $P_{s_{\rm fine}}$.
Let $\mathcal Q(y)$ be the box in the block coordinates about $y$ with widths $Spr,b_{\max}Spr$.
Use the uniform density on this box and set
\[
 Q_0=(P_{s_1}*F)(w_{\rm ref}),\qquad s_1/(pr)\in 2^{\mathbb Z}.
\]
Choose $s_1/(pr)$ once at fixed $N$, with first semiaxis in the block coordinates a fixed multiple of $Spr$ large enough to contain the enlarged tiles of
Section~\ref{sec:planar-angular}, after the geometric constants there are fixed.
The convolution kernel relating $B$ to $Q_0$ is bounded below by $c/V$ on that box,
where $V=b_{\max}(Spr)^2$. Indeed, in rescaled coordinates the
largest dyadic factor is positive on a fixed inner disk. Requiring
the next finitely many increments to lie near zero has fixed positive
probability, and all smaller increments together stay in that disk by
the geometric support bound.
The scale ratio is bounded by
$2^{C\log\log N}$, since $b_{\max}/\beta$ is polynomial in
$\log N$. The enlarged testing region may also include translations
of size $CH_r$ since $b_{\rm f}/b_{\max}\to0$.

Let $\lfloor u\rfloor_2$ be the largest dyadic number at most $u$.
Recall that $c_4<C_4/2$ and let $c_{\rm sp}$ be the relative-gap threshold.
When $d_{Q_0}\ge c_{\rm sp}m_{Q_0}>0$, let $\omega_0$ be the
angle of the eigenspace nearer to the vertical with the vertical. Set
\[
 b_0(w_{\rm ref})=
 \begin{cases}
 \lfloor b_{\max}\rfloor_2,&d_{Q_0}\ge c_{\rm sp}m_{Q_0}>0,                         |\omega_0|\le c_4 b_{\max},\\
 \lfloor a\rfloor_2,&Q_0=0\text{ or }d_{Q_0}<c_{\rm sp}m_{Q_0},\\
 \lfloor a\rfloor_2,&d_{Q_0}\ge c_{\rm sp}m_{Q_0}>0,                         |\omega_0|>c_4 b_{\max}.
 \end{cases}
\]
In this last case take the sign of the matrix entry in the block coordinates $c_{\rm phys}(Q_0)=(Q_0)_{21}$. All widths in this case have $\delta\le Ca$, so the gradient
comparison above has error $C(a|B_{11}|+a^2m_B)$. To average this error let $L$ be the common positive averaging operator, $Q_0=LB$,
$\bar m=Lm_B$ and $D=\bar m-m_{Q_0}$. Apply
\eqref{eq:contraction-variance} to $PB=B_{11}$. Since
$\bar m=m_{Q_0}+D$ and $a\le1$, Young's inequality gives
$aL|B_{11}|\le a|(Q_0)_{11}|+C(D+a^2m_{Q_0})$.
With $\sigma_0=\sgn c_{\rm phys}(Q_0)$ the negative part satisfies
$2L[-\sigma_0 c_{\rm phys}(B)]_+=L|c_{\rm phys}(B)|-|c_{\rm phys}(Q_0)|$.
To bound $a|(Q_0)_{11}|+a^2m_{Q_0}$, let $\omega_0$ be the angle of this
eigenspace with the vertical. The off-diagonal entry of $sJQ_0$
has magnitude
\[
 |(Q_0)_{11}|=\tfrac12 d_{Q_0}|\sin(2\omega_0)|
                  \simeq m_{Q_0}|\omega_0| .
\]
Here the gap is at least a fixed multiple of $m_{Q_0}$ and
$c a\log N\le|\omega_0|\le\pi/4$. Since $H_{11}=0$, the polar
identity gives $|(Q_0)_{11}|^2\le 2m_{Q_0}D_{\rm heat}(Q_0)$.
It follows that $a|(Q_0)_{11}|+a^2m_{Q_0}
\le C D_{\rm heat}(Q_0)/\log N$, where $D_{\rm heat}(B)=m_B-H:B$.

\paragraph{The crossing condition and the choice of width.}
At each candidate width $b>b_{\rm f}$ put $W_b=b/S$ and assign
$\gamma$ to the nearest point $\lambda$ of $c_gW_b\mathbb Z$. The crossing condition
at $(y,b,\lambda)$ holds if a regular level arc of $q$ or $q'$ joins the
sides $(z-y)\cdot t_\lambda=\pm M_{\rm slab}Spr$ inside the rectangle
$|(z-y)\cdot n_\lambda|\le DM_{\rm slab}bpr$, $|(z-y)\cdot t_\lambda|\le M_{\rm slab}Spr$.
In a common horizontal slab, the end intervals of two crossings
alternate on its boundary if their slopes differ by more than $Cb/S$.
The arcs must then meet: identify the four successive boundary intervals
with intervals in the four successive faces of a square and apply
\cite[Lemma~2.11, p.~136]{PascolettiZanolin}. For one scalar, regular
level arcs clipped between their last left and next right passages
are disjoint or coincide in the open slab. Thus at a fixed point only $O(1)$
values of $\lambda$ per scalar satisfy the crossing condition. At nearby centers
the same arc crosses a slightly shorter slab with a fixed enlargement of its normal width.

By the choices in Section~\ref{sec:plane-frame}, the crossing condition persists
under the fixed translations if the rectangle is enlarged by a fixed factor.
Section~\ref{sec:stop-parent} shows that any remaining intersection with $d\gtrsim e_i$
forces a crossing of the prescribed rectangular strip, including at a root interval with
small vertical chord component in a class $i\ge1$. Thus failure of the crossing
condition restricts intersections with a wider column.

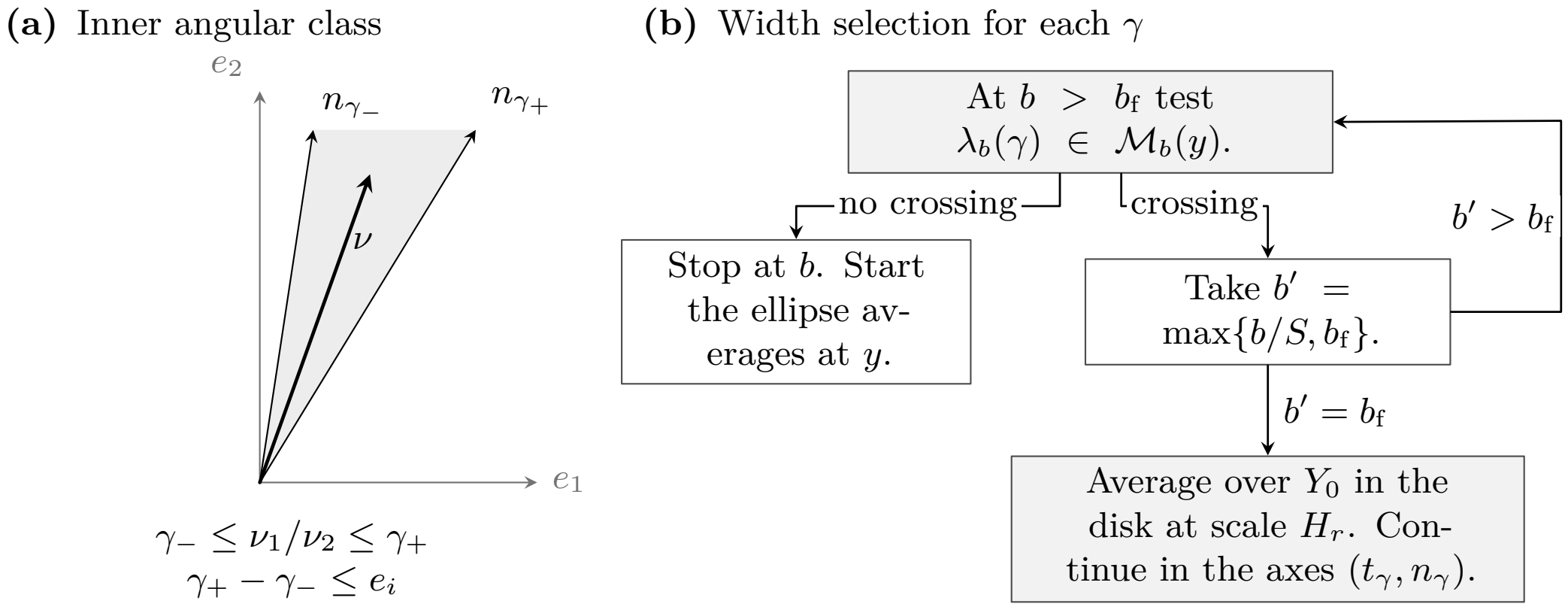
\begin{figure}[!htb]
\centering
\begin{tikzpicture}[x=1cm,y=1cm,font=\footnotesize,>=stealth,line cap=round,
 line join=round,decision/.style={draw=black!70,align=center,inner sep=3pt},
 patharrow/.style={->,line width=.52pt}]
 \begin{scope}
  \node[anchor=west] at (.05,4.90) {\textbf{(a)}\enspace Inner angular class};
  \coordinate (o) at (2.43,.88);
  \coordinate (lo) at (2.90,3.98);
  \coordinate (hi) at (4.33,3.98);
  \fill[black!7] (o)--(lo)--(hi)--cycle;
  \draw[->,thin,black!55] (o)--(4.87,.88) node[right] {$e_1$};
  \draw[->,thin,black!55] (o)--(2.43,4.32) node[above left] {$e_2$};
  \draw[->] (o)--(lo) node[above right,inner sep=2pt] {$n_{\gamma_-}$};
  \draw[->] (o)--(hi) node[above right] {$n_{\gamma_+}$};
  \draw[->,line width=.88pt] (o)--(3.40,3.59);
  \node[right,inner sep=2pt] at (3.17,3.00) {$\nu$};
  \node[align=center] at (2.72,.21)
     {$\gamma_-\le\nu_1/\nu_2\le\gamma_+$\\$\gamma_+-\gamma_-\le e_i$};
 \end{scope}
 \begin{scope}[shift={(5.64,0)}]
  \node[anchor=west] at (.02,4.90) {\textbf{(b)}\enspace Width selection for each $\gamma$};
  \node[decision,fill=black!5,text width=4.05cm] (test) at (4.10,4.05)
    {At $b>b_{\rm f}$ test $\lambda_b(\gamma)\in\mathcal M_b(y)$.};
  \node[decision,text width=2.86cm] (ellipse) at (1.51,2.38)
    {Stop at $b$. Start the ellipse averages at $y$.};
  \node[decision,text width=3.00cm] (next) at (5.66,2.38)
    {Take $b'=\max\{b/S,b_{\rm f}\}$.};
  \draw[patharrow] ([xshift=-.27cm]test.south)--(3.83,3.31)--
       node[midway,fill=white,inner sep=1pt] {no crossing} (1.51,3.31)--(ellipse.north);
  \draw[patharrow] ([xshift=.27cm]test.south)--(4.37,3.31)--
       node[midway,fill=white,inner sep=1pt] {crossing} (5.66,3.31)--(next.north);
  \draw[patharrow] (next.east)--(8.24,2.38)--(8.24,4.06)
       node[midway,left,fill=white,inner sep=1pt] {$b'>b_{\rm f}$}--(test.east);
  \node[decision,fill=black!5,text width=4.30cm] (disk) at (5.66,.47)
    {Average over $Y_0$ in the disk at scale $H_r$. Continue in the axes $(t_\gamma,n_\gamma)$.};
  \draw[patharrow] (next.south)--node[midway,right] {$b'=b_{\rm f}$} (disk.north);
 \end{scope}
\end{tikzpicture}
\caption{For each pair in the angular class, select two consecutive values of $\gamma$ and choose a width for each value.
Panel (a) shows $\nu_2>0$ with angular spacings exaggerated.
Each of the two consecutive values $\gamma$ has weight $\lambda_\gamma$.
In (b) the reference point determines $b_0$. The selection stops above
$b_{\rm f}$ if the crossing condition fails. If the condition holds at every
larger trial width, the initial average at $b_{\rm f}$ is isotropic and the
subsequent averages use ellipses of aspect ratio $\beta$. The test applies only at widths
$b>b_{\rm f}$.}
\label{fig:width-decision}
\end{figure}

Let $\mathcal M_b(y)$ be the set of values $\lambda$ satisfying the crossing condition,
and let $\lambda_b(\gamma)$ be the value assigned to $\gamma$, taking the smaller
value in a tie. With $w_{\rm ref}$ already chosen in $\mathcal Q(y)$, set
\[
 \begin{aligned}
 b_{k+1}&=\max\{b_{\rm f},b_k/S\},&
 k_{\rm f}&=\min\{k:b_k=b_{\rm f}\},\\
 k_*&=\min\bigl(\{k<k_{\rm f}:\lambda_{b_k}(\gamma)\notin
                 \mathcal M_{b_k}(y)\}\cup\{k_{\rm f}\}\bigr),&
 b_{\rm stop}&=b_{k_*}.
 \end{aligned}
\]
Here $k\ge0$, and the crossing condition holds at each trial preceding $k_*$.
For $k_*>0$, denote the preceding trial width by $b_{\rm prev}=b_{k_*-1}$.
The two stopping alternatives in Figure~\ref{fig:width-decision} give
\[
 \begin{aligned}
 b_{\rm stop}>b_{\rm f}&\ \Longrightarrow\
     \lambda_{b_{\rm stop}}(\gamma)\notin\mathcal M_{b_{\rm stop}}(y),\\
 b_{\rm stop}=b_{\rm f}&\ \Longrightarrow\
     b_{\rm f}<b_{\rm prev}\le S b_{\rm f},\quad
     |\gamma-\lambda_{b_{\rm prev}}(\gamma)|\lesssim b_{\rm f}.
 \end{aligned}
\]
There are two initial lists, each of length $O(\log\log N)$.
For a fixed value satisfying the crossing condition at one width, only $O(1)$
ellipse orientations can occur at the next width.

To see that the stopping width is Borel, first consider the test for $q$.
In a closed coordinate box containing the rectangle, a crossing occurs
if and only if there are an integer $n\ge1$, a level $\ell$ and a
compact connected subset $K$ of the rectangle meeting both end faces, with
\[
 q|_K=\ell,\qquad |\ell|\le n,\qquad
 \min_{z\in\T^2}\bigl(|q(z)-\ell|+|\nabla q(z)|\bigr)\ge1/n .
\]
The last condition makes $\ell$ a regular value. Its level components
are circles, so such a $K$ contains an arc joining the faces. For fixed
$n$ the conditions are closed in the $C^1$ scalar, the rectangle, $\ell$
and $K$ with the Hausdorff metric. The nonempty compact connected
subsets of the coordinate box form a compact space. Projecting out
$K$ and $\ell\in[-n,n]$ gives a closed event, and the union over $n$
is Borel. At the first admissible $n$, Section~\ref{sec:weights} gives a Borel choice
of $K$ and, if needed, a center in a closed tile. The same argument applies to
$q'$. The first failure in the finite list thus gives a Borel stopping
width.

Fix $t,x_c$, a heat block $\mathfrak b$, a radius $r=r_\ell$ in that block,
the sign of the time comparison, the averaging scale $h=2^{-j}pr$
($1\le j\le J_*$), and the segment fraction $0\le t'\le1$.
Let $\Omega_i$ be the remaining active pairs in the $i$th inner angular class of
Section~\ref{sec:scalar}. For each of the two selected values $\gamma$, restrict
the joint measure to $\{b_{\rm stop}=b\}$ as follows:
\[
 \begin{aligned}
 \dd\Pi_{i,\gamma,b,j,t'}={}&
 \ind_{\Omega_i}(x,y)\lambda_\gamma(x,y)\dd\pi_\ell(x,y)\,
 \frac{\ind_{\mathcal Q(y)}(w_{\rm ref})}{|\mathcal Q(y)|}\dd w_{\rm ref}\\
 &\quad\times\ind_{\{b_{\rm stop}(y,w_{\rm ref},\gamma)=b\}}\,
 \kappa_{b,j,t'}^{\gamma,\sigma}(z\mid y,w_{\rm ref})\dd z .
 \end{aligned}
\]
The scalar sign $\sigma$ is fixed by the time sign and $\sgn\nu_2$.
The derivative integral further carries $|\nu_2|\le2$, the step length $h/r$, $\dd t'$, and $p_{\mathfrak b}(x-x_c)\dd x_c\dd t$
in the radius sum. To fix a preceding trial width and its selected slope,
insert the corresponding indicator in $\dd\Pi$. These restrictions preserve the
original weights. The cone bounds below are uniform in the averaging increment, so
their nonnegative upper bounds can be integrated against the spatial marginal.

In the block coordinates, write $K_h^{\rm nat}$
for the averaging kernel of the ellipse and let $G_h$ be $K_h^{\rm nat}$ convolved
with the positive convolution kernel relating $P_{s_{\rm fine}}$ and $P_h$. Let $J_h^{\rm step}$ be
the even one-step law taking $K_h^{\rm nat}*P_h$ to
$K_{2h}^{\rm nat}*P_{2h}$. With starting point $Y$, center $C_h(Y)$
after the steps at smaller widths and prescribed physical translation $d_h$ on
the current step, the density after factoring out $B$ is
\[
 k_{j,t'}(z\mid Y)=\int G_h\bigl(z-C_h(Y)-t'(d_h+v)\bigr)J_h^{\rm step}(\dd v).
\]
For $b>b_{\rm f}$, $Y=y$ and $\kappa=k_{j,t'}(\cdot\mid y)$.
At $b=b_{\rm f}$ the initial disk law below supplies an additional integral.
The positive ellipse kernel at width $h$ gives the density bound even at $t'=0$.

\paragraph{Signed steps above the smallest width.}
In the regular case orient $u_*$ towards $n_\gamma$ and put
$\alpha=|u_*\cdot t_\gamma|$. For the scalar sign $\sigma$ set $\sigma'=-s\sigma$.
Since $t_\gamma^TJ=-(\gamma,1)/d_\gamma$, the signed directional derivative
of $P_{s_{\rm fine}}*w_\gamma$ along $V$ is
$\sigma(\gamma,1)BV=d_\gamma\sigma' t_\gamma^T(sJB)V$.
Fix $h=2^{-j}pr$, $1\le j\le J_*$. The even averaging step contributes $O(1),O(b)$
to $V$ in the axes $(t_\gamma,n_\gamma)$. Add the tangential translation
$\sigma' C_1s_{\min} t_\gamma$. In the middle range
$c_{\rm sm}b/S\le\alpha\le C_4b$, also add
$\sigma' C_2\sgn(u_*\cdot t_\gamma)b n_\gamma$. Then
\[
 [-\sigma' t_\gamma^T(sJB)V]_+\le C D_{\rm sp}
 + C m_B\begin{cases}
 b^2,&\alpha<c_{\rm sm}b/S,\\
 0,&c_{\rm sm}b/S\le\alpha\le C_4b,\\
 \alpha^2,&\alpha>C_4b .
 \end{cases}
\]
In the middle range the two eigenvector factors have a favorable
sign unless the angular error already bounds the term. In the last range there is
a preceding trial width at which the crossing condition holds. Indeed a regular initial
width is $b_0=\lfloor b_{\max}\rfloor_2\ge b_{\max}/2$. There
$\alpha\le c_4b_{\max}+C a\le C_4 b_0$ for large $N$, since
$a/b_{\max}\le1/\log N$ and $c_4<C_4/2$. Appendix~\ref{app:translations}
chooses the translation constants $C_1,C_2$ and proves the estimates.

In the exceptional cases use tangential shifts. At $Q_0=0$ the
zero Frobenius subgradient controls $m_B$. In the case of a small spectral gap a
fixed cone about $Q_0/|Q_0|_F$ preserves the sign of the scalar part;
outside it the Frobenius linearization error controls $m_B$. In the case of a large initial angle use the sign of $c_{\rm phys}(Q_0)$ and the preceding bounds for the $(2,1)$ entry and the Frobenius norm. In each case the centers of the translated averages at $b>b_{\rm f}$ stay within $Ch,Cbh$ of $y$ in the axes of the averaging ellipse, since the shifts at smaller scales sum geometrically.

For fixed values of $y,w_{\rm ref},b$ and a fixed ellipse center, the spatial kernel at
$z$ has density at most $C/(bh^2)$ on an enlarged ellipse of semiaxes
$Ch,Cbh$ relative to $y$. The estimate is uniform over signed targets
assigned to that center. Cover the ellipse by $C/b$ balls of radius
$Cbh$ and apply \eqref{eq:local-marginal}. The integral of this bound
against the actual second marginal is at most
\begin{equation}\label{eq:width-fraction}
 C\Lambda d_{b,j},\qquad
 d_{b,j}=\min\!\left\{1,
 \left(\frac{h_0}{b\,2^{-j}p}\right)^{1-\theta}\right\},
 \qquad b>b_{\rm f}.
\end{equation}
Before the stopping decision, the uniform choice of $w_{\rm ref}$ in $\mathcal Q(y)$ contributes
the density $1/V$, up to a fixed factor. The joint density at
$(w_{\rm ref},z)$ in this case is consequently bounded by
$C\Lambda d_{b,j}/V$ on the enlarged reference box. All restrictions enter as weights in $[0,1]$ in the original
integral. After the initial width retain the condition that an admissible
minimizing point $y$ satisfies the crossing condition at the preceding width.
The same arc gives a crossing near $z$ in a slightly enlarged rectangular strip,
since the displacement in the axes at the preceding width is at most $Cpr,Cb_{\rm prev}pr$.
Bounded overlap allows only $O(1)$ choices of previous and current orientations
per width. At an initial width there are only $O(1)$ ellipse orientations.
Each $\gamma$ has one stopping width. At each point $x$ the two interpolation weights sum to one. Thus each fixed-width estimate below retains the factor $d_{b,j}$.

\paragraph{The initial disk at the smallest width.}
Fix $\gamma$, the scalar sign, $w_{\rm ref}$, and the preceding trial width
and its selected value $\lambda$ at $y$.
Let $\varphi=\sigma w_\gamma$ with the selected sign. For the dyadic widths
$s=2^{-j}H_r$, $j\ge1$, put
$c_{\rm disk}(y)=y+3\sum_{s<H_r}s e_s(y)$, using the directions for
this $\varphi$. This is the center construction of Figure~\ref{fig:scalar-centers},
now at width $H_r$. Iterating \eqref{eq:scalar-average-step} gives
\[
 \varphi(y)\le\int_{B_{H_r}} \varphi(c_{\rm disk}(y)+v)K_{H_r}(v)\dd v
          +C\sum_{s<H_r}s D_s(y).
\]
Thus $Y_0=c_{\rm disk}(y)+v$ has density at most $C/H_r^2$ on
$B_{4H_r}(y)$. Keep the coefficient, sign, reference point, and data from the
preceding width fixed in this integral. We estimate the error for all directions at once.

At a fixed dyadic ratio $s/r$, the fine gradient and the averaging
operator from width $s/2$ to $2^{j_0}s$ are
\[
 G(z)=\int_{B_{s/2}}D_x u_{\mathfrak b}(z+v)K_{s/2}(v)\dd v,\qquad
 (LA)(z)=\int_{\R^2}A(z+v)L_s(v)\dd v ,
\]
where $L_s$ is the finite-step density in the proof of
Lemma~\ref{lem:scalar-moving-center}. Set $Q=LG$, $\bar m=L|G|_F$ and
$D=\bar m-|Q|_F$. For every unit vector $e$,
\begin{equation}\label{eq:isotropic-jensen}
 0\le L|G^Te|-|Q^Te|
           \le\sqrt{\bar m^2-|Q|_F^2}\le\sqrt{2\bar m D}.
\end{equation}
This is \eqref{eq:contraction-variance} with $PG=G^Te$.
At fixed $s/r$, the integrated Jensen gaps $\int D$ for the Frobenius norm sum over the radii to at most $C D(t)$ by the telescoping sum over dyadic scales in
Lemma~\ref{lem:scalar-moving-center}, including the nondecreasing
block heat times. The masses $\int\bar m$ sum to at most $CN D(t)$.
Cauchy--Schwarz bounds the sum of the right side of
\eqref{eq:isotropic-jensen} by $C\sqrt N D(t)$ after integration
in space. This majorant is independent of the direction and of the
localization center. Integrate against $\mu\le\Lambda\dd y$ and
sum the normalized averaging step lengths $s/r$, whose sum is $O(H_r/r)$.
Since $\Lambda H_r/r\lesssim1$, the disk comparison contributes at most
\begin{equation}\label{eq:disk-cost}
 C\sqrt N\,\A .
\end{equation}
The signed scalar $w_\gamma$ has bounded normalization. Thus the
same estimate applies when its direction and sign depend on the pair.

\paragraph{Signed steps at the smallest width.}
From $Y_0$ take the finer averaging steps $j>J_*$ in the exact axes
$(t_\gamma,n_\gamma)$ with aspect ratio $\beta$.
Their recentering can depend on $Y_0$ and is bounded by
$C h_{\rm fin},C\beta h_{\rm fin}$, where $h_{\rm fin}=2^{-J_*}pr$.
For $1\le j\le J_*$ keep the signed translations fixed by $w_{\rm ref},\gamma$ and
the sign, independently of $Y_0$. In the regular case with
$\alpha\le C_4 b_{\rm f}$, use
\begin{equation}\label{eq:floor-drift}
 \begin{aligned}
 V={}&\sigma' C_1s_{\min} t_\gamma
   +\sigma' C_2\sgn(u_*\cdot t_\gamma)(\alpha+\beta)n_\gamma
   +\eta_t t_\gamma+\eta_n n_\gamma,\\
 & |\eta_t|\le C,\qquad |\eta_n|\le C\beta .
 \end{aligned}
\end{equation}
Here $hV$ is the physical step. The even kernel supplies the last two
terms in $V$, and $u_*\cdot n_\gamma\ge1/2$. The normal translation now has
size $\alpha+\beta$. As shown in Appendix~\ref{app:translations}, this
gives
\begin{equation}\label{eq:floor-cone}
 [-\sigma' t_\gamma^T(sJB)V]_+\le C(D_{\rm sp}+\beta^2m_B).
\end{equation}
For $\alpha>C_4b_{\rm f}$ take only the tangential translation. The bound
is $C(D_{\rm sp}+\alpha^2m_B)$ and the crossing condition at the preceding width controls the second term below. The exceptional cases use the
same tangential comparisons as above. The components of the averaging increments are bounded by $C$ and $C\beta$, respectively. In every case the total deterministic displacement in
the coordinates $(t_\gamma,n_\gamma)$ is $O(pr),O(b_{\rm f}pr)$.

\begin{figure}[H]
\centering
\begin{tikzpicture}[x=1cm,y=1cm,font=\footnotesize,line cap=round,
                    line join=round,dim/.style={<->,thin},pt/.style={circle,
                    fill=black,inner sep=0pt,minimum size=3pt}]
\begin{scope}
  \node[anchor=west] at (0,3.10) {\textbf{(a)} Initial disk average};
  \draw[fill=black!3] (3.33,1.51) circle (.94);
  \coordinate (iy) at (1.03,1.38);
  \coordinate (ic) at (3.33,1.51);
  \coordinate (iY) at (3.73,1.83);
  \draw[->,thin] (iy) -- (ic) node[pos=.29,below=3pt] {$\le 3H_r$};
  \draw[->,thin] (ic) -- (3.33,2.45) node[midway,left] {$H_r$};
  \draw[thin] (ic) -- (iY);
  \node[pt] at (iy) {}; \node[above=1pt] at (iy) {$y$};
  \node[pt] at (ic) {}; \node[below=1.5pt] at (ic) {$c_{\rm disk}(y)$};
  \node[pt] at (iY) {}; \node[above=1pt] at (iY) {$Y_0$};
\end{scope}
\begin{scope}[xshift=7.1cm]
  \node[anchor=west] at (0,3.10) {\textbf{(b)} Rectangle-limited overlap, $h\le H_r$};
  \draw[fill=black!3] (2.70,1.62) circle (1.02);
  \fill[black!16] (2.16,1.53) rectangle (3.12,1.75);
  \draw[dashed] (2.16,1.53) rectangle (3.12,1.75);
  \draw[dim] (2.16,1.02) -- (3.12,1.02) node[midway,above=0pt,inner sep=.8pt] {$O(h)$};
  \draw[thin] (3.16,1.53) -- (4.11,1.53);
  \draw[thin] (3.16,1.75) -- (4.11,1.75);
  \draw[dim] (4.01,1.53) -- (4.01,1.75);
  \node[anchor=west] at (4.14,1.64) {$O(\beta h)$};
  \node at (2.67,2.18) {$D_y$};
\end{scope}
\begin{scope}[yshift=-3.13cm]
  \node[anchor=west] at (0,3.10) {\textbf{(c)} Disk-limited overlap, $h\ge H_r$};
  \draw[fill=black!3] (2.83,1.53) circle (.91);
  \begin{scope}
    \clip (2.83,1.53) circle (.91);
    \fill[black!16] (.57,1.37) rectangle (5.16,1.70);
  \end{scope}
  \draw[dashed] (.57,1.37) rectangle (5.16,1.70);
  \draw[dim] (1.92,.37) -- (3.74,.37) node[midway,below] {$2H_r$};
  \draw[thin] (1.92,.43) -- (1.92,.65);
  \draw[thin] (3.74,.43) -- (3.74,.65);
  \node at (2.80,2.03) {$D_y$};
  \node[anchor=south east] at (5.13,1.72) {$R_z$};
\end{scope}
\begin{scope}[xshift=7.1cm,yshift=-3.13cm]
  \node[anchor=west] at (0,3.10) {\textbf{(d)} Direction $t_\lambda$ at the preceding width};
  \draw[fill=black!3] (.38,.83) rectangle (5.39,2.38);
  \node[anchor=north west] at (.43,2.36) {$y+E_\lambda$};
  \coordinate (dy) at (2.76,1.60);
  \draw[dashed,->] (.53,1.60) -- (5.21,1.60) node[pos=.93,below=1pt] {$t_\lambda$};
  \draw[thin,->] (dy) -- (4.22,1.25);
  \draw[thin,->] (dy) -- (4.24,1.78);
  \draw[thin,->] (dy) -- (4.13,2.01);
  \node[right=1.2pt] at (4.13,2.01) {$t_\gamma$};
  \node[pt] at (dy) {}; \node[below left=0pt] at (dy) {$y$};
  \draw[thin] (.38,.77) -- (.38,.46);
  \draw[thin] (5.39,.77) -- (5.39,.46);
  \draw[dim] (.38,.52) -- (5.39,.52) node[midway,below] {$\simeq H_r+h$};
  \draw[thin] (5.45,.83) -- (5.76,.83);
  \draw[thin] (5.45,2.38) -- (5.76,2.38);
  \draw[dim] (5.68,.83) -- (5.68,2.38) node[midway,right=1pt] {$\simeq H_r$};
\end{scope}
\end{tikzpicture}
\caption{Disk averaging at the smallest width. In (a),
$Y_0=c_{\rm disk}(y)+v$ with $|v|\le H_r$. In (b) and (c), $z$ is
fixed. The shaded intersection $D_y\cap R_z$ has tangential extent
$O(\min\{H_r,h\})$ and normal extent $O(\beta h)$, giving the area
bound in \eqref{eq:floor-density}. In (d), $y$ is fixed. For a fixed value
$\lambda$ at the preceding trial width, the supports of the averages in all directions $t_\gamma$
assigned to $\lambda$ lie in the rectangle $y+E_\lambda$.}\label{fig:floor-sampling}
\end{figure}
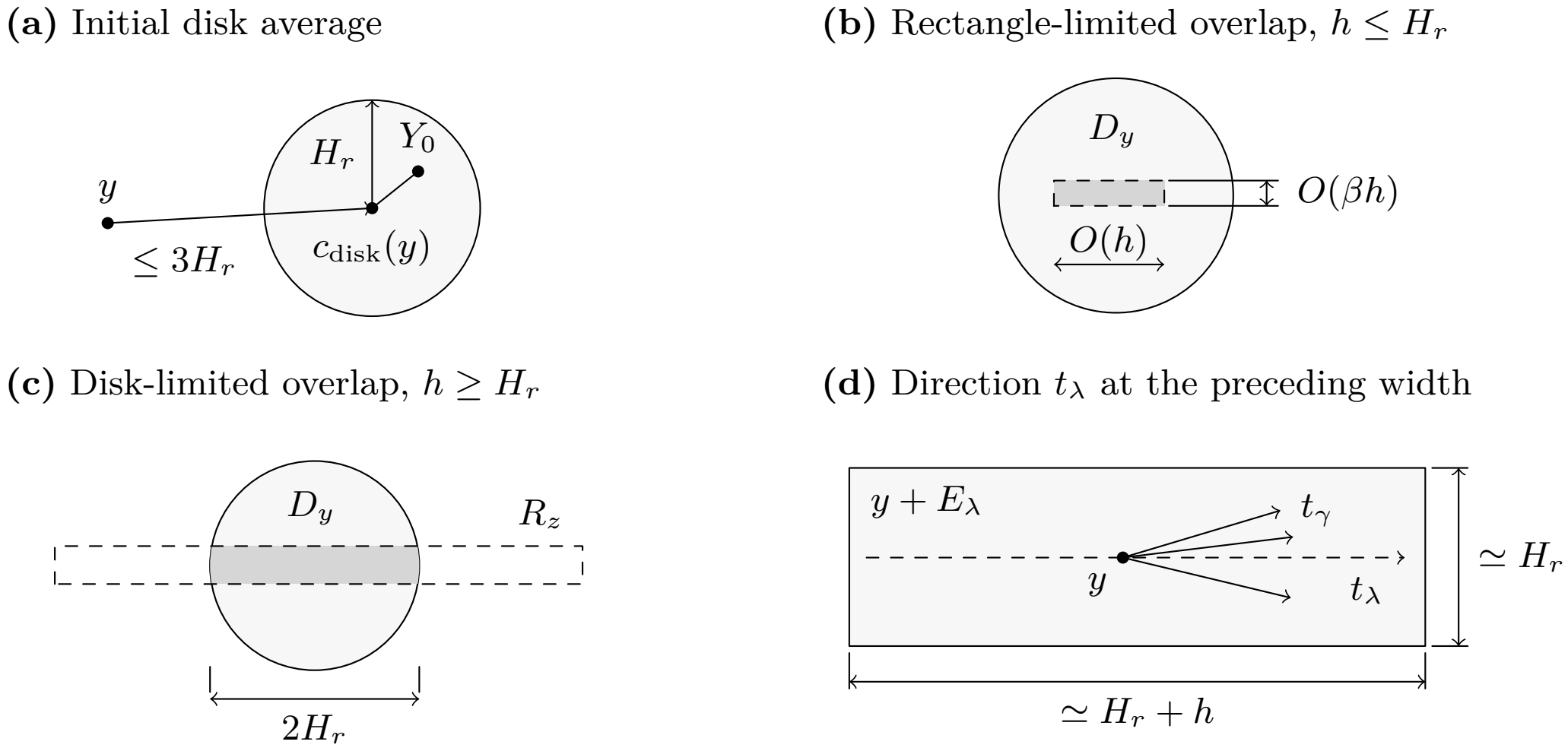

Fix $w_{\rm ref},z,h$ and the fraction of the current step.
Figure~\ref{fig:floor-sampling} shows how fixing $z$ restricts the
possible starting points $Y_0$ to the averaging disk $D_y$ and the thin
rectangle $R_z$. With $y$ fixed, panel (d) shows a single rectangle
containing all auxiliary points corresponding to one value at the preceding width.

\begin{lemma}[Density estimates at a fixed preceding width and direction]\label{lem:floor-parent}
Fix $r=r_\ell$, an averaging step $h=2^{-j}pr$ with $1\le j\le J_*$, its fraction
$t'$ and the scalar sign. When $b=b_{\rm f}$, the density of the integration point
conditional on $y,w_{\rm ref},\gamma$ satisfies
\begin{equation}\label{eq:floor-density}
 \kappa_{b_{\rm f},j,t'}^{\gamma,\sigma}(z\mid y,w_{\rm ref})
 \le \frac{C}{H_r(H_r+h)} .
\end{equation}
Fix the preceding trial width $b_{\rm prev}$ and its selected value $\lambda$. Let
$m_\lambda\dd w_{\rm ref}\dd z$ be the $(w_{\rm ref},z)$ marginal
of the measures $\Pi_{i,\gamma,b_{\rm f},j,t'}$ restricted to
$b_{k_*-1}=b_{\rm prev}$ and $\lambda_{b_{\rm prev}}(\gamma)=\lambda$,
summed over $i,\gamma$. There is one rectangle $E_\lambda$ in the axes $(t_\lambda,n_\lambda)$, with side lengths $C(H_r+h),CH_r$, such that
\begin{equation*}\tag{P}\label{eq:parent-joint-density}
 m_\lambda(w_{\rm ref},z)
 \le \frac{C}{V}\,\frac{\mu_\ell(z-E_\lambda)}{H_r(H_r+h)}
 \le \frac{C\Lambda}{V}
 \qquad \text{almost everywhere}.
\end{equation*}
\end{lemma}
\begin{proof}
Conditional on $y,w_{\rm ref},\gamma,\sigma$, the prescribed translation at the coarser steps,
including $t'd_h$, is a vector $d$ independent of $Y_0$, with
components $O(h),O(b_{\rm f}h)$ in the axes $(t_\gamma,n_\gamma)$. The fine shift
may depend on $Y_0$, but its components are $O(h_{\rm fin}),O(\beta h_{\rm fin})$
and $h_{\rm fin}\le h$. The density of the ellipse kernel and the remaining averaging increments
therefore give
\[
 k_{j,t'}(z\mid Y_0)\le \frac{C}{\beta h^2}\ind_{R_z}(Y_0),\quad
 R_z=z-d+[-Ch,Ch]t_\gamma+[-C\beta h,C\beta h]n_\gamma .
\]
The disk law has density at most $C/H_r^2$ on
$D_y=B_{H_r}(c_{\rm disk}(y))\subset B_{4H_r}(y)$. Its intersection
with $R_z$ has projection lengths at most $C\min(H_r,h)$ and $C\beta h$.
Thus the integral of $k_{j,t'}(z\mid Y_0)$ against that law is at most
$C\min(H_r,h)\beta h/(H_r^2\beta h^2)$, proving \eqref{eq:floor-density}.

For every $\gamma$ assigned to this $\lambda$, the normal displacement along
$n_\lambda$ is $O(H_r+b_{\rm f}h+|\gamma-\lambda|h)=O(H_r)$,
because $|\gamma-\lambda|\lesssim b_{\rm f}$ and $h\le pr$.
The tangential displacement is $O(H_r+h)$. Hence the bound in
\eqref{eq:floor-density} can be multiplied by the common indicator
$\ind_{z-E_\lambda}(y)$. The reference point has density $\ind_{\mathcal Q(y)}/|\mathcal Q(y)|$.
Bound this by $C/V$,
sum the disjoint angular classes with interpolation weights
$\sum_\gamma\lambda_\gamma(x,y)=1$, and take the second marginal
$\mu_\ell$. This proves the first inequality in \eqref{eq:parent-joint-density}.
The second uses $|E_\lambda|\le CH_r(H_r+h)$ and
$\mu_\ell\le\Lambda\dd y$.
\end{proof}
In the directional estimate we retain only tiles carrying positive mass
of this restricted marginal. Each such tile has a contributing center $y$ with
$w_{\rm ref}\in\mathcal Q(y)$ for which the crossing condition holds at the preceding
width and the selected value $\lambda$.
On this support the enlarged cutoff from Section~\ref{sec:heat} bounds
the original block cutoff.

At fixed $Y_0$ write $K_{Y_0}(s,z)$ for the final translated kernel
in the axes $(t_\gamma,n_\gamma)$, including its selected center. Its semiaxes are
$pr,\beta pr$, so \eqref{eq:column-slices} applies. The density after
the disk integration is
\[
 \int_{B_{H_r}} K_{c_{\rm disk}(y)+v}(s,z)K_{H_r}(v)\dd v .
\]
It satisfies the same mass and derivative bounds. Measured from the original minimizing
point $y$, the support has tangential extent $Cpr$ and normal extent
$C(H_r+\beta pr+b_{\rm f}pr)\lesssim e_*^2r$ by
\eqref{eq:floor-scales}. Each final column thus satisfies the narrow column estimates on the original level curves.

\subsection{The angular and triangle contributions}\label{sec:planar-angular}

Only the normal segment contains the term involving $\nabla^\perp q$ in
\eqref{eq:current}. We first bound this term by a quantity $B_*$ defined below.
At a fixed generation, an enclosing interval contributes once if any associated chord
or triangle intersects the original column. The second part of this subsection uses
a spanning level arc to bound the initial averaging error. Put $k=1+\max_i(a_i/p)$
and use the inner angular classes and the ordered sets of Section~\ref{sec:scalar}.
The normal width satisfies $h_i\le Ce_i^2$ on the narrow
columns. For the wider columns use failure of the crossing condition at the stopping width, as quantified in Section~\ref{sec:stop-parent}.
Fix $r=r_\ell$ and a selected coefficient $\gamma$. Write $\zeta$ for the starting
normal coordinate relative to $y$. Keep the reference point and, at $b=b_{\rm f}$,
the initial disk average as part of the selected column. For the prescribed sign and coefficient put
\[
 \dd L_y^\gamma(w_{\rm ref},Y)=
 \frac{\ind_{\mathcal Q(y)}(w_{\rm ref})}{|\mathcal Q(y)|}\dd w_{\rm ref}
 \begin{cases}
  \rho_y(Y)\dd Y,&b_{\rm stop}=b_{\rm f},\\
  \delta_y(\dd Y),&b_{\rm stop}>b_{\rm f}.
 \end{cases}
\]
Here the stop is evaluated at $(y,w_{\rm ref},\gamma)$ and $\rho_y$ is the
translated disk density for this signed scalar. For each choice of the integration variables let
$K(s,\zeta)$ be the final translated column kernel.
For the polygonal and triangle contributions, use the measure on the starting heights given by
\[
 \dd H_K(\zeta)=\big[pr\sup_s K(s,\zeta)
             +(pr)^2\sup_s|\partial_sK(s,\zeta)|\big]\dd\zeta ,
 \qquad H_K(\R)\le C
\]
where the mass bound follows from \eqref{eq:column-slices}. This measure dominates the height factors for both tests. Since the tangential support has length at most $Cpr$, the actual
height law $(\int K(s,\zeta)\dd s)\dd\zeta$ is bounded by $C\dd H_K$.
More explicitly, at fixed starting height $\zeta$, this column consists
of the points $y+s t_\gamma+v n_\gamma$ with $K(s,\zeta)>0$ and $v$ between
$\zeta$ and $(x-y)\cdot n_\gamma$. Denote it by $\mathcal C$. At a zero of the smooth nonnegative kernel its tangential derivative also vanishes.
For a good $I\in\mathcal G(\xi,a_i r)$, let $\mathcal E_{I,-1}$ be the
chords of its arclength subdivision at scale $pr$. For $j\ge0$, let $\mathcal E_{I,j}$
consist of the closed triangles formed by bisecting the intervals of generation $j$,
counted from this subdivision. Put
\[
 \chi_{I,j}=\ind_{\{\exists E\in\mathcal E_{I,j}:E\cap\mathcal C\ne\varnothing\}} .
\]
Thus even an interior triangle intersection counts, before any enlargement
(Figure~\ref{fig:parent-contact}). At each generation the family is finite.
Write $\{K(s,\zeta)>0\}=\bigcup_{n\ge1}\{K(s,\zeta)\ge1/n\}$.
At each threshold the intersection condition has a Borel graph and compact
sections in the point on the chord or triangle, so its projection is Borel.
This gives measurability of $\chi_{I,j}$. A subfamily selected by a
tangent or sign test only decreases this indicator. Use the inner angular classes $\Omega_i$ from Section~\ref{sec:fat}.
For a fixed $t,x_c,r=r_\ell$, write
\[
 \mathcal B_{i,j}(x,y)=\sum_\gamma\lambda_\gamma(x,y)
 \int \dd L_y^\gamma\int \dd H_K(\zeta)\int_{\R}
 \sum_{\substack{I\in\mathcal G(\xi,a_i r)\\ I\ {\rm good}}}
                       \chi_{I,j}\,\dd\xi .
\]
Integrating over points $x$, centers, times and radii, define
\[
 \begin{aligned}
 B_{i,j}&=\sum_{\ell\in\mathcal J}\int_0^T\!\int_{\T^2}\!\int_{\T^2}
 p_{\mathfrak b(\ell)}(x-x_c)\ind_{\Omega_i}(x,Y_\ell(x))[-\psi'(v_\ell(x))]f_t(x)
 \mathcal B_{i,j}(x,Y_\ell(x))\,\frac{\dd x}{r_\ell}\dd x_c\dd t,\\
 B_*&=\sup_{j\ge-1}\sum_i e_i B_{i,j}.
 \end{aligned}
\]
Here $\xi$ ranges over the regular values of $q$.
The factor $|\nu_2|\le2$ is absorbed in the constant.
The contributions of bad intervals and short components are estimated separately in
Appendix~\ref{app:angular}.

\begin{lemma}\label{lem:angular}
The principal part of the signed normal integral, including the
correction from the polygons to the level curves, is bounded by
\begin{equation}\label{eq:angular}
 C B_*+
 C\bigl[e_*^{-1}+U e_*^{1-2\theta}+p^{-1}+\sqrt{N}+k[\log N]^4\bigr]\A .
\end{equation}
\end{lemma}
The estimate uses the same level curve at two arclength scales. At the fine
length $pr$, crossings with angle $|n_\gamma\cdot t_F|\lesssim e_i$
are counted by $B_*$. At a larger angle $d$, compare the tangent
of the fine chord $F$ with that of its enclosing interval at scale $dr$.
If the tangents agree to within $d/4$, the nearest-point estimate
or the chord error bounds the crossing. Otherwise \eqref{eq:rung} bounds the change
of tangent. Each triangle at refinement generation $j$ has an additional factor
$2^{-j}$ from its area.
Appendix~\ref{app:angular} sums these contributions, including bad
arcs and short components.

\begin{lemma}[Directional coercivity from a spanning level arc]\label{sec:crossing-use}
In orthonormal coordinates $(s,v)$ suppose a regular level arc of a smooth
scalar $q$ joins $s=-4T$ to $s=4T$ inside $|v|\le h$. Write $T_q$
for the oriented unit tangent and take a unit vector $t$ with
$|t_v|\ge c h/T$. For each fixed $C_0$ there are constants
$c,C_{\rm out},C$ depending only on $C_0$ such that
\begin{equation}\label{eq:strand}
|t_v|^2\int_{|s|\le T,\ |v|\le C_0h}|\nabla q|
 \le C\int_{|s|\le 3T,\ |v|\le C_{\rm out}h}
                   |\nabla q|\,|T_q-t|^2.
\end{equation}
Write $O,O^+$ for the two rectangles in \eqref{eq:strand}. In the
block coordinates of Section~\ref{sec:fat} let $F=Du_{\mathfrak b}$,
$q=(u_{\mathfrak b})_1$ and $(B,q')=P*(F,q)$ with $P=P_{s_{\rm fine}}$.
Take $(s,v)$ in the axes corresponding to a value $|\lambda|\le Ca$ satisfying
the crossing condition at the preceding width,
with $T$ a fixed small fraction of its half-span and
$h\simeq DM_{\rm slab}b_{\rm prev}pr$. If the spanning level is a level of
$q$, then
\begin{equation}\label{eq:strand-smoothed}
 |t_v|^2\int_O |\nabla q'|
 \le C\int_{O^+}|\nabla q'|\,|T_{q'}-t|^2
   + C|t_v|^2\int_{O^{++}}\!\bigl[D_{\mathrm{heat}}(F)+a^2|F|_F\bigr].
\end{equation}
Here $O^{++}$ is a fixed enlargement containing the translates of
$O^+$ by $\supp P$. If the spanning level belongs to $q'$ itself,
\eqref{eq:strand} applies directly with $q'$ in place of $q$.
\end{lemma}

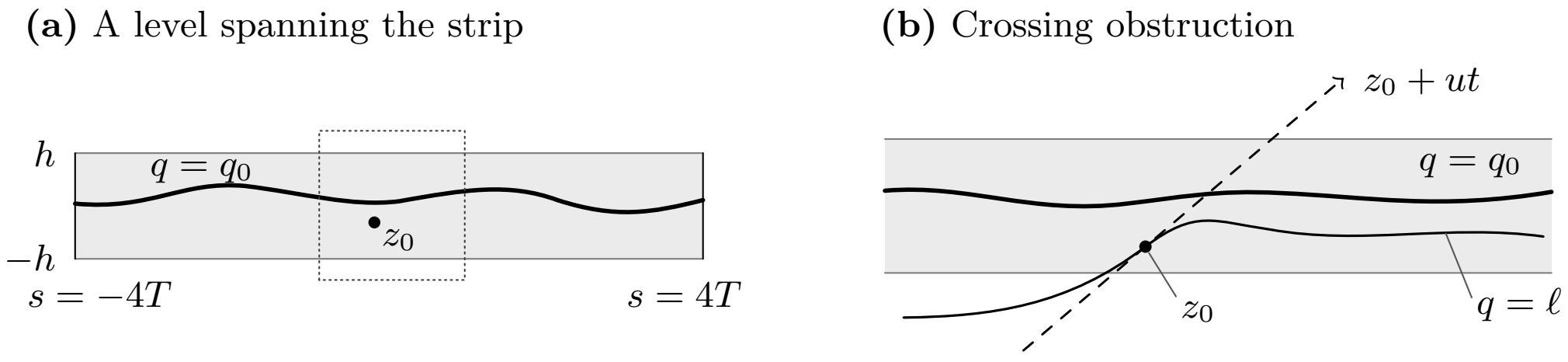
\begin{figure}[!htb]
\centering
\begin{tikzpicture}[x=1cm,y=1cm,font=\footnotesize,line cap=round,
                    line join=round,marked/.style={line width=1.05pt},
                    other/.style={line width=.6pt},
                    stripedge/.style={black!50,thin}]
\begin{scope}
  \node[anchor=west] at (-.57,1.52) {\textbf{(a)} A level spanning the strip};
  \fill[black!8] (0,-.45) rectangle (5.35,.45);
  \draw[stripedge] (0,.45) -- (5.35,.45);
  \draw[stripedge] (0,-.45) -- (5.35,-.45);
  \draw[thin] (0,-.45) -- (0,.45) (5.35,-.45) -- (5.35,.45);
  \draw[marked] (0,.02) .. controls (.65,-.04) and (.91,.22) .. (1.45,.17)
      .. controls (1.95,.11) and (2.35,-.01) .. (2.76,.04)
      .. controls (3.32,.14) and (3.70,.20) .. (4.11,.05)
      .. controls (4.61,-.11) and (4.91,-.06) .. (5.35,.05);
  \node[anchor=east] at (-.03,.45) {$h$};
  \node[anchor=east] at (-.03,-.45) {$-h$};
  \node[anchor=north] at (.21,-.51) {$s=-4T$};
  \node[anchor=north] at (5.19,-.51) {$s=4T$};
  \draw[densely dotted,black!75] (2.08,-.63) rectangle (3.32,.64);
  \fill (2.55,-.14) circle (1.45pt);
  \node[anchor=north west,inner sep=1.3pt] at (2.56,-.15) {$z_0$};
  \node[anchor=south,inner sep=.5pt] at (1.08,.17) {$q=q_0$};
\end{scope}
\begin{scope}[xshift=6.9cm]
  \node[anchor=west] at (-.18,1.52) {\textbf{(b)} Crossing obstruction};
  \fill[black!8] (0,-.57) rectangle (5.68,.57);
  \draw[stripedge] (0,.57) -- (5.68,.57) (0,-.57) -- (5.68,-.57);
  \draw[marked] (0,.13) .. controls (.72,.19) and (1.25,-.08) .. (2.06,.02)
      .. controls (2.5,.07) and (2.82,.14) .. (3.37,.11)
      .. controls (4.1,.08) and (4.73,-.04) .. (5.68,.12);
  \node[anchor=south] at (4.99,.11) {$q=q_0$};
  \draw[->,dashed,line width=.55pt] (1.18,-1.23) -- (3.91,1.09);
  \node[anchor=west] at (3.94,1.06) {$z_0+u t$};
  \draw[other] (.16,-.95) .. controls (.92,-.94) and (1.56,-.85) ..
      (2.22,-.346)
      .. controls (2.65,-.022) and (2.80,-.13) .. (3.28,-.20)
      .. controls (4.06,-.34) and (4.81,-.15) .. (5.61,-.26);
  \fill (2.22,-.346) circle (1.5pt);
  \draw[thin,black!65] (2.25,-.40) -- (2.48,-.77);
  \node[anchor=north west,inner sep=1pt] at (2.48,-.77) {$z_0$};
  \draw[thin,black!65] (4.78,-.235) -- (5.00,-.78);
  \node[anchor=west,inner sep=1pt] at (5.00,-.84) {$q=\ell$};
\end{scope}
\end{tikzpicture}
\caption{A regular arc of $\{q=q_0\}$ joins the two sides of the strip.
The dashed line is the reference through $z_0$ in direction $t$.
A level curve with $\ell\ne q_0$ cannot follow it across the spanning arc.}
\label{fig:spanning-level}
\end{figure}

To see the geometry of \eqref{eq:strand}, start a different regular
level at $z_0\in O$ and follow it in both directions for arclength
$H\simeq h/|t_v|$. Small mean-square deviation of its tangent from
$t$ would keep it within $h/2$ of the line $z_0+ut$ on $|u|\le H$.
Its two ends would then lie on opposite sides of the strip, forcing
a crossing of the given level (Figure~\ref{fig:spanning-level}).
On each arclength circle $\Gamma$, translation invariance gives
\[
 \int_E\frac1{2H}\int_{-H}^H g(s+u)\dd u\dd s\le\int_\Gamma g(s)\dd s
 \qquad (E\subset\Gamma,\;g\ge0).
\]
This permits integration over all starting points, also on short
circles. For the smoothed scalar the tangential and normal radii
of $P$ are at most $C(\beta/b_{\max})s_{\rm fine}$ and $C\beta s_{\rm fine}$.
They are $o(T),o(h)$ because $\beta\ll b_{\rm f}\le b_{\rm prev}$.
Appendix~\ref{app:crossing} proves both estimates. For the consistent
tangent to a row of $Q_0$ of norm at least $c|Q_0|_F>0$,
\eqref{eq:row-control} bounds $|\nabla q'|\,|T_{q'}-t|^2$ by
$C(m_B-(Q_0/m_{Q_0}):B)$.

\paragraph{Directional estimates in the two remaining classes.}
First restrict to a sufficiently small fixed Frobenius cone for
$Q_0/m_{Q_0}$ about the normalized reference shear in the block coordinates. Outside it,
$b_{\max}^2m_{Q_0}\le Cb_{\max}^2D_{\rm heat}(Q_0)$.
In the small- and large-angle cases the quadratic error terms are bounded
by $C b_{\max}^2m_B$. At each width, applying the convolution relating
$B$ and $Q_0$ contributes only the Frobenius Jensen gap and this error.
On the cone set
\[
 n_*=\frac{Q_0^Te_1}{|Q_0^Te_1|},\qquad t_*=-Jn_*.
\]
The vector $n_*$ is the near-vertical first-row normal and $t_*$ is its
consistently oriented tangent. The first-row norm is at least $c m_{Q_0}$.
With $y_0=\lambda_{\min}(s S_{Q_0})$,
\[
  \angle(u_*,n_*)\le C(a+\alpha)|y_0|/m_{Q_0},\qquad
  y_0^2/m_{Q_0}\le C[D_{\rm heat}(Q_0)+N^{-1/10}m_{Q_0}].
\]
Indeed $sJQ_0e_2=y_0e_2+d_{Q_0}u_*(u_*\cdot e_2)$ is, up to sign,
the first row of $Q_0$. Projection onto $u_*^\perp$ leaves only the
first term, and $|P_{u_*^\perp}e_2|\le C(a+\alpha)$ since
$|\gamma|\le Ca$. For the second bound, the smaller of the absolute values of the two eigenvalues of the reference shear is at most $N^{-1/20}m_{Q_0}$, and the
perturbation in operator norm is at most
$|Q_0-m_{Q_0}H|_F=\sqrt{2m_{Q_0}D_{\rm heat}(Q_0)}$.
Shrinking the fixed cone makes $|y_0|/m_{Q_0}$ as small as required.

In the small-angle class take $\lambda=\lambda_b(\gamma)$, and in the
large-angle class take $\lambda=\lambda_{b_{\rm prev}}(\gamma)$.
If $b>b_{\rm f}$ and $\alpha<c_{\rm sm}b/S$, the smallness of
$c_{\rm sm}$ and $c_g$ ensures that either $|t_*\cdot n_\lambda|$ is
below a small fixed multiple of $b/S$, or
\[
 b^2m_{Q_0}\le C a^2[D_{\rm heat}(Q_0)+N^{-1/10}m_{Q_0}] .
\]
For a large angle $\alpha>C_4 b$ the value $\lambda$ at the preceding width satisfies
$|t_*\cdot n_\lambda|\simeq\alpha\gg b_{\rm prev}/S$, or the same
bound holds with $\alpha^2m_{Q_0}$ on the left. At $b=b_{\rm f}$
this follows from $|\gamma-\lambda|\lesssim b_{\rm f}$ and
$b_{\rm prev}/S\le b_{\rm f}$. In each case use the preceding
estimate relating the first row to the eigenspace, absorbing the term $\alpha |y_0|/m_{Q_0}$. Choose $C_4$ large for this inequality at the preceding width.
On the alternative involving $Q_0$, the common positive averaging operator transfers
$m_B$ to $m_{Q_0}$ and its Frobenius linearization error. The remaining sum over radii is bounded by $C\A$ per width since
$a^2[\log N+N^{9/10}]=o(1)$ and $b_{\max}^2\log N=o(1)$.

For a small angle at a stopping width $b>b_{\rm f}$, no regular level arc of
$q'$ crosses the specified rectangle at $y$. Fix $r,w_{\rm ref},b$ and the reference
tangent $t_*$. Parametrize a regular level curve of $q'$ by arclength $z(s)$ starting
at an eligible point $z(0)=z$. Take $L$ to be a sufficiently large
fixed multiple of $M_{\rm slab}Spr$ and let $O$ be a fixed enlargement of the reference box about $w_{\rm ref}$. Then
\[
 (b/S)^2\le \frac{C}{2L}\int_{-L}^L
       |T_{q'}(z(s))-t_*|^2\ind_O(z(s))\dd s .
\]
Indeed, if the right-hand integral average were a sufficiently small
multiple of $(b/S)^2$, Cauchy--Schwarz would keep $z(s)$ within a
small multiple of $M_{\rm slab}bpr$ of $z+s t_*$ up to its first exit from $O$.
The reference line has slope $O(b/S)$ relative to the tested axis.
The starting offsets are $O(pr)$ tangentially and $O(bpr)$ normally.
Thus the path stays inside $O$ and crosses the two sides of the prescribed rectangular strip within its normal tolerance, contradicting the stop.

At fixed $r,w_{\rm ref},b$, take the union of eligible starting points over
directions before applying the arclength bound following \eqref{eq:strand}
with this common $L$ and $g=|T_{q'}-t_*|^2\ind_O$. Coarea and the two
row inequalities in \eqref{eq:row-control} then control the
$b^2m_B$ term by the Frobenius linearization error relative to $Q_0$, since $S$
is fixed. The
factor $\Lambda d_{b,j}$ of \eqref{eq:width-fraction} is constant
at this width and step. At the smallest width the corresponding
error in \eqref{eq:floor-cone} has bounded radius sum because
$N\beta^2=O(1)$.

In the large-angle class fix one preceding trial width at which the crossing
condition holds. In the shortened slab the corresponding level arc has half-span
comparable to $M_{\rm slab}Spr$ in
a strip of half-height at most $CDM_{\rm slab} b_{\rm prev}pr$. In
\eqref{eq:strand}--\eqref{eq:strand-smoothed} take $T$ to be a small
fixed fraction of that half-span and $h=CDM_{\rm slab} b_{\rm prev}pr$. Their
ratio is $O(D b_{\rm prev}/S)$, independently of $M_{\rm slab}$. Hence
$|t_*\cdot n_\lambda|\simeq\alpha>C_4 b$ supplies the required lower
bound on the transverse component, since $b_{\rm prev}/S\le b$ and
$C_4$ was chosen after $D$.
For a spanning level arc of $q'$ apply \eqref{eq:strand}. For one of $q$, apply
\eqref{eq:strand-smoothed}. The rectangles supplying these arcs can have
different centers $y$, so we estimate their overlap.

\begin{lemma}[A directional estimate on occupied tiles]\label{lem:tile-charge}
Fix the time, block center and axes, radius, reference point, an averaging step
with $1\le j\le J_*$, and the preceding trial width in the large-angle case
$\alpha\simeq |t_*\cdot n_\lambda|$. With the reference point fixed, restrict the measure to this preceding width and its selected value $\lambda$. Denote its $(\gamma,z)$ marginal by $\nu_\lambda$. Set $\bar d=d_{b,j}$ for $b>b_{\rm f}$
and $\bar d=1$ for $b=b_{\rm f}$. If $d_{\rm ref}(B)=|B|_F-(Q_0/m_{Q_0}):B$, then
\begin{equation*}\tag{T}\label{eq:tile-coercivity}
 \sum_\lambda\int\alpha^2 m_B\dd\nu_\lambda
 \le \frac{C\Lambda\bar d}{V}
 \int_{\mathcal Q^+}\!\bigl[d_{\rm ref}(B)
    +b_{\max}^2(D_{\rm heat}(F)+a^2|F|_F)\bigr]\dd z .
\end{equation*}
Here $\mathcal Q^+$ is the fixed enlargement about $w_{\rm ref}$
on which the convolution kernel relating $B$ and $Q_0$ has the stated lower bound. The statement is for almost every reference point, with respect to Lebesgue measure $\dd w_{\rm ref}$.
\end{lemma}
\begin{proof}
In particular $q,q',Q_0,t_*$ are fixed. Write
$L=M_{\rm slab}Spr$ and $H=DM_{\rm slab}b_{\rm prev}pr$ for the half-length and
half-height of the prescribed rectangular strip. For each $\lambda$ at the preceding width, tile
the plane in its axes with rectangles of sides $L/K_{\rm tile},H/K_{\rm tile}$.
Here $K_{\rm tile}$ is a sufficiently large fixed integer. Call a tile $R$ occupied
if $\nu_\lambda$ gives it positive mass in the spatial variable. Choose a contributing
point in $R$. Its associated center $y$ is within
$Cpr,Cb_{\rm prev}pr$ in those axes. Its spanning arc therefore crosses
the slab of half-length $L/2$ about the tile center in a strip of
half-height $2H$: restrict the arc between its last passage through
the left face and its next passage through the right face. Apply the
estimate for a spanning level arc about this center with $T=L/16$ and strip half-height
$2H$. The inner rectangle covers $R$. Write $R^+$ for an outer rectangle
including the convolution translates in \eqref{eq:strand-smoothed};
its half-length is at most $L/4$ and its half-height at most $CH$.
Here $K_{\rm tile},M_{\rm slab}$ are fixed large enough for these margins, and
$\supp P$ has radii $o(L),o(H)$ in these axes.

Figure~\ref{fig:occupied-tiles} shows why enlarging a tile leaves room
for one common slab. With $\mathcal T_\lambda$ the occupied tiles, we claim
\[
 \sup_\xi\sum_\lambda\sum_{R\in\mathcal T_\lambda}
                  \ind_{R^+}(\xi)\le C .
\]
For fixed $\lambda$ this is the grid overlap. For fixed $\xi\in R^+$,
use the common slab $|(z-\xi)\cdot e_1|<L/4$ in the block axes. The chosen arc spans this slab: its original faces are at $\pm L$,
its center is within $L/3,CH$ of $\xi$ in its own axes,
$|\lambda|=o(1)$ and $H/L=o(1)$. The crossing stays within $CH$
of the line through $\xi$ of slope $-\lambda$. At the two faces,
the height intervals of two such crossings are disjoint and in reverse
order if $|\lambda-\lambda'|>CH/L$ with a sufficiently large constant.
By the alternating-endpoint argument of Section~\ref{sec:fat},
the restricted arcs must meet. For one scalar they would then belong
to the same component of its regular level in the open slab and have
the same endpoints, contradicting the disjoint end intervals.
For either scalar this proves
\[
 \substack{\xi\in R^+\cap(R')^+\\\text{both arcs belong to levels of the same scalar}}
 \quad\Longrightarrow\quad
 |\lambda-\lambda'|\le C H/L=C D b_{\rm prev}/S .
\]
The grid spacing is $c_g b_{\rm prev}/S$. Hence only $O(1)$ slopes
per scalar can contribute at $\xi$. The fixed-slope grid overlap gives
the claim after summing the two scalar families.
Only the shortened, widened crossing is used at another center.
The tile estimate holds for every choice of its spanning arc at the fixed
parameters; its integrated upper bound below no longer depends on that choice.

\begin{figure}[!htb]
\centering
\begin{tikzpicture}[x=1cm,y=1cm,font=\footnotesize,>=stealth,line join=round,line cap=round]
 \begin{scope}
  \node[anchor=west] at (.03,3.86) {\textbf{(a)}\enspace A tile inside the span of the crossing arc};
  \draw[thin,dashed,black!65] (.35,1.05) rectangle (6.35,2.95);
  \filldraw[fill=black!6,draw=black!69] (2.91,1.56) rectangle (4.27,2.46);
  \filldraw[fill=black!22,draw=black] (3.43,1.91) rectangle (3.75,2.10);
  \draw[densely dotted] (3.27,.99)--(3.27,3.23) (4.77,.99)--(4.77,3.23);
  \draw[line width=.84pt] (.35,2.53) .. controls (1.13,2.82) and (1.81,2.18) .. (2.58,2.43)
   .. controls (3.70,2.79) and (4.67,2.56) .. (5.14,2.42)
   .. controls (5.62,2.26) and (5.92,2.38) .. (6.35,2.20);
  \fill (4.02,2.16) circle (1.30pt) node[below right,inner sep=2pt] {$\xi$};
  \draw[thin] (3.53,1.92)--(3.14,1.45) node[below] {$R$};
  \draw[thin] (4.26,1.59)--(4.60,1.45) node[below] {$R^+$};
  \draw[<->,thin] (3.27,3.20)--(4.77,3.20) node[midway,above] {$L/2$};
  \draw[<->,thin] (.35,.75)--(6.35,.75) node[midway,below] {original span $2L$};
 \end{scope}
 \begin{scope}[shift={(7.4,0)}]
  \node[anchor=west] at (.02,3.86) {\textbf{(b)}\enspace Two candidate slope strips};
  \filldraw[fill=black!9,draw=black!55,thin] (.62,1.01)--(5.83,2.86)--(5.83,3.24)--(.62,1.39)--cycle;
  \filldraw[fill=black!4,draw=black!70,densely dashed,thin] (.62,2.86)--(5.83,1.01)--(5.83,1.39)--(.62,3.24)--cycle;
  \draw[thin] (.62,1.20)--(5.83,3.05);
  \draw[densely dashed,thin] (.62,3.05)--(5.83,1.20);
  \draw[black!65] (.62,.83)--(.62,3.40) (5.83,.83)--(5.83,3.40);
  \foreach \x in {.62,5.83}
    \draw[line width=1.35pt] (\x,1.01)--(\x,1.39) (\x,2.86)--(\x,3.24);
  \fill (3.225,2.125) circle (1.40pt) node[above,inner sep=3pt] {$\xi$};
  \node[right,inner sep=2pt] at (5.86,3.05) {$-\lambda$};
  \node[right,inner sep=2pt] at (5.86,1.20) {$-\lambda'$};
  \draw[<->,thin] (.62,.75)--(5.83,.75) node[midway,below] {common slab, width $L/2$};
 \end{scope}
\end{tikzpicture}
\caption{Occupied tiles at fixed preceding trial width and reference point.
In (a) the solid level arc crosses the original rectangular strip. Taking $\lambda=0$
for the drawing, the dotted lines are the faces of the common slab about
$\xi\in R^+$. In (b) the lines are candidate strip axes. When
$|\lambda-\lambda'|>CH/L$, the two admissible height intervals at the left
face occur in reverse order at the right face. Two regular-level arcs
of the same scalar cannot realize these crossings. The normal scale
is enlarged in both panels.}
\label{fig:occupied-tiles}
\end{figure}
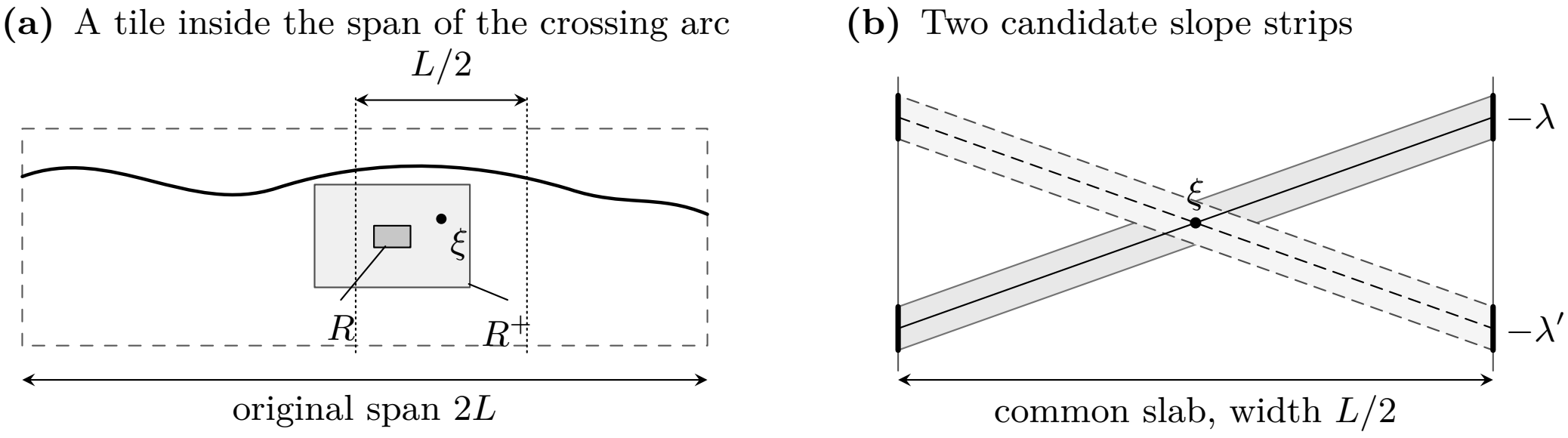

By \eqref{eq:row-control},
\[
 m_B\lesssim |\nabla q'|+d_{\rm ref}(B),\qquad
 |\nabla q'|\,|T_{q'}-t_*|^2\lesssim d_{\rm ref}(B).
\]
The spatial marginal of $\nu_\lambda$ is bounded by
$(C\Lambda\bar d/V)\dd z$ on occupied tiles. This follows from
\eqref{eq:width-fraction} for $b>b_{\rm f}$ and Lemma~\ref{lem:floor-parent}
at $b=b_{\rm f}$. On each tile replace $\alpha^2$ by
$C|t_*\cdot n_\lambda|^2$ and apply Lemma~\ref{sec:crossing-use} to the
level arc chosen for that tile. For a level arc of $q$ the coefficient of the
error term is $O(b_{\max}^2)$. Sum the resulting integrals over $R^+$
using the overlap bound to obtain \eqref{eq:tile-coercivity}.
\end{proof}
The convolution kernel is bounded below by $c/V$ on $\mathcal Q^+$. After integration in $w_{\rm ref}$ and
localization, a Frobenius Jensen gap bounds the first term.
The second has bounded radius sum per width, since
$b_{\max}^2[\log N+a^2N]=o(1)$.
At $b=b_{\rm f}$ there are at most two preceding trial widths. The weights associated with the steps and widths are summed in Section~\ref{sec:planar-completion}.

\paragraph{The finer averaging steps.}
For $j>J_*$ use \eqref{eq:scalar-average-step} on each fixed averaging ellipse, including aspect $\beta$ in the axes $(t_\gamma,n_\gamma)$.
At $b_{\rm f}$ the measure at $Y_0$ has density at most $C\Lambda$. Indeed, integrate $CH_r^{-2}\ind_{B_{CH_r}(y)}(Y_0)$ against
$\mu\le\Lambda\dd y$. The original localization is dominated by
the enlarged block cutoff. Thus both choices of starting point have
the same density bound for this estimate.

Subtract $s_H c_{\rm phys}$ from the projected-gradient norms at both scales.
In block coordinates the fine terms are bounded by a constant times
\[
 (|c_{\rm phys}|-s_H c_{\rm phys})
      +b_{\max}|f|+b_{\max}^2m .
\]
This is the gradient comparison of Section~\ref{sec:fat} with
$\delta\le Cb_{\max}$.
The first term is bounded by \eqref{eq:polar}, and $f^2\le2mD_0$.
At a fixed ratio $h/r$ and for each discrete family, summing the convolution identities across scales within each block leaves a bounded number of terms at the finest scales.
Counting them once per block in Lemma~\ref{lem:heat-budget} and
using Cauchy--Schwarz bounds their total by
\[
 C\left[1+b_{\max}\sqrt{1+N/\log N}
          +b_{\max}^2(1+N/\log N)\right]\A .
\]
Moving the even convolution kernels to the cutoff has the bounded Taylor error
in \eqref{eq:compact-block}. The number of widths, centers and
directions under consideration is bounded by a fixed power of $\log N$. The bounds on these contributions also grow at most as a fixed power of $\log N$. Multiplication by $2^{-j}p$, summation over
$j>J_*$ and the choice of $C_*$ give at most $C\Lambda p\A$,
including the density of the second marginal.

\subsection{The enclosing interval and the nearest point in the common support}\label{sec:stop-parent}

Fix an interval $I$ on a level curve. An intersection with the original column
restricts the position of the point $x$ relative to the chord of $I$.
To estimate $B_*$ in Lemma~\ref{lem:angular}, we first integrate over the admissible
points $x$ and then sum over the angular classes.

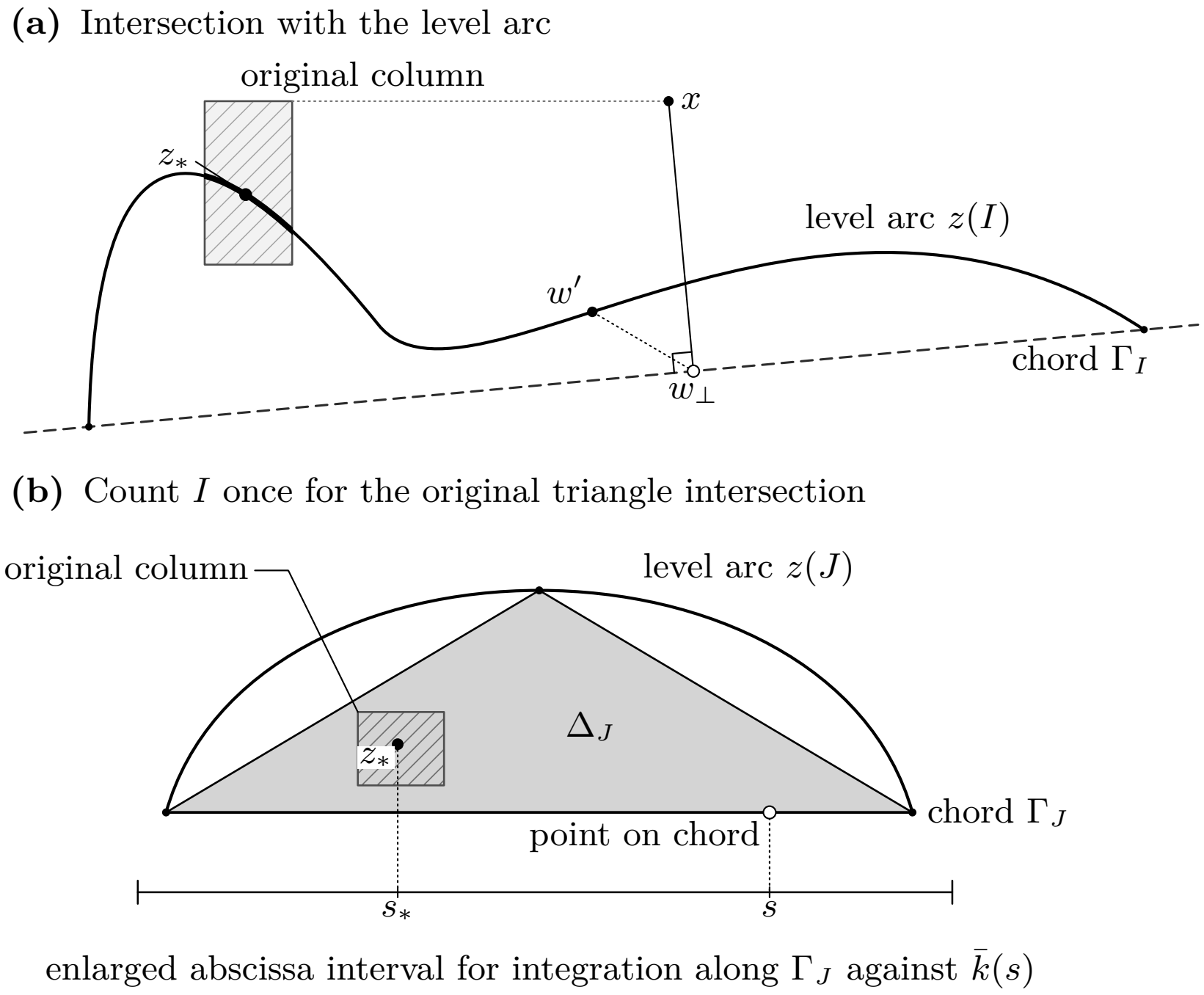
\begin{figure}[H]
\centering
\begin{tikzpicture}[x=1.16cm,y=1.16cm,font=\footnotesize,line cap=round,line join=round]
  \begin{scope}
    \node[anchor=west,inner sep=0pt] at (.03,3.84)
      {\textbf{(a)}\enspace Intersection with the level arc};
    \begin{scope}
      \clip (1.55,1.98) rectangle (2.23,3.25);
      \fill[black!5] (1.55,1.98) rectangle (2.23,3.25);
      \foreach \a in {.1,.24,...,2.35}
        \draw[black!36,line width=.27pt] (\a,1.98)--++(1.38,1.38);
    \end{scope}
    \draw[black!69,line width=.5pt] (1.55,1.98) rectangle (2.23,3.25);
    \draw[black!55,densely dotted] (2.23,3.25)--(5.155229,3.25);
    \node[above,inner sep=2pt] at (2.78,3.25) {original column};
    \def\parentarc{(.65,.72) .. controls (.7,3.1301) and (1.5,3.2456) .. (2.9,1.5131)
                         .. controls (3.6,.64685) and (6.3,3.1686) .. (8.85,1.4746)}
    \draw[black!83,densely dashed,line width=.58pt]
        (.15,.6740)--(9.27,1.51325);
    \draw[line width=.78pt] \parentarc;
    \begin{scope}
      \clip (1.55,1.98) rectangle (2.23,3.25);
      \draw[line width=1.5pt] \parentarc;
    \end{scope}
    \fill (.65,.72) circle (.95pt);
    \fill (8.85,1.4746) circle (.95pt);
    \node[below,inner sep=2pt] at (8.36,1.42) {chord $\Gamma_I$};
    \node[above,inner sep=2pt] at (7.02,2.13) {level arc $z(I)$};
    \coordinate (hitA) at (1.868413,2.523947);
    \coordinate (trueA) at (4.562400,1.613200);
    \coordinate (footA) at (5.348264,1.152355);
    \coordinate (obsA) at (5.155229,3.25);
    \draw[thin] (obsA)--(footA);
    \draw[thin,densely dotted] (footA)--(trueA);
    \draw[line width=.42pt] (5.198895,1.138609)--(5.185149,1.287978)--(5.334518,1.301724);
    \fill (obsA) circle (1.30pt) node[right,inner sep=3pt] {$x$};
    \fill[white] (footA) circle (1.55pt);
    \draw (footA) circle (1.50pt) node[below,inner sep=3pt] {$w_\perp$};
    \fill (trueA) circle (1.35pt) node[above left,inner sep=2pt] {$w'$};
    \fill (hitA) circle (1.65pt);
    \node[anchor=east,inner sep=1pt] at (1.48,2.80) {$z_*$};
    \draw[thin] (1.48,2.78)--(1.813,2.567);
  \end{scope}
  \begin{scope}[yshift=-3.80cm]
    \node[anchor=west,inner sep=0pt] at (.03,3.48)
      {\textbf{(b)}\enspace Count $I$ once for the original triangle intersection};
    \coordinate (jl) at (1.25,1);
    \coordinate (jm) at (4.15,2.725);
    \coordinate (jr) at (7.05,1);
    \fill[black!17] (jl)--(jm)--(jr)--cycle;
    \begin{scope}
      \clip (2.74,1.21) rectangle (3.41,1.78);
      \foreach \a in {2.05,2.17,...,3.5}
        \draw[black!56,line width=.32pt] (\a,1.21)--++(.69,.69);
    \end{scope}
    \draw[black!69,line width=.5pt] (2.74,1.21) rectangle (3.41,1.78);
    \draw[line width=.50pt] (jl)--(jm)--(jr);
    \draw[line width=.78pt] (jl) .. controls (1.9,3.3) and (6.4,3.3) .. (jr);
    \draw[line width=.7pt] (jl)--(jr);
    \foreach \pt in {jl,jm,jr} \fill (\pt) circle (1.03pt);
    \node[above right,inner sep=3pt] at (4.86,2.66) {level arc $z(J)$};
    \node[inner sep=0pt] at (4.55,1.67) {$\Delta_J$};
    \node[anchor=west,inner sep=2pt] at (7.10,1.00) {chord $\Gamma_J$};
    \coordinate (hitB) at (3.05,1.53);
    \coordinate (nominalB) at (5.94,1);
    \draw[thin,densely dotted] (hitB)--(3.05,.38);
    \draw[thin,densely dotted] (nominalB)--(5.94,.38);
    \fill (hitB) circle (1.50pt);
    \node[below left,fill=white,inner sep=.4pt] at (3.03,1.52) {$z_*$};
    \fill[white] (nominalB) circle (1.65pt);
    \draw (nominalB) circle (1.6pt);
    \node[below left,inner sep=2.1pt] at (nominalB) {point on chord};
    \draw[line width=.48pt] (1.03,.38)--(7.36,.38);
    \foreach \q in {1.03,7.36} \draw[line width=.48pt] (\q,.29)--(\q,.47);
    \foreach \q in {3.05,5.94} \draw[thin] (\q,.34)--(\q,.42);
    \node[below,inner sep=1.5pt] at (3.05,.36) {$s_*$};
    \node[below,inner sep=1.5pt] at (5.94,.36) {$s$};
    \node[anchor=north,inner sep=1pt] at (4.16,-.02)
       {enlarged abscissa interval for integration along $\Gamma_J$ against $\bar k(s)$};
    \draw[thin] (2.74,1.78)--(2.20,2.88)--(1.94,2.88);
    \node[anchor=east,inner sep=1pt] at (1.93,2.88) {original column};
  \end{scope}
  \pgfresetboundingbox
  \path[use as bounding box] (-.45,-3.70) rectangle (9.60,4.16);
\end{tikzpicture}
\caption{The hatched rectangle is the original column. In (a), $z_*$ is a
point of intersection with the level arc. The orthogonal projection
$w_\perp=\Gamma_I(s')$ of $x$ onto the line containing the chord and the point
$w'=z(s')$ of the level curve have the same arclength parameter $s'$.
In (b) the triangle $\Delta_J$, with $J\subset I$, meets the original column at
abscissa $s_*$. For the fixed point $x$, column and generation, the indicator
of $I$ equals one even if several intersections occur.
The subsequent integral against $\bar k(s)$ can evaluate the chord at a different abscissa $s$.}
\label{fig:parent-contact}
\end{figure}

\paragraph{Intersection with the column and orthogonal projection onto the chord line.}
In a good enclosing interval $I$ of length $H\simeq hr$ let
$t_I=U_I/|U_I|$ and $d=|n_\gamma\cdot t_I|$. Suppose $p+e_i+d\le Ch$.
At each fixed point $x$, abscissa and direction, retain one eligible
forward crossing in this interval if any exists. At each abscissa the number of backward crossings bounds the contribution of the remaining crossings up to a constant, with their original bounded coefficients. A good polygon edge has
positive abscissa Jacobian bounded below by a fixed constant.
A triangle is eligible only when it intersects the original segment
under test. Figure~\ref{fig:parent-contact} shows how an intersection with the original column selects the enclosing interval. For a refinement triangle, the subsequent integral runs along its
chord and can use a different abscissa.

The endpoints of every chord on a dyadic subinterval and the three vertices of every
refinement triangle lie on $z(I)$. The closed $E_I$-neighborhood
of the chord of $I$ is convex, hence contains all these objects,
including triangle interiors. Write $z_*$ for an intersection with the original column.
Since $|x-z_*|\le Cr$ and $|(x-z_*)\cdot t_\gamma|\le C(p+e_i)r$,
\[
 |(x-z_*)\cdot t_I|\le C(p+e_i+d)r\le C H .
\]
Thus the orthogonal projection $w_\perp=\Gamma_I(s')$ of $x$ onto the line containing the chord
has $s'\in I^*$. Put $w'=z(s')$. Both points depend only on $x,I$;
$|w'-w_\perp|=e_I(s')$ and $\dist(w',P)\le |w'-x|+|x-y|\le Cr$.

Let $s_x,s_y$ be signed perpendicular distances from that line.
For $g=g(w',w)<1$, test the weighted minimum at $y_*(w)$.
The identity $|x-w_\perp|=|s_x|$ gives
\[
 |x-y|^2\le |x-y_*(w)|^2+r^2 b_\ell(y_*(w))
     \le s_x^2+C r^2[g+e_I(s')/r] .
\]
Here $r=r_\ell$, $|s_x|+e_I(s')\le Cr$, and the distance from $w'$ to
$y_*(w)$ is at most $\dist(w',w)+d_P(w)$. Subtract
$(s_x-s_y)^2$. If $s_xs_y\le0$, the difference
$s_x^2-(s_x-s_y)^2$ is nonpositive. Otherwise the two endpoints of the
tested normal segment have signed distances
$s_y+O((dp+h_i)r)$ and $s_x+O(d(p+e_i)r)$.
Since their interval meets $[-E_I,E_I]$, either
\[
 |s_y|\le E_I+C(dp+h_i)r
 \qquad\text{or}\qquad |s_x|\le E_I+Cd(p+e_i)r .
\]
In the first case use $s_x^2-(s_x-s_y)^2\le2|s_xs_y|$;
in the second use $s_x^2$, with $E_I\le Cr$. This gives
\begin{equation}\label{eq:side}
 |\nu\cdot t_I|^2
 \le C\left[g+(E_I+e_I(s'))/r+dp+h_i+d^2(p+e_i)^2\right].
\end{equation}
For $g=1$ it follows from $|\nu|\le2$.

Fix a level and a good $I$. For the projection, restrict the selected
columns to $p+e_i+|n_\gamma\cdot t_I|\le C H/r$ and denote their
original-intersection indicator by $\chi^{\rm proj}_{I,j}$. Apply the same
restriction on each intermediate enclosing interval. An intersection implies that
the projection parameter $s'$ lies in $I^*$, that $|s_x|\le Cr$, and that
$\dist(z(s'),P)\le Cr$. Let $\Omega_I$ be the set of points $x$ satisfying these
three conditions. The point $z(s')$ can differ from the point of intersection
and from the point on a finer chord.
At fixed $x$, the intersection indicator, $\sum_\gamma\lambda_\gamma=1$
and the slice bound give
\[
 \sum_\gamma\lambda_\gamma(x,y)\int\dd L_y^\gamma
        \int\chi^{\rm proj}_{I,j}\dd H_K\le C\ind_{\Omega_I}(x).
\]
Repeated intersections for the same enclosing interval leave this indicator equal to one.
The number of backward crossings was estimated separately in
Lemma~\ref{app:crossing-count}.
Let $\varphi$ be any nonnegative Borel function.
With $x=\Gamma_I(s')+s_x t_I^\perp$ one obtains
\begin{equation*}\tag{O}\label{eq:observer-projection}
 \dd x=|U_I|\dd s'\dd s_x,\qquad
 \int_{\Omega_I}\varphi(w'(x))\frac{\dd x}{r}
 \le |U_I|\int_{I^*}\varphi(z(s'))
            \int_{-Cr}^{Cr}\frac{\dd s_x}{r}\dd s'
 \le C\int_{I^*}\varphi(z(s'))\dd s'.
\end{equation*}
In this bound the test may include $\ind_{\{\dist(z(s'),P)\le Cr\}}$.
The first marginal has bounded density and the original cutoff obeys
$p_{\mathfrak b}(x-x_c)\le C k_{\mathfrak b}(w'-x_c)$ on these intersections, with the fixed
enlargement in Section~\ref{sec:heat}. At each fixed generation of the arclength subdivision,
$\sum_I\ind_{I^*}\le C$ in arclength, including across a period endpoint.
Thus at fixed $t,r,x_c$ the localized projected integral, summed over enclosing intervals and integrated over regular level values, is bounded by
\[
 C\int_{\T^2}\varphi(z) k_{\mathfrak b}(z-x_c)\,|\nabla q(z)|
       \ind_{\{\dist(z,P)\le Cr\}}\dd z
\]
by coarea. At $w'$ with $m_{\mathfrak b}(w')>0$, the heat average of $g$ is
\[
 \frac{1}{m_{\mathfrak b}(w')}\int_{\T^2}
 g(w',w)h_{\tau_{\mathfrak b}}(w'-w)|Du(t,w)|_F\dd w .
\]
The set $\{m_{\mathfrak b}=0\}$ has zero coarea mass. Since $|\nabla q|\le m_{\mathfrak b}$,
\eqref{eq:linear-reserve} bounds the resulting integral by
$C(1+U)\A$. For these same intersections $E_I+e_I(s')\le 2E_I^*$, so projection bounds their
squared relative error by $C\mathcal S_h[|I|(E_I^*/|I|)^2]\le C\A$
by \eqref{eq:sag}.
Both bounds hold after summing all radii at a fixed arclength-to-radius
ratio and after any restriction to the selected intersections.

Consider an intersection with the original column at a stopping width $b>b_{\rm f}$ for which $d\ge C_*e_i$ and $|\nu\cdot t_I|\gtrsim d$. Since $s'\in I^*$,
both chord errors are bounded by $E_I^*$. For a sufficiently small fixed
$c>0$, the implication to prove is
\[
 g+2E_I^*/r<c d^2
 \quad\Longrightarrow\quad
 \lambda_b(\gamma)\in\mathcal M_b(y).
\]
Under the hypothesis, the opposite-side alternative and the endpoint bound at $x$ in
the proof of \eqref{eq:side} are then impossible, since $p+e_i=o(1)$.
It follows that the endpoint bound at $y$ holds. Since $p/d$ is small and $h_i\le Cbp$,
\eqref{eq:side} forces $d^2\lesssim bp$ and places $y$ within
$E_I^*+C(dp+bp)r=O(bpr)$ of the affine line. Indeed $d^2\lesssim bp$
and $Sp\ll d$ give $d\lesssim b$. The point $z_*$ lies within $E_I$ of
the same line and within $Cpr$ of $y$ in the $t_\gamma$ coordinate.
Since $|t_I\cdot t_\gamma|$ is bounded below, these two projections
give $|z_*-y|\le Cpr$. Over the testing window of
half-length $M_{\rm slab}Spr$ the line deviates from direction $t_\lambda$ by
$O(M_{\rm slab}(d+W_b)Spr)=O(M_{\rm slab}bpr)$. Indeed $Sd/b\lesssim Sp/d=o(1)$
uniformly since $d\gtrsim e_i\ge e_*$, and $W_b Sp=bp$. On $I^*$ the level arc stays within $E_I^*=O(d^2r)$
of the affine continuation. The extension includes a fixed multiple of
$H$ on either side of the projection of the point $z_*$. Since $|U_I|>3/4$
and $M_{\rm slab}Spr=o(H)$, points on the extended level arc lie beyond both
end faces. Between its last left and next right passage it stays in
the testing strip, by the preceding normal-error bound. This also covers
an intersection at the endpoint of $I$ or inside a triangle on a dyadic subinterval.
Since the crossing condition fails at the selected width, its intersections with the original column therefore
satisfy $g+2E_I^*/r\gtrsim d^2$.

For a root interval $I$ in a class $i\ge1$ with small vertical chord component,
the same proof uses length $\simeq a_i r$, $d\simeq a_i$ and $|\nu\cdot t_I|\gtrsim a_i$.
For a fixed $C_g>0$, the error is absorbed directly when
$bp\le C_g e_i^2$, as in Section~\ref{sec:fat}. For each short component use its total
$\int(1-T_1)$, and for $i=0$ use the total arclength.
These estimates use the selected coefficient $\gamma$ and $|\gamma-\tau|\le Cb$.

\begin{lemma}[A weighted estimate for the root intervals]\label{lem:root-footprints}
The quantities $B_{i,j}$ defined in Section~\ref{sec:planar-angular} satisfy
\begin{equation}\label{eq:root-bound}
 \sup_{j\ge-1}\sum_{i=0}^J a_i^2B_{i,j}\le C\A\log N .
\end{equation}
\end{lemma}
\begin{proof}
Fix the relative generation $j$. At $i=0$, any eligible point $x$ lies in a block-coordinate rectangle of
sides $Ca_0r,Cr$ about the enclosing interval, since $|\gamma|+p+e_0\lesssim a_0$
and $|I|\simeq a_0r$. Its normalized area is $O(|I|)$.
The total arclength bound gives $B_{0,j}\le CN\A$ and
$a_0^2 N=O(\log N)$. For $i\ge1$ a root interval with
$|(t_I)_2|<c a_i$ has
$|n_\gamma\cdot t_I|\simeq a_i$ and $|\nu\cdot t_I|\gtrsim a_i$.
At $b=b_{\rm f}$, $h_i\lesssim h_0=o(a_0^2)$ and
$p/a_i=o(1)$, so the endpoint errors absorb directly. At every stop
for $b>b_{\rm f}$, the argument for a width at which the crossing condition fails applies with $d\simeq a_i$,
$H\simeq a_i r$ and $Sp/d=o(1)$. A narrow column with
$h_i\le C_g e_i^2$ also admits direct absorption when $e_i/a_i$
is chosen sufficiently small for this fixed $C_g$. In either case every intersection for such an interval satisfies, for each heat-kernel integration point $w$,
\[
 1\le \ind_{\{g(w',w)\ge c a_i^2\}}+
           C a_i^{-2}(E_I^*/H)^2 .
\]
Integrate the first term against the heat density at $w'$ defined above and apply
\eqref{eq:threshold-reserve}. For the second, \eqref{eq:observer-projection} gives at most
$C a_i^{-2}|I|(E_I^*/H)^2$ per enclosing interval before localization,
so \eqref{eq:sag} applies at the single ratio $H/r\simeq a_i$
selected by the dyadic subdivision. Their sum is bounded by
$C(a_i^{-2}+U a_i^{-2\theta})\A$ for each $i\ge1$, uniformly in $j$.
For these root intervals the weighted sum is bounded by
\[
 C[J+U a_J^{2(1-\theta)}]\A\le C\A\log N .
\]
Indeed $J=O(\log\log N)$ and, at $\theta=3/4$,
$U a_J^{2(1-\theta)}\lesssim U\sqrt{a_H}=o(\log N)$ by
\eqref{eq:outer-scale-balance}.

For a good root interval $I$ in the complementary case $|(t_I)_2|\ge ca_i$,
use the block axes directly. The admissible points $x$ lie in a rectangle of
width $Ca_i r$ and height $Cr$. Indeed $I$ has length $O(a_i r)$, $|\gamma|=O(a_i)$,
and the original column lies within $C(p+e_i)r$ tangentially of $x$. Its measure after division by $r$ is at most
$C|I|$. Fix the radius, time, center and a regular component $\Gamma$.
Write $G=|T_2|\ind_{B^+}$ on $\Gamma$, where the enlarged localization
ball $B^+$ contains the arcs of all contributing root intervals. Since $|U_I|>3/4$
and $|(t_I)_2|\ge c a_i$, one has $\int_I G\dd s\ge c' a_i|I|$.
The part with $G<c'a_i/2$ contributes at most half this lower bound, so
\[
 a_i|I|\le C\int_I G\ind_{\{G\ge c'a_i/2\}}\dd s .
\]
Multiply by $a_i$ and sum over the intervals satisfying this lower bound. At fixed $i$ the
intervals are disjoint up to bounded multiplicity, and the $a_i$ double.
Their total weighted length is therefore at most
\[
 C\int_\Gamma G(s)\sum_{\{i:\,a_i\le 2G(s)/c'\}}a_i\dd s
       \le C\int_\Gamma G(s)^2\dd s .
\]
Coarea with the enlarged localization, followed by \eqref{eq:arc-energy}
and the heat estimate summed over radii, gives $C\A\log N$.
Thus, uniformly in the relative generation $j$,
\[
 \sum_{i=0}^J a_i^2 B_{i,j}\le C\A\left[
 \underbrace{a_0^2N}_{i=0}
 +\underbrace{J+U a_H^{2(1-\theta)}}_{|(t_I)_2|<ca_i,\,i\ge1}
 +\underbrace{\log N}_{|(t_I)_2|\ge ca_i,\,i\ge1}\right]
 \lesssim\A\log N .
\]
This proves \eqref{eq:root-bound}.
\end{proof}

The ratio $e_i/a_i^2$ is independent of $i$, and hence
\[
 B_*\le \Bigl(\max_i\frac{e_i}{a_i^2}\Bigr)
       \sup_{j\ge-1}\sum_{i=0}^J a_i^2 B_{i,j}
 \le C\frac{N}{\sqrt\Lambda\log N}\A\log N
 \le C p^{-1}\A .
\]
In \eqref{eq:angular}, $e_*^{-1}\simeq\sqrt\Lambda$,
$Ue_*^{1-2\theta}\simeq N/\sqrt\Lambda\simeq p^{-1}$
and $k=O(\log N)$. The remaining short segments contribute at most
$C[\log N]^C(1+U)\A=o(\sqrt N)\A$, and the error from heat smoothing is bounded by $C N\eta(1+\Lambda)\A$.

\subsection{Completion of the planar comparison}\label{sec:planar-completion}

At averaging scale $h=2^{-j}pr$, sum \eqref{eq:width-fraction} separately over
the two lists above $b_{\rm f}$. Since $b_{\rm f}p\simeq h_0$,
\begin{equation}\label{eq:width-count}
 \sum_{b>b_{\rm f}} d_{b,j}\le C(1+j).
\end{equation}
Indeed, at most $C(1+j)$ widths lie below $2^j h_0/p$.
Above this threshold the weights form a geometric series with ratio
$S^{-(1-\theta)}$ when the widths are ordered increasingly.

At fixed $b>b_{\rm f}$, the spatial density for the linearization errors
and the angular terms is bounded by $C\Lambda d_{b,j}/V$. On the common reference
box the convolution kernel relating $B$ to $Q_0$ is bounded below by
$c/V$. A nonnegative linearization error therefore integrates
to at most a constant times its Jensen gap. The two widths differ by
$O(\log\log N)$ dyadic scales, so \eqref{eq:compact-block} bounds
the difference by $C\A\log\log N$. Its Taylor term is bounded
because the diameter of the convolution kernel is $O(Sp r)$ and
$p^2(1+N/\log N)\lesssim1$. At $b_{\rm f}$ the same estimate
carries density $C\Lambda/V$ for each of the bounded number of choices at the preceding width. The additional $\beta^2m_B$ term has bounded radius sum.
Thus \eqref{eq:width-count} applies to all higher widths, and the
smallest width adds one constant at each averaging step.

The coefficients of $\A$ in the initial averaging error satisfy
\[
 \begin{aligned}
 \text{steps }(1\le j\le J_*)\quad
 &\lesssim \Lambda p\log\log N
    \sum_{j=1}^{J_*}2^{-j}\!\left(1+\sum_{b>b_{\rm f}} d_{b,j}\right)
 \lesssim \Lambda p\log\log N,\\
 \text{steps }(j>J_*)\quad&\lesssim\Lambda p,\qquad
 \text{initial disk}\ \lesssim\sqrt N .
 \end{aligned}
\]
The first line uses \eqref{eq:width-count} and
$\sum_{j\ge1}2^{-j}(1+j)<\infty$. The second uses the estimate for the finer averaging steps
of Section~\ref{sec:planar-angular} and \eqref{eq:disk-cost}.
The total initial averaging error is bounded by
\begin{equation}\label{eq:planar-sampling}
 C\bigl[\sqrt N+\Lambda p\log\log N\bigr]\A
 \le C p^{-1}\A .
\end{equation}
Indeed $\Lambda p^2\log\log N\simeq1$ in \eqref{eq:planar-balance}.
\begin{remark}[The scale loss in the planar estimate]
The fine and reference smoothing scales in Section~\ref{sec:fat} satisfy
$\log_2(s_1/s_{\rm fine})=O(\log\log N)$, so their comparison spans
$O(\log\log N)$ dyadic scales. In this construction the common positive
kernel for the two selected directions gives the factor $\log\log N$ in
\eqref{eq:planar-sampling}.
\end{remark}
The angular and triangle estimate \eqref{eq:angular} with
$B_*\lesssim p^{-1}\A$ and the outer estimate of Lemma~\ref{lem:outer}
are both bounded by $Cp^{-1}\A$. The heat replacement has
$N\eta(1+\Lambda)\lesssim1$. Integrating \eqref{eq:cutoff-derivative}
over $[0,T]$ for the forward and time-reversed flows gives
\[
 |\mathcal E(f_T,g_T)-\mathcal E(f_0,g_0)|
 \le C\sqrt N\,[\log\log N]^{1/4}\A .
\]
This proves Proposition~\ref{prop:comparison} in dimension two.
Together with the endpoint gain \eqref{eq:stripe-gain}, this gives
\eqref{planar-result}.

\appendix
\section{Auxiliary estimates}\label{app:technical}

The density bound along an oblique segment and the basis and matrix
estimates complete the local comparisons of Sections~\ref{sec:common}
and~\ref{sec:higher}. For the planar argument in Section~\ref{sec:planar}
we give the chord approximation, the estimate for the complementary
angles, the signed translation bounds and the level-curve estimates.

\subsection{The density along an oblique segment}\label{app:slant}

Fix $s$ and write $z=z_\sigma(s;x,z_0)$. Use the product
majorant for $p_x$ in Section~\ref{sec:slants}. At fixed $x,(z_0)_\top$,
$z_n$ is a translate of $(z_0)_n$. Its factor in the majorant is
$C_d/(a\rho r)$. Since $|x_n-z_n|\le C_dr$ and $L/r\le C_da$,
integration in the normal variable, weighted by the normalized tangential length, gives a factor at most $C_d/\rho$.

For $s\le\rho/a\le1/2$, change $(z_0)_\top$ to $z_\top$ at
fixed $x$. The Jacobian is $(1-s)^k\ge2^{-k}$ and eligible
$x_\top$ lie within $C_dar$ of $z_\top$, giving a factor
$C_d(a/\rho)^k$. For $s>\rho/a$, fix instead
$v=(z_0-Y_i(x))_\top$. On each $x_n$-slice,
$z_\top=T_s(x_\top)+(1-s)v$, with density bounded by $s^{-k}$
by Lemma~\ref{lem:tangent-sampling}. The tangential majorant
$C_d(\rho r)^{-k}\ind_{\{|v|\le C_d\rho r\}}$ has bounded integral.
Up to a dimensional constant the two ranges contribute
\[
 \frac{1}{\rho}\left[\frac{\rho}{a}\Big(\frac a\rho\Big)^k
                           +\int_{\rho/a}^1s^{-k}\dd s\right]
 \le
 \begin{cases}
 2a^{k-1}/\rho^k,&k=d-1\ge2,\\
 [1+\log(a/\rho)]/\rho,&k=1 .
 \end{cases}
\]

\subsection{Higher-dimensional basis and matrix estimates}\label{app:matrix}

\begin{proof}[Proof of Lemma~\ref{lem:higher-frames}]
In dimension two the off-diagonal orthonormal basis of Section~\ref{sec:plane-frame}
has row norms $\sigma_1(H),\sigma_2(H)$.
For $d\ge3$, apply \cite[\S2.1, Proposition~2.5(b)]{DammFassbender} to
$\operatorname{sym}H$ and $HH^T-I/d$. Both are trace-free. The
first has zero diagonal in the resulting basis, and the second has at most two nonzero
diagonal entries. Thus $d-2$ rows have squared norm $1/d$, and
the other two squared norms sum to $2/d$. This proves the first assertion.

Write $t=\sigma_2(H)$. If the remaining row has norm at least
$t/(4d)$ we are done, including when $t=0$. Otherwise, from the $d-1$ rows of norm at
least $d^{-1/2}$, choose a row $p=H^Te_i$. Since projecting $H^T$ onto $\R p$ gives a
rank-one
approximation, $\|P_{p^\perp}H^T\|_{\rm op}\ge t$. Hence some row
$p'=H^Te_j$ has $|P_{p^\perp}p'|\ge t/\sqrt d$ and so is distinct from the remaining row.
Put $U=\operatorname{span}(e_i,e_j)$. The restriction of
$H^T$ to $U$ has area factor $|p|\,|P_{p^\perp}p'|\ge t/d$ and
operator norm at most one, so its smaller singular value is at least $t/d$.

Adjoin the remaining basis vector to $U$ to form the three-plane $E$. The
compression of $\operatorname{sym}H$ to $E$ has zero trace in the original zero-diagonal
orthonormal basis, and $P_U-\tfrac23 I_E$ has trace zero.
By \cite[\S2.1, Proposition~2.5(a)]{DammFassbender} they have a common
isotropic unit vector $v$. Thus $|P_Uv|^2=2/3$. Complete $v$ within
$E$ by bisecting the eigenvectors of the remaining trace-free
two-dimensional form. The other projection squares sum to $4/3$,
so both are at least $1/3$. Every new unit vector $e$ consequently
satisfies
\[
 |H^Te|\ge(t/d)|P_Ue|-t/(4d)\ge t/(4d).
\]
This changes only three rows and preserves the zero diagonal.
\end{proof}

\paragraph{The cone bound \eqref{eq:higher-group-cone}.}
Split $q$ along $U_1$ and $U_1^\perp$. The first component has
size $O(a)$ and $P_{b^\perp}H^TU_1=0$. For the second component
use the compression estimate \eqref{eq:nuclear-tail}. Under
\eqref{eq:higher-Lambda-choice}, $h_1\ge1/2$, and these two observations give
\[
 |\nabla_{b^\perp}V_q|\le C_d(D_a^++a^2\Lambda_d^{-2}m+a|R|_F),
 \qquad \partial_{\sigma b}V_q\ge(c_{\rm g}/4)am-C_d|R|_F .
\]
The constants are uniform for $\Lambda_d\ge4$. For
$\beta\in[c_1a,2c_1a]$, choose $\Lambda_d$ so that
$C_d/\Lambda_d^2\le c_1c_{\rm g}/8$. Subtraction leaves a negative
multiple of $a^2m$, so \eqref{eq:common-absorption} absorbs $C_da|R|_F$
into $C_dD_F\le C_dD_a^+$.

Increase this same dimensional $\Lambda_d$ if necessary for
Section~\ref{sec:higher-grouped}. Indeed, by \eqref{eq:higher-weak-frame}
the length of the projection of $\nu$ onto $e_0^\perp$ differs from $|P_{b^\perp}\nu|$
by at most $C_dh_2$. The contribution of the component along $e_0$ to $q^{\rm fix}\cdot U_1$
is at most $C_dh_2^2$. Since $h_2\le a^2/\Lambda_d^2$ and $a\le2$,
these errors are at most $a/4$ and $c_{\rm g}a$, respectively.
This fixes $\Lambda_d$ before $t_0$ in \eqref{eq:higher-dimensional-choices}.

\begin{proof}[Proof of Lemma~\ref{lem:higher-spectral}]
Write $f_{ij}=\widehat F_{ij}$ and
$D_k=K_k(F)-\sum_{m=1}^k f_{mm}$ in the notation of
\eqref{eq:higher-spectral}. Each $D_k$ is nonnegative and
$\sum_k D_k=D$. In Fan's formula used in Section~\ref{sec:higher}, keep the first
$k-1$ coordinate pairs fixed. Choosing the last pair on coordinate
$j\ge k$, with the favorable sign, gives $f_{kk}+D_k\ge |f_{jj}|$.
In particular $A_k-f_{kk}\le D_k$.

For $i<j$, take $k=i$. Keep the last left vector equal to $e_i$
and maximize over last right vectors in $\operatorname{span}(e_i,e_j)$.
This gives $f_{ii}+D_i\ge(f_{ii}^2+f_{ij}^2)^{1/2}$.
Interchanging left and right gives the same bound with $f_{ji}$.
Squaring yields
\[
  \max\{|f_{ij}|^2,|f_{ji}|^2\}\le D(2A_i+D).
\]
If $|f_{ij}|\le D$, the quotient in \eqref{eq:higher-offdiag} is at most
$D$. Otherwise the display bounds it by $2D$, also when $j<i$ after
interchanging indices.

The diagonal contribution to $q^T\widehat Fw$ is at least
$\sum_i A_i q_i^2-C_{d,C_0}D|q|^2$ by the two hypotheses on $w$.
In an off-diagonal product $|f_{ij}q_iq_l|$ from the bound on $|w_j|$,
we have $l\le j$. Thus
$|f_{ij}|\le D+\sqrt{2D A_i}+\sqrt{2D A_l}$, since $A_l\ge A_j$.
Young's inequality absorbs these finitely many products in half the
diagonal energy and $C_{d,C_0}D|q|^2$. This gives \eqref{eq:higher-triangular}.
\end{proof}

\subsection{Affine approximation on extended intervals of a level curve}
\label{app:chords}

The following elementary Haar argument is a one-dimensional affine
approximation square-function estimate, in the spirit of Dorronsoro's
theorem \cite[Theorem~6(i)]{Dorronsoro}; we retain the proof to specify
the extended-interval estimate needed here.

Fix a block and a regular level component with its dyadic subdivision. Choose the roots
$R$ one generation above the coarsest selected intervals, or take the
whole component if the coarsest selected interval is already a period. The orthogonality
estimate then includes the differences of the mean tangents between the coarsest selected
intervals and their enclosing intervals, as required in Section~\ref{sec:arcs}. In either
case $|R|\le C R_{\mathfrak b}$.

Choose a fixed concentric enlargement $J_R=[a,b]$ of $R$ containing
$I^*$ for all $I\subseteq R$. In Euclidean arclength coordinates let
$f(s)=z(s)-z(a)-(s-a)e_1$ on $J_R$. Reflect $f$ across $b$ and
extend it by zero to get $f\in W^{1,2}(\R;\R^2)$ with
$\|f'\|_2^2=2\int_{J_R}|T-e_1|^2$.

On any translated dyadic grid let $L_J$ interpolate $f$ at the two
ends of $J$, set $e(J)=\sup_J|f-L_J|$, and write
$a_B=\int f'h_B$ for the coefficients of the $L^2$-normalized Haar
functions. For each $x\in J$, integrate the Haar expansion of
$f'-(f')_J$ from the left endpoint of $J$ to $x$.
At generation $n$ only the interval containing $x$ can contribute, and the
primitive of its Haar function is bounded by $2^{-n/2}|J|^{1/2}$.
Weighted Cauchy--Schwarz gives
\[
 \frac{e(J)^2}{|J|}
 \le C\sum_{n\ge0}2^{-n/2}
          \sum_{B\in\mathcal D_n(J)}|a_B|^2 .
\]
At each coarser generation, exactly one interval contains $B$. Summing over $J$ and using
orthogonality bounds the sum by $C\|f'\|_2^2$.

Choose a fixed dyadic factor $D$ with $|I^*|\le D|I|/2$.
Translate the grid of lengths $D|R|2^{-k}$ by a uniform point of
$[0,D|R|]$. With probability at least $1/2$, $I^*$ lies in a single
cell $J$ of length $D|I|$. On that event $L_J$ approximates $f$ on
$I^*$ within $e(J)$. The affine interpolant on $I$ differs from
$L_J$ there by at most $C e(J)$, by extrapolation from the endpoints
of $I$. Adding back the subtracted affine function gives
$E_I^*\le C e(J)$. At fixed length at most $D$ of the disjoint
intervals $I$ can occur in a given $J$. Taking expectations in the
preceding square-function bound proves
\[
 \sum_{I\subseteq R}\frac{(E_I^*)^2}{|I|}
       \le C\int_{J_R}|T-e_1|^2\dd s .
\]

The $J_R$ have bounded overlap in arclength, including on periodic
components shorter than an enlarged root. Whenever a subinterval
has positive weight, $z(J_R)\subset B_{3R_{\rm loc}R_{\mathfrak b}}(x_c)$
and the weight is at most $C R_{\mathfrak b}^{-2}$. The localized coarea
estimate \eqref{eq:arc-energy} and one application of
Lemma~\ref{lem:heat-budget} to \eqref{eq:polar} across the blocks
give \eqref{eq:rung} and \eqref{eq:sag}. All constants are uniform
in the grid origin and in $0<h\le C$.

\subsection{The complementary planar angles}\label{app:outer}

\begin{proof}[Proof of Lemma~\ref{lem:outer}]
For the angular classes and widths fixed in Section~\ref{sec:outer-main},
\[
 i=O(\log N),\qquad k_i\le C N^{9/20},\qquad
 p_{\rm out}/a_i\lesssim
 \frac{[\log\log N]^{1/4}}{\log N}\longrightarrow0
\]
uniformly as $N\to\infty$.
The outer averaging width is $p_{\rm out}r$ in every class. The parameter
$p$ in \eqref{eq:plane-parameters} enters only in the final bound.
Fix all averaging directions and error bounds for both signs before choosing the pair.

\paragraph{Two scalar averages.}
For each sign apply Lemma~\ref{lem:scalar-moving-center} along $(1,0)$ for $v$
and $(1,ca_i)$ for $q$, with $c=1/16$, up to width $p_{\rm out}r$.
Set $m_v=0$, $m_q=ca_i$. For $w\in\{v,q\}$ the construction gives
\[
 \sigma w(y)\le S_w^\sigma(y)+
 \int_{\R}\sigma w\bigl(s,y_2+m_w(s-y_1)\bigr)k_y(s)\dd s ,
\]
where $S_w^\sigma$ sums the initial averaging errors and $k_y$ is a probability
density supported on $|s-y_1|\le Cp_{\rm out}r$. Its size and first derivative
are bounded by $C/(p_{\rm out}r)$ and $C/(p_{\rm out}r)^2$, respectively.
Choose the signs of the components of $\nu$, whose magnitudes are at most
$2$ for $v$ and $a_i$ for $q$.

For each sign the horizontal average of $v$ is common to all outer classes.
At radius $r_j$, summing over their disjoint sets of points $x$ before applying
\eqref{eq:localization-domination} bounds its error by
\[
 2\sum_{\sigma=\pm1}\int_{\T^2}
 k_{\mathfrak b}(y-x_c) S_v^\sigma(y)\,\mu_j(\dd y).
\]
Since $\partial_1v=A_{21}$, \eqref{eq:polar} controls
$|A_{21}|-s_H A_{21}$. Before multiplication by $\Lambda$,
\eqref{eq:compact-block} gives
$C p_{\rm out}[1+(1+N/K)p_{\rm out}^2]\A\le C N^{-1/2}\A$.

For $q$ put $G_{a_i}=\partial_1q+ca_i\partial_2q=f+ca_iA_1$ and
$b_{a_i}=|G_{a_i}|-G_{a_i}$. The bounds $f^2\le2mD_0$ and
$A_1<m/2\Rightarrow m\le CD_0$ give
\[
 b_{a_i}\le C[(|f|-ca_im/2)_++a_iD_0],\qquad \sum_i a_i b_{a_i}\le C D_0 .
\]
For $m>0$ the positive parts occur only at $a_i\le 2|f|/(cm)$,
so their weighted geometric sum is at most $C|f|^2/m$. The opposite sign
uses the opposite supporting functional and gives the same linearization error.

At width $h=2^{-j}p_{\rm out}r$, move the even kernel in the Jensen
gap onto the cutoff as in \eqref{eq:compact-block}. The Taylor
error is at most $C(h/R_{\mathfrak b})^2$ times the enlarged local mass. The
remaining terms telescope in each block, with boundedly many
endpoints controlled by averages of $b_{a_i}$ under the same enlarged
cutoff. The normalized step has length $C2^{-j}p_{\rm out}$. After multiplication by $a_i$
and summation first in $i$ and then in $j$, the endpoint terms contribute at most $C
p_{\rm out}\sum_{\mathfrak b}\int D_0\le C N^{-1/2}\A$.
The Taylor errors add at most
$C(1+N/K)p_{\rm out}^3\A\sum_i a_i\le C N^{-1/2}\A$.
The errors in both initial averages are continuous functions of $y$ and may be
integrated against $\mu\le\Lambda\dd y$.

From the last point move vertically to height $x_2$ and then
horizontally to $x$. The final segment stays within $r/8$ of $x$ for
large $N$. At fixed $x_2$ the eligible $x_1$ lie within $Cr$ of a
point on the segment. The resulting occupation measure, normalized by $1/r$, has bounded density. Thus
\eqref{eq:linear-reserve} gives a bound of $C(1+U)\A$ per angular class.

\paragraph{Mass of the enclosing intervals.}
For fixed $x$, count each interval $I$ of length $H\simeq a_i r$ once
if its arc, a finer chord or a refinement triangle meets the original column
at an admissible abscissa. This intersection condition precedes any enlargement of the
averaging kernel. For $(U_I)_1\le1/2$ we have $|I|\le2\int_I(1-T_1)\dd s$.
The other intervals have total mass $S_i$. Put $t=U_I/|U_I|$ and
$\alpha=|t_2|$ on these intervals. Since $|x_1-y_1|\le a_i r$, the eligible
$x$ have area at most $CHr$. By Jensen and \eqref{eq:arc-energy}, the mass
weighted by $\alpha^2$ is at most $C\A\log N$. This proves
\eqref{eq:sqrt-outer-footprint} on $\alpha\ge c_1 a_i$.

If $\alpha<c_1a_i$, then $|\nu\cdot t|\ge a_i/4-2c_1a_i\ge a_i/8$,
using $t_1>1/2$, $|\nu_1|>a_i/2$, $|\nu_2|\le2$ and $c_1=2^{-12}$.
The horizontal and vertical errors at the lower endpoint are $Cp_{\rm out}r$
and $Ca_i p_{\rm out}r$, and the upper horizontal error is $Ca_i r$.
In \eqref{eq:side} use horizontal abscissa and $d=\alpha$.
The aperture and initial height in that calculation are bounded by $Ca_i$
and $Ca_i p_{\rm out}$, respectively.
Let $w'$ be the point on the curve at the parameter of the orthogonal projection
from $x$ on the chord line. For either integration line the intersection with the original column gives
\[
 c a_i^2\le C\bigl[g(w',w)+2E_I^*/r+a_i p_{\rm out}+\alpha^2a_i^2\bigr].
\]
Since $p_{\rm out}/a_i$ and $a_i$ tend uniformly to zero, either
$g(w',w)\ge c'a_i^2$ or $E_I^*/H\ge c'a_i$. Integration of the
perpendicular coordinate in $\dd x/r$ costs a bounded factor as in
Section~\ref{sec:stop-parent}. Equations \eqref{eq:threshold-reserve} and
\eqref{eq:sag} bound the two masses by $C(a_i^{-2}+Ua_i^{-2\theta})\A$
and $Ca_i^{-2}\A$, proving \eqref{eq:sqrt-outer-footprint}.

\paragraph{Vertical parts of the paths.}
Apply Lemma~\ref{app:crossing-count} at width $p_{\rm out}r$. At a fixed
arclength point the eligible $x$ have area $Ca_i r^2$. Multiplying by the
kernel bound $C/(p_{\rm out}r)$ and dividing by $r$ gives density $Ck_i$
per unit length. The cutoff enlargement in Section~\ref{sec:arcs} applies
because the intersection is within $Cr$ of $x$. At each generation the discarded
parts therefore cost $Ck_i K\A$ by the estimate following
\eqref{eq:generation-crossings}. This covers short components, backward
crossings and good halves of bad intervals. For $q$, coarea expresses the
integral of $\partial_2q$ as a signed horizontal crossing count. Keeping one
eligible forward crossing per enclosing interval and abscissa gives
$Ca_i(S_i+k_i K\A)$ after the coefficient $|\nu_1|\le a_i$.

For $v$, the coarea integrand of $\partial_2v=-\partial_1q$ has coefficient
$T_2$. Approximate the level arc by chords at scale $p_{\rm out}r$. At
refinement generation $j$ the triangle estimate with height cuts $[y_2,x_2]$
has coefficient $C2^{-j}u_J$, where $u_J=|U_{J_-}-U_{J_+}|$. Keeping one
crossing gives mass at most $CS_i$. The density bound $Ck_i$ and
\eqref{eq:generation-crossings} give $C2^{-j}\sqrt{S_i k_i\A}$.
For a bad $J$ use the area bound $C|J|^2$ directly. Since
$|J|\simeq2^{-j}p_{\rm out}r$, the same area estimate for $x$ bounds
its contribution by $C2^{-j}k_i|J|$. Summing in $j$ bounds the triangle
correction by $C(\sqrt{S_i k_i\A}+k_iK\A)$.

On good fine chords the inclination is bounded by $\alpha$ plus the
successive tangent increments up to $I$. Use the same one-crossing selection
at scale $H$ before summing the increments. The enclosing inclination costs
$C\sqrt{S_i\A\log N}$ by its squared-mass bound above. At an intermediate
length $|J|\simeq hr$, the retained mass in abscissa for fixed $x,J$ is
bounded by a constant and the eligible $x$ have area $C(h+a_i)r^2$.
After division by $r|J|$, \eqref{eq:generation-crossings} applies with
$L=C(1+a_i/h)$ and mass at most $CS_i$. Summing over dyadic lengths gives
\[
 \sum_{p_{\rm out}\lesssim h\lesssim a_i}
       \sqrt{S_i(1+a_i/h)\A}\le C\sqrt{S_i k_i\A}.
\]
Indeed $1+a_i/h\lesssim a_i/h$ here. There are $O(1+\log k_i)$ intermediate
generations, so the discarded terms from the polygon cost at most
$C(1+\log k_i)k_i K\A$.

\paragraph{Summation.}

There is one geometric majorant for the three terms. Since
$a_i\simeq 2^i a_H$, $U\sqrt{a_H}\lesssim\log N$ and
$k_i\lesssim 2^i\log N$, \eqref{eq:sqrt-outer-footprint} gives
\[
 S_i\le C\,\frac{\log N}{a_H^2}\,2^{-3i/2}\A .
\]
The first term decays as $2^{-i/2}$. The other two satisfy
\[
 \sqrt{S_i\A\log N}+\sqrt{S_i k_i\A}
 \le C\sqrt{S_i(\log N+k_i)\A}
 \le C\,2^{-i/4}\frac{\log N}{a_H}\,\A .
\]
Since $a_H>\tfrac12 p\log N$, summing the three terms gives
$C(\A/a_H)\log N\le Cp^{-1}\A$.

The final horizontal segments add $C(1+U)\A\log N$. Bad arcs and backward crossings contribute at most $C N^{9/20}[\log N]^C\A$.
Both are $o(\sqrt N)\A$, and the errors in the initial averages are bounded by
$C\Lambda N^{-1/2}\A\lesssim\sqrt N\,\A$.
\end{proof}

\subsection{Eigenspaces and signed planar steps}\label{app:translations}

\paragraph{The sign and the eigenspace.}
Take a regular reference $Q$ with $d_Q\ge c|Q|_F>0$.
Let $x_B=y_B+d_B$ and $x_Q=y_Q+d_Q$ be the larger eigenvalues of
$sJB$ and $sJQ$. In the eigenbasis of $sJQ$ the diagonal of $sJB$ is
$(x_B-d_B\sin^2\omega,\ y_B+d_B\sin^2\omega)$. Consequently
\[
 Q:B=x_Qx_B+y_Qy_B-d_Qd_B\sin^2\omega .
\]
Cauchy--Schwarz gives $x_Qx_B+y_Qy_B\le |Q|_F|B|_F$. Thus
$d_B\sin^2\omega\le c^{-1}(|B|_F-Q:B/|Q|_F)$.

For the nuclear norm choose the diagonal subgradient
$(s_{\max},s_{\min})=(\sgn x_Q,\sgn y_Q)$ in the same eigenbasis.
The ordered signs satisfy $s_{\max}\ge s_{\min}$. As $sJ$ is orthogonal,
the nuclear norms of $sJB$ and $B$ agree. The linearization error at $B$ is
\[
 (|x_B|-s_{\max}x_B)+(|y_B|-s_{\min} y_B)
               +(s_{\max}-s_{\min})d_B\sin^2\omega .
\]
Each summand is nonnegative. This proves the claimed bound for
$D_{\rm sp}$, including a zero lower eigenvalue.

\paragraph{The signs of the steps.}
Write $t=t_\gamma$, $n=n_\gamma$ and orient the leading eigenvector
$v$ towards $u_*$. Thus $|v-u_*|\le\sqrt2\Delta$ for
$\Delta=|\sin\omega|$. The prescribed tangential translation gives
$\sigma't\cdot V=C_1s_{\min}+O(1)$. For large $C_1$, the negative part of the signed
scalar term is bounded by $C(|y_B|-s_{\min}y_B)$.

Without a normal translation, $|v\cdot t|\le\alpha+C\Delta$ and
$|v\cdot V|\le C(\alpha+\Delta+b)$, giving the stated small- and
large-angle bounds (use $b=\beta$ at the smallest width).
When a normal translation is prescribed, write its magnitude as $C_2 l$ and bound the
normal component of the averaging increment by $C\delta$. Above the smallest width,
$l=\delta=b$ and
$c_{\rm sm}b/S\le\alpha\le C_4b$. At the smallest width,
$l=\alpha+\beta$ and $\delta=\beta$. In both cases
$l\simeq\alpha+\delta$. Since $u_*\cdot n\ge1/2$, choosing $C_2$
large makes $\sigma'(u_*\cdot V)$ have the sign of $u_*\cdot t$
and magnitude at least $cl$. For $\Delta\le c'\alpha$ the two signs
persist at $v$ (if $\alpha=\Delta=0$ the product vanishes).
Otherwise $\alpha\lesssim\Delta$ and the resulting contribution is at most
$Cd_B\Delta(\Delta+\delta)$. Above the smallest width
$\delta\lesssim\alpha$, giving $Cd_B\Delta^2$. At the smallest width
$d_B\le\sqrt2m_B$ gives $C(d_B\Delta^2+m_B\beta^2)$, proving
\eqref{eq:floor-cone}.

\subsection{Angular sums and the triangles between successive chords}\label{app:angular}

\begin{proof}[Proof of Lemma~\ref{lem:angular}]
We first bound the contribution of the polygonal interpolant on the subdivision at scale $pr$.
For a good chord $F$ set $d_F=|n_\gamma\cdot t_F|$. Its projection
onto the abscissa has Jacobian bounded away from zero. At each
restriction to an enclosing interval, apply the crossing count in
Lemma~\ref{app:crossing-count} before dividing by this Jacobian.
In the backward term from Lemma~\ref{app:crossing-count}, an edge
point $z$ is at the same abscissa as a selected edge point, within
$Cpr$ in abscissa of a point of intersection with the original column. Their heights may differ
by the diameter of the enclosing arc, at most $Cr$. Hence
$|(x-z)\cdot t_\gamma|\le C(p+e_i)r$ and
$|(x-z)\cdot n_\gamma|\le Cr$. Since $|\gamma|\le Ca_{\max}$, this
puts $x$ in a single rectangle in the block coordinates with sides
$C(p+a_{\max})r,Cr$ at $z$, uniformly in $\gamma$.
For $|J|\le pr$ each point of the arc of $J$ is within $pr$ of its chord.
Integration in $\dd x/r$ against the abscissa density $C/(pr)$ therefore gives
at most $Ck$ per unit backward projected length. This bound includes the
direction weights $\lambda_\gamma$ and the uniformly bounded masses of $H_K$.

For a bad enclosing interval $I$ of length $hr$, the admissible points $x$ may occupy a
wider rectangle of sides $C(h+\max_i a_i)r,Cr$. Its projection in the abscissa
has length at most $|I|$, so the retained mass for fixed $x$ and direction is at most $C\min(1,h/p)$. The total is bounded by
\[
 C(h+\max_i a_i)r\min(1,h/p)\le Ck|I|,
\]
also for $h<p$. This bound is uniform over the chosen directions
since their weights sum to at most one. The same rectangle estimate
uses the entire length of a short component. The discarded-length bound after
\eqref{eq:generation-crossings} now gives $CkK\A$ for each width and angular class. At relative generation $j$ there are $O(\log N)$ classes for the
initial choice of $i$, $O(\log N)$ dyadic angular classes and $O(\log N+j)$ possible
arclength generations. Including the factor $2^{-j}$ for triangles, the total
of the removed terms is $Ck[\log N]^4\A$.

Choose $C_{\rm ang}\ge8C_*$ sufficiently large relative to the bounds
on $|\nu\cdot t_\gamma|/e_i$ and $|\nu_2|^{-1}$ from
Section~\ref{sec:scalar}. For the initial polygonal subdivision at
scale $pr$, if $d_F\le C_{\rm ang}e_i$, retaining one crossing per
enclosing interval at scale $a_i r$ bounds the contribution by $CB_*$.
For the remaining crossings, where $d_F>C_{\rm ang}e_i$,
choose a dyadic $d$ with $d/2<d_F\le d$. Then
$d>C_{\rm ang}e_i\ge C_{\rm ang}e_*$ and $e_i<d/C_{\rm ang}$.
At this fixed $d$, the enclosing intervals $I_d$ of length comparable
to $dr$ and the intermediate lengths $2^m pr$ are common to all
eligible directions.

If $|t_{I_d}-t_F|\le d/4$ for the enclosing interval $I_d$ of length comparable to $dr$,
then
\[
 |n_\gamma\cdot t_{I_d}|\ge d_F-d/4>d/4
 >\tfrac18 C_{\rm ang}e_i\ge C_*e_i.
\]
The bounds $|\nu\cdot t_\gamma|\le2e_i$ and
$|\nu_2|\ge c_*>0$ from Section~\ref{sec:scalar},
together with the choice of $C_{\rm ang}$, also give
$|\nu\cdot t_{I_d}|\gtrsim d$, as required by the angular
conditions in Section~\ref{sec:stop-parent}.
The admissible points $x$ lie in a rectangle of widths
$Cdr,Cr$ in orthonormal coordinates aligned with the chord of $I_d$. For fixed $x$, $\gamma$ and abscissa, retain one eligible
forward crossing in $I_d$. For each $x$ the selected values of $\gamma$ have total weight
one. By \eqref{eq:side},
after absorbing $C(dp+h_i+d^2(e_i+p)^2)$, one has either
$g\ge c d^2$ or a relative chord error of at least $cd$ on
a fixed extension. For a wider averaging column, failure of the crossing condition gives the same
alternatives by Section~\ref{sec:stop-parent}. By
\eqref{eq:threshold-reserve} and \eqref{eq:sag} the resulting mass
is $C(d^{-2}+U d^{-2\theta})\A$. Its coefficient is $Cd$ and hence
the dyadic sum is
\[
 C\sum_{d\gtrsim e_*}d(d^{-2}+U d^{-2\theta})\A
 \le C(e_*^{-1}+U e_*^{1-2\theta})\A .
\]

Otherwise consider the successive dyadic intervals containing $F$, up to $I_d$, and stop at the first interval for which
the tangent differs from $t_F$ by more than $d/4$. For some pair of consecutive intervals
$I\subset\widehat I$ up to this stopping interval, the smaller interval $I$ has width
$hr$, with $h\simeq2^m p\lesssim d$, and satisfies
\[
 u=|t_{\widehat I}-t_I|\ge c\,2^{-m/4}d.
\]
Indeed the thresholds can be chosen to sum to less than $d/4$.
The direction $t_I$ makes an angle of at most $Cd$ with the tested direction. The
admissible points $x$ lie in a rectangle of sides $C(h+d)r,Cr$. Retaining one crossing
therefore contributes at most $C(1+d/h)|I|$. For this $I$ the admissible dyadic angles
satisfy
\[
 \sum_{ch\le d\le C2^{m/4}u}d(1+d/h)
           \le C2^{-m/2}u^2/p.
\]
Equation \eqref{eq:rung} bounds the sum of $|I|u^2$ at each $m$.
Summing $2^{-m/2}$ gives $C\A/p$.

\smallskip\noindent\emph{Refinement triangles.}
At generation $j$ apply the triangle estimate of
Lemma~\ref{app:crossing-count} in the axes $(t_\gamma,n_\gamma)$.
Use the derivative bound in \eqref{eq:column-slices}. At fixed starting
height, both endpoints of the normal segment have heights independent of the abscissa.
The new coefficient is $2^{-j}u_F$, where
$u_F=|U_{F_1}-U_{F_2}|$ and $|F|\simeq2^{-j}pr$.
Throughout, use the intersection with the original column to select the interval.
Before multiplication by $2^{-j}$ there are three cases.

If $u_F\ge c\max(d_F,e_i)$, fix a point $z$ on the chord. Its
distance to the intersection point is at most $Cpr$. In the axes of $F$, the rectangle containing the admissible points $x$ has sides
$C(p+u_F)r,Cr$. All the direction weights at each $x$ sum to
at most one. After the density bound $C/(pr)$ and the factor $1/r$,
the contribution is at most $C(u_F+u_F^2/p)$ per unit arclength.
For the term linear in $u_F$, use \eqref{eq:generation-crossings}
with localized arclength, of mass at most $CN\A$ and $L=1$.
The square term uses \eqref{eq:rung}, giving $C(\sqrt N+p^{-1})\A$ in total.

If the preceding case fails and $d_F\le C_{\rm ang}e_i$, then $u_F\le C e_i$.
Count the enclosing interval in $B_{i,j}$ using the intersection of the triangle with the original column.
For the retained contribution, Lemma~\ref{app:crossing-count} with the common kernel majorant gives
$C\sum_i e_i B_{i,j}$. The backward term was bounded above.
For a bad finest edge $F$ use $|\Delta_F|\le C|F|^2$ directly.
The intersection with the original column confines the admissible points $x$ to a
rectangle of sides $C(p+a_{\max})r,Cr$ about $F$. The bound
$C2^{-j}k|F|$ is included in the discarded-length estimate above.

Finally suppose $d_F>C_{\rm ang}e_i$ and $u_F\le C d_F$. Apply the polygon
argument with coefficient $Cd$ at $d\simeq d_F$. The case of comparable
tangents at $I_d$ satisfies the same bound as above. To locate the first
departure, allow also the $j+O(1)$ generations of width smaller than
$pr$. Assign each of these the threshold $c d/(1+j)$ and keep the previous
thresholds $c 2^{-m/4}d$ at larger widths. For an interval $I$ shorter than $pr$ where the
tangent increment reaches its threshold, the abscissae in the dyadic subintervals occupy an interval of
length
$C|I|$ and their density is at most $C/(pr)$. The admissible points $x$ lie in a rectangle
of width $Cdr$ and height $Cr$. Hence the density per unit arclength after integration in
$x$ is at most $Cd/p$. Multiplying
by $d$ and summing $d\le C(1+j)u$ gives at most $C(1+j)^2u^2/p$. Summing
\eqref{eq:rung} over these generations gives $C(1+j)^3\A/p$.
Finally,
\[
 \sum_{j\ge0}2^{-j}(1+j)^3<\infty,\qquad
 \sum_{j\ge0}2^{-j}\sum_i e_i B_{i,j}\le2B_* .
\]
These sums give \eqref{eq:angular}.
\end{proof}

\subsection{Level arcs crossing a rectangle and the smoothed scalar}\label{app:crossing}

\paragraph{Proof of \eqref{eq:strand}.}
We use the same path estimate for $q$ and its average $q'$.
Let $z(s_0)$ lie in the inner rectangle on a level curve parametrized by arclength
and set $H=Lh/|t_v|$ with $L=8(C_0+4)$. Choose the threshold
$c$ so that $H<T/2$ and let $O^+$ be the enlarged rectangle
in \eqref{eq:strand}, with $C_{\rm out}>C_0+L+2$. Either
\[
 \int_{-H}^{H}\ind_{O^+}(z(s_0+u))\,|z'(s_0+u)-t|^2\dd u
      \ge c_0 |t_v|^2H ,
\]
or the path spends at least $H/4$ in each of the two parts of
$O^+$ where $v\ge2h$ and $v\le-2h$. Indeed, if the energy bound
fails, Cauchy--Schwarz keeps $z(s_0+u)$ within
$\sqrt{c_0}\,|t_v|H<h/2$ of $z(s_0)+ut$ until the first exit.
For sufficiently small $c_0$, the margin of $O^+$ prevents an exit
for $|u|\le H$. The portions $3H/4\le \pm u\le H$ then lie
in opposite parts of the rectangle.

For $q$, visiting both slabs would give a subarc joining $v=-2h$
to $v=2h$ inside $|s|\le3T$. The given arc of the level $q=q_0$ crosses the same rectangle
from left to right. By \cite[Lemma~2.11, p.~136]{PascolettiZanolin}
they intersect, which excludes $\ell\ne q_0$
(Figure~\ref{fig:spanning-level}). Integrate the energy bound
over the corresponding starting points by the arclength bound following
\eqref{eq:strand}, then over $\ell$ by coarea. The single value $q_0$
has zero level measure. This proves \eqref{eq:strand}. In a translated test tile use the
same level arc in the shorter, wider rectangle.

\paragraph{Proof of \eqref{eq:strand-smoothed}.}
For the level curves of $q'$ define $W$ to consist of the part of $O^+$
where either $v\ge 2h$, $q'<q_0$ or $v\le-2h$, $q'>q_0$. If the
energy alternative fails at a starting point, its level curve spends at least $H/4$ in
$W$, except at the single level $q_0$. Applying the same arclength estimate with
$g=\ind_W$, followed by the coarea formula, bounds the contribution of these starting
points by $C|t_v|^2\int_W |\nabla q'|$.

For each tangential position $s$ in $O^+$ and displacement $(s',v')$
in the support of $P$, the level $q=q_0$ has a point of height in
$[-h,h]$ at $s+s'$, between the heights $\pm2h+v'$. The fundamental theorem of calculus
on that vertical line and averaging in the displacement give
\[
 \int \big[(q_0-q'(s,2h))_+ +(q'(s,-2h)-q_0)_+\big]\dd s
       \le C\int_{O^{++}}(-\partial_v q)_+ .
\]
On the upper slab integrate
$\ind_{\{q'<q_0\}}\partial_v q'=\partial_v\min(q'-q_0,0)$. On the lower slab use $\partial_v(q'-q_0)_+$. The preceding traces
bound the sum of these signed integrals. Hence
\[
 \int_W|\nabla q'|\le C\int_{O^{++}}(-\partial_v q)_+
                 +\int_{O^+}(|\nabla q'|-\partial_v q').
\]
Let $n=e_2$ in the block coordinates. Since $|n_\lambda-n|\le Ca$,
a row $v$ with $n_\lambda\cdot v<0$ satisfies $n\cdot v\le |v|/2$
for large $N$. The term $(-\partial_v q)_+$ is thus bounded by $C D_{\mathrm{heat}}(F)$
pointwise by the row estimate \eqref{eq:row-control}.
For the smoothed row, the squared triangle inequality between the
unit row direction, $n$ and $n_\lambda$ gives
$|\nabla q'|-\partial_v q'\le C[D_{\mathrm{heat}}(B)+a^2 |B|_F]$
(also at a zero row).
The heat direction $H$ is fixed throughout the block at this center.
The fixed-form bound following \eqref{eq:common-jensen} gives
$D_{\mathrm{heat}}(B)\le P*D_{\mathrm{heat}}(F)$ and
$|B|_F\le P*|F|_F$. Integrating over $O^+$ moves both terms to
$O^{++}$ and proves \eqref{eq:strand-smoothed}.

\end{document}